\documentclass[11pt,a4paper]{amsart}
\usepackage[foot]{amsaddr}

\usepackage{caption}
 \usepackage{geometry}
\usepackage{amsmath,amsfonts,amssymb,amsthm,mathrsfs}
\usepackage{graphicx}
\usepackage{stmaryrd}
\usepackage{hyperref}
\usepackage{tikz}
\usetikzlibrary{patterns,calc,arrows.meta} 
\usepackage{dsfont}
\usepackage{esint}

\newtheorem{theorem}{Theorem}[section]
\newtheorem{lemma}[theorem]{Lemma}
\newtheorem{proposition}[theorem]{Proposition}
\newtheorem{corollary}[theorem]{Corollary}
\newtheorem{assumption}[theorem]{Assumption}

\newtheorem{example}[theorem]{Example}

\theoremstyle{remark}
\newtheorem{remark}[theorem]{Remark}
\newtheorem{remarks}[theorem]{Remarks}
\newtheorem{definition}[theorem]{Definition}

\numberwithin{equation}{section}

\newcommand{\R}{\mathbb{R}}
\newcommand{\N}{\mathbb{N}}
\newcommand{\Z}{\mathbb{Z}}
\def\P{\mathbb{P}} 
\newcommand{\E}{\mathbb{E}}

\newcommand{\id}{\mathds{1}}

\newcommand{\eps}{\varepsilon}

\definecolor{darkred}{rgb}{0.9,0.1,0.1}

\begin{document}

\title[Disconnection in strongly correlated percolation models]{Minimal surfaces and disconnection in strongly correlated percolation models}
\author{Alberto Chiarini\textsuperscript{1}}
\address{\textsuperscript{1}Dipartimento di Matematica, University of Padova} 
\email{chiarini@math.unipd.it}
\author{Stephen Muirhead\textsuperscript{2}}
\address{\textsuperscript{2}School of Mathematics, Monash University}
\email{stephen.muirhead@monash.edu}
\author{Maximilian Nitzschner\textsuperscript{3}}
\address{\textsuperscript{3}Department of Mathematics, Hong Kong University of Science and Technology}
\email{mnitzschner@ust.hk}

\thanks{}
\begin{abstract}
We study disconnection events in the supercritical phase of a general class of strongly correlated percolation models on $\Z^d$ or $\R^d$, $d \geq 2$, with decay exponent $\alpha \in (0,d-1]$. In the case of Gaussian free field excursion sets, corresponding to $\alpha = d-2$, it is known that the rate of decay of the disconnection probability is determined by the harmonic capacity of the disconnected domain, or equivalently its boundary. Our main finding is that disconnection rates are in general determined by the surface of minimal $\alpha$-Riesz capacity, a non-local variant of `minimal surface' which interpolates between the boundary of the domain (if $\alpha \le d-2$) and the classical notion of minimal surface (if $\alpha = d-1)$.
A key technical ingredient in the proof is a novel Beurling-type estimate on the $\alpha$-harmonic
measure in the regime $\alpha \in (0,1) \cap (d-2,d)$ which we prove via a connection to symmetric stable processes. This requires us to work in dimension $d=2$ to state part of our results.
\end{abstract}


\maketitle

\section{Introduction}
Let $d \ge 2$ and let $f$ be a centred stationary Gaussian field on $\Z^d$ or $\R^d$, governed by some probability measure $\P$, with covariance kernel $K(x) = \E[f(0)f(x)]$ decaying as $K(x) \sim  c |x|^{-\alpha}$ as $|x| \to \infty$, $c, \alpha > 0$ (with $|\cdot|$ denoting the Euclidean norm on $\R^d$). Important discrete examples include the statistical mechanics models of the \textit{Gaussian free field} (GFF) -- for which $d \ge 3$, $\alpha = d-2$, and $K$ is the lattice Green's function $G_d$ (defined in~\eqref{eq:Lattice-Green-function}) -- and the \textit{Gaussian membrane model} -- for which $d \ge 5$, $\alpha = d-4$, and $K = G_d \star G_d$, where $\star$ denotes convolution. Smooth examples include the \textit{Cauchy fields} prominent in statistical modeling, for which $d \geq 2$ and $K(x) = (1 + |x|^2)^{-\alpha/2}$, $x \in \R^d$.

\smallskip
It is known \cite{ms83a, rs13, cn23, mui23, ms24} that the excursion sets $(\{f \le \ell\})_{\ell \in \R}$ of such fields undergo a non-trivial percolation phase transition in the sense that there exists a critical level $\ell_c \in \R$ such that if $\ell < \ell_c$ then $\{f \le \ell\}$ almost surely has only bounded connected components, whereas if $\ell > \ell_c$ then $\{f \le \ell\}$ almost surely contains an unbounded component (\textit{percolating cluster}). For many such fields, including the examples mentioned above, the percolating cluster is known to be unique \cite{rs13, cn23, sev24}. In the case of the GFF on $\Z^d$, $d \geq 3$, there has been an extensive study of the fine properties of the sub-critical and super-critical phases \cite{pr15,dpr18,nit18,szn19,cn20,grs22,dgrs23}, and stronger near-critical analogues have been obtained for the GFF on $\Z^2$ \cite{rodriguez2025anomalous,bi2026one}  (where one requires a regularisation either via Dirichlet boundary conditions outside a large box, or by introducing a mass term). Much less is known in the general setting of strongly-correlated stationary fields \cite{drs14,sev22,ms24,mui24}. 

\smallskip
Typically one expects a supercritical percolating cluster to be homogeneous on large scales, creating a multitude of connections between large smooth compact domains (by \textit{smooth domain} we mean the closure of an open set with smooth boundary, or the finite disjoint union of such sets). In this article we are interested in the unlikely event that the supercritical excursion set $\{ f \le \ell\}$, $\ell > \ell_c$, \textit{fails} to form such a connection (a \textit{disconnection event}). More precisely, let $D^1 \subset D^2 \subset \R^d$ be smooth compact domains such that $D^1 \subset \mathrm{int}(D^2)$ (with $\mathrm{int}(D^2)$ denoting the interior of $D^2$) and $D^2$ simply connected. Let $D_R = RD$ denote the \textit{blow-up} of a set $D \subseteq \R^d$ by the scale factor $R > 0$. The \textit{disconnection event} is 
\[  \textrm{Dis}_R(D^1,D^2; \ell) = \big\{ \{f \le \ell\} \text{ does not contain a path connecting }   D^1_R \text{ and }  (D^2_R)^c \big\} \]
(with the standard definition of path-connection in $\Z^d$ or $\R^d$, recalled above Subsection~\ref{subsec:First-Description}).

\smallskip
For percolation models with short-range correlations, such as the archetype Bernoulli bond percolation, the disconnection probability decays at log-asymptotic rate $\asymp R^{d-1}$, reflecting the surface-order cost to have a dual `blocking interface' shielding $D^1_R$ from the percolating cluster \cite{kz90,sev22}. The leading-order constant of the decay is determined by the optimum form such an interface may take. For several such models, this is known to be given by the \textit{Wulff construction}, a variant of the classical notion of minimal surface in which the area element is weighted by an anisotropic non-universal (i.e.\ model-dependent) \textit{surface tension} factor, see \cite{acc90,cer00,cer06} for Bernoulli bond percolation, or~\cite{bod99} for the Ising model.

\smallskip
For strongly correlated models it is natural to expect (and partially confirmed) that the situation changes dramatically: instead, disconnection probabilities should decay more slowly than surface-order $\ll R^{d-1}$, and  the leading-order constant should be \textit{universal}, i.e.\ depending only on the correlation decay exponent $\alpha$ and not on local properties of the model.
Recently this has been studied in depth in the case of GFF excursion sets. In that case the central quantity governing the disconnection probability is the \textit{harmonic capacity}, which we define for a non-empty compact set $D \subset \R^d$, $d \ge 3$, by 
\begin{equation}
\label{eq:Harmonic-capacity}
    (\mathrm{Cap}_{d-2}(D))^{-1} =  \inf_{\nu \in \mathcal{P}(D)} \iint |x-y|^{2-d} \, \nu(\mathrm{d}x) \nu(\mathrm{d}y)
    \end{equation} 
     (with the convention that $\inf \varnothing  = \infty$), where $\mathcal{P}(D)$ is the set of probability measures supported on $D$. Equivalently, 
     one has
\begin{equation*} \mathrm{Cap}_{d-2}(D) =  \eta_d \min_{h \in H^1(\R^d), h|_{D} \ge 1 \, \text{a.e.}}   \int_{\R^d}  \tfrac{1}{2} |\nabla h|^2 \, \mathrm{d} x    ,\end{equation*}
where $\eta_d = \frac{1}{2} \pi^{-d/2}  \Gamma(\frac{d}{2}-1)$, and $H^1(\R^d)$ denotes the classical Sobolev space over $\R^d$, see e.g.~\cite[p.~93]{fot94} (we remark that our definition of $\mathrm{Cap}_{d-2}(\cdot)$ differs from the classical one used in~\cite[p.~133]{lan72} or~\cite[p.~58]{PS78} by the factor $\eta_d$). Building on \cite{szn15}, in \cite{nit18} the leading-order decay rate of the disconnection probability was established for supercritical GFF excursion sets: if $\ell > \ell_c$, then as $R \to \infty$ (using implicitly the sharpness of the phase transition, see~\cite{dgrs23})
\begin{equation}
    \label{e:gff}
 \log \P[ \textrm{Dis}_R(D^1,D^2; \ell) ]  \sim -\frac{   \mathrm{Cap}_{d-2}(\partial D^1) (\ell-\ell_c)^2}{2d\eta_d} R^{d-2}.
\end{equation} 
This confirms that the disconnection probability decays at reduced order ($R^{d-2} \ll R^{d-1}$) with a leading-order constant determined by the harmonic capacity of the boundary $\partial D^1$, or equivalently the harmonic capacity of the domain $D^1$ (see Lemma \ref{l:super} below). 

We remark that, in removing the convexity assumption on $D^1$ present in~\cite{szn15}, \cite{nit18} crucially used certain \textit{solidification estimates} for Brownian motion from~\cite{ns20}, which also play a key role in our work. We also note that, for the analogous result for the GFF on $\Z^2$ (see the remarks in \cite[Section 1.2]{rodriguez2025anomalous}), the harmonic capacity \eqref{eq:Harmonic-capacity} in \eqref{e:gff} is replaced by the logarithmic capacity of two-dimensional Brownian motion, and the $R^{d-2}$ term replaced by $\sqrt{\log R}$.

\smallskip
In this paper we investigate the extent to which \eqref{e:gff} remains true in the general setting of \textit{strongly correlated} stationary Gaussian fields with $K(x) \sim |x|^{-\alpha}$, $\alpha \in (0,d-1]$. Our main finding is that, in general, the decay of disconnection probabilities is determined by \textit{$\alpha$-Riesz minimal surfaces}, a non-local variant of `minimal surface' that interpolates between the boundary (if $\alpha \in (0, d-2]$) and the classical minimal surface (if $\alpha = d-1$), but can genuinely differ from either if $\alpha \in (d-2,d-1)$. The appearance of this notion of minimal surfaces is a new phenomenon in percolation theory, not yet identified in the literature. We expect the same phenomenology in the broader class of strongly correlated percolation models. 

\smallskip
\noindent
\textbf{Notation.} We write $B_x(r)$ for the closed Euclidean ball centred at $x \in \R^d$ with radius $r > 0$, and $\Lambda_x(r)$ for the equivalent closed $\ell^\infty$ ball. If $x$ is the origin, we abbreviate $B(r) = B_x(r)$ and $\Lambda(r) = \Lambda_x(r)$. We write $\mathbb{S}^d = \partial B(1)$ for the Euclidean unit sphere in $\R^{d+1}$. 

For non-empty $A,B\subseteq \R^d$, we let $d(A,B) = \inf\{|x-y| \, : \, x \in A, y \in B \}$ denote the Euclidean distance between $A$ and $B$ (with $d(x,B)$ standing for $d(\{x\},B)$, $x \in \R^d$). For a non-empty set $D \subseteq \R^d$, we write $\mathrm{conv}(D)$ for its convex hull, $\mathrm{int}(D)$ for its interior, $\bar{D}$ for its closure, $\mathrm{diam}(D) = \sup\{|x-y| \, : \, x,y \in D \}$ for its diameter, and define for $\delta > 0$ the set $D^{+\delta} = \{ x \in \R^d: d(x,D) \le \delta \}$. We also write $D^{\text{fill}} = D \cup \bigcup_{i\in I} G_i$, where $(G_i)_{i \in I}$ is the collection of connected components of $D^c$ which are bounded, and  $\partial^\mathrm{out} D = \partial D^{\text{fill}}$ for its outer boundary.

For a signed measure $\nu$ on a space $(S,\mathcal{S})$, we write $|\nu|$ for the total variation norm of $\nu$ evaluated at $S$, i.e.~the total mass of $\nu$ if $\nu \geq 0$. We use $\mathcal{H}_d$ to denote the $d$-dimensional Hausdorff measure, normalised to coincide with the surface area measure for smooth surfaces. We  abbreviate $\mathcal{H}_1(U)$ by $\mathrm{Len}(U)$, for $U \subseteq \R^d$, $d \geq 2$. We denote by $\gamma_d = \mathcal{H}_d(\mathbb{S}^{d}) = 2\pi^{\frac{d+1}{2}}/{\Gamma(\frac{d+1}{2})}$ the surface area of $\mathbb{S}^d$ (with $\gamma_0 = 2$). 

For functions $f, g: \R \rightarrow (0,\infty)$, we write $f \sim g$ if $\lim_{x \to \infty} f(x)/g(x) = 1$, $f = o(g)$ (or $f \ll g$) if $\lim_{x \to \infty} f(x)/g(x) = 0$, and $f \asymp g$ if there are constants $c, C > 0$ such that $cg(x) \leq f(x) \leq Cg(x)$ (and use the same notation for functions $f, g : \Z^d \rightarrow (0,\infty)$ or $f,g : \R^d \rightarrow (0,\infty)$). 

Finally, we will use two notions of connection by paths. In $\R^d$, a path in $U \subseteq \R^d$ connecting $A \subseteq \R^d$ and $B \subseteq \R^d$ is a continuous function $\gamma : [0,1] \rightarrow U$ with $\gamma(0) \in A$ and $\gamma(1) \in B$. In $\Z^d$, a path in $U \subseteq \Z^d$ connecting $A \subseteq \Z^d$ and $B \subseteq \Z^d$ is a map $\gamma : \{0,...,N\} \rightarrow U$ (with $N$ a non-negative integer) with $\gamma(0) \in A$, $\gamma(N) \in B$, and $|\gamma(j) - \gamma(j-1)| = 1 $, $1 \leq j \leq N$.

\subsection{A first description of our results}
\label{subsec:First-Description}
We first present our results in the special case of Cauchy fields in dimension $d=2$, for which they are simplest to state and most complete. In the next subsection we present extensions to general fields in dimension $d \ge 2$.

\smallskip
We begin by formalising the notion of \textit{$\alpha$-Riesz minimal surfaces}. For $\alpha \in (0,d)$ and a non-empty compact set $D \subset \R^d$, the \textit{$\alpha$-Riesz capacity} of $D$ is the quantity
\begin{equation}
    \label{e:cap}
 (\mathrm{Cap}_{\alpha}(D))^{-1} =  \inf_{\nu \in \mathcal{P}(D)} \iint |x-y|^{-\alpha} \, \nu(\mathrm{d} x) \nu(\mathrm{d}y) .
 \end{equation}
 This coincides with the harmonic capacity~\eqref{eq:Harmonic-capacity} in the case $\alpha = d-2$.

 \smallskip
Let $\varnothing \neq D^1 \subseteq D^2 \subset \R^d$ be compact sets, with $D^2$ simply connected. A \textit{cut-set separating $D^1$ and $D^2$} is a compact set $S \subset \R^d$ such that every path connecting $\partial D^1$ and $\partial D^2$ intersects~$S$, meaning that for any continuous $\gamma : [0,1] \rightarrow \R^d$ with $\gamma(0) \in \partial D^1$ and $\gamma(1) \in \partial D^2$, we have $\gamma[0,1] \cap S \neq \varnothing$. Let $\mathcal{C}(D^1,D^2)$ be the collection of cut-sets separating $D^1$ and $D^2$. For $\alpha \in (0,d-1]$, the \textit{disconnection cost} is
\begin{equation}
    \label{e:i}
    \mathcal{I}_\alpha(D^1,D^2) := \begin{cases} 
    \inf_{S \in \mathcal{C}(D^1,D^2)} \mathrm{Cap}_\alpha(S), & \alpha \in (0,d-1), \\
     \inf_{S \in \mathcal{C}(D^1,D^2)}  \gamma_{d-2}^{-1} \mathcal{H}_{d-1}(S), & \alpha = d-1 ,
     \end{cases}
    \end{equation}
     where we recall that $\mathcal{H}_{d-1}$ is the Hausdorff (surface area) measure. We refer to a minimiser in \eqref{e:i} as an \textit{($\alpha$-Riesz) minimal cut-set} whenever it exists; typically these will not be unique.

    \smallskip
     We extend these definitions to $D^2 = \R^d$ by defining $\mathcal{C}(D^1,\mathbb{R}^d) := \bigcup_{R > r_{0,+}} \mathcal{C}(D^1,B(R))$, where $r_{0,+}$ is the radius of the smallest Euclidean ball centred at the origin that contains $D^1$. In the latter case we refer to $\mathcal{C}(D^1,\mathbb{R}^d)$ as the collection of cut-sets \textit{surrounding} $D^1$, and also refer to a minimiser in \eqref{e:i} (with $D^2$ replaced by $B(R)$ for some $R > r_{0,+}$), if it exists, as an \textit{($\alpha$-Riesz) minimal surface}. In the regime $\alpha = d-1$, these coincide with classical notions of minimal surfaces; we include the normalising constant $\gamma_{d-2}^{-1}$ to ensure consistency as $\alpha \uparrow d-1$ (see Proposition~\ref{p:hom}). 

\smallskip 
We expect a minimal cut-set/surface to exist in wide generality, and to `continuously interpolate' between the outer boundary $\partial^\mathrm{out} D^1$ (if $\alpha \in (0, d-2]$) and the classical minimal surface (if $\alpha = d-1)$. However our rigorous understanding is rather limited, and can be summarised as follows:

\begin{proposition}[Properties of minimal cut-sets/surfaces] $\,$
\label{p:mincut}
Let $d\geq 2$ and $\varnothing \neq D^1 \subseteq D^2 \subset \R^d$ be compact sets, with $D^2$ simply connected.
\begin{enumerate}
    \item If $D^1$ is convex,  the boundary $\partial D^1$ is a minimal cut-set. More generally, if a minimal cut-set exists, there is a minimal cut-set contained in $\mathrm{conv}(D^1)$.
    \item The disconnection cost $\mathcal{I}_\alpha(D^1,D^2)$ is independent of $D^2$ as soon as $D^2$ is sufficiently large. More precisely, if $\mathrm{conv}(D^1) \subseteq D^2$, then
    \[  \mathcal{I}_\alpha(D^1,\mathrm{conv}(D^1)) = \mathcal{I}_\alpha(D^1,D^2)  = \mathcal{I}_\alpha(D^1,\R^d) . \]
    \item If $\alpha \le d-2$, the outer boundary $\partial^{\mathrm{out}} D^1$ is a minimal cut-set. 
    \item There exists a constant $c = c_{d,\alpha} >  0$ such that
    \[c^{-1} r_-^\alpha  \le \mathcal{I}_\alpha(D^1,D^2) \le c r_+^\alpha, \]
    where $r_-$ and $r_+$ denote respectively the radius of the largest Euclidean ball contained in $D^1$, and the radius of the smallest Euclidean ball that contains $D^1$.
    \item If $D^1$ and $D^2$ are smooth compact domains and $D^1 \subset \mathrm{int}(D^2)$, then minimal cut-sets can be approximated by the outer boundaries of smooth compact domains. More precisely,
    \begin{equation}
    \label{e:i2}
    \mathcal{I}_\alpha(D^1,D^2) = \begin{cases} 
    \inf_{S \in \mathcal{C}_0(D^1,D^2)} \mathrm{Cap}_\alpha(S), & \alpha \in (0,d-1), \\
     \inf_{S \in \mathcal{C}_0(D^1,D^2)}  \gamma_{d-2}^{-1} \mathcal{H}_{d-1}(S), & \alpha = d-1 ,
     \end{cases}
    \end{equation}
    where $\mathcal{C}_0(D^1,D^2) \subseteq \mathcal{C}(D^1,D^2)$ is the subset of cut-sets of the form $S = \partial^{\mathrm{out}} D$ for $D$ a smooth compact domain such that $D^1 \subset \mathrm{int}(D)$ and $D \subset \mathrm{int}(D^2)$.
    \item If $d=2$, $D^1$ is a smooth compact domain that is connected, and $\mathrm{conv}(D^1) \subseteq D^2$, then
    \[ \lim_{\alpha \uparrow 1} (1-\alpha)^{-1} \mathcal{I}_\alpha(D^1,D^2) =  \mathcal{I}_1(D^1,D^2) = \frac{L}{2},   \]
    where $L = \mathrm{Len}(\partial \mathrm{conv}(D^1))$.
\end{enumerate}
\end{proposition}
    
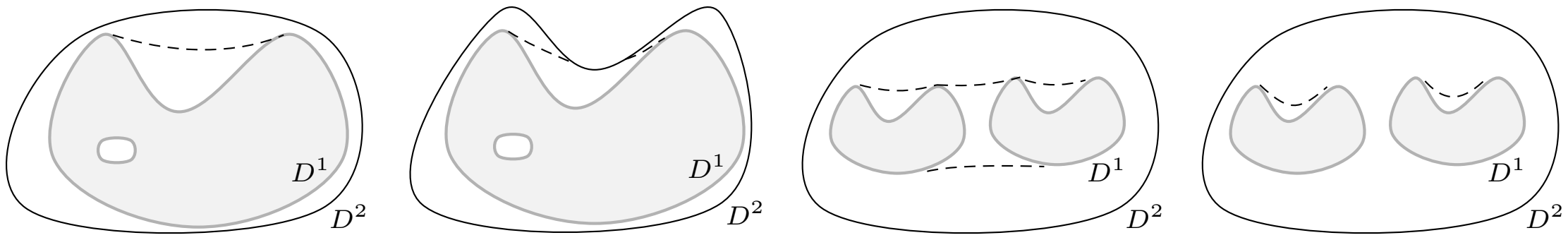
\begin{figure}[ht]
\begin{tikzpicture}[scale=0.9]
\filldraw[fill=gray!10, draw=gray!60, thick]  plot [smooth cycle, tension=0.7] coordinates {(0.5,0.5) (1,1.8) (1.8,1) (3,1.8) (3.5,0.5) (2,-0.2)};
 \filldraw[fill=white!30, draw=gray!60, thick]   plot [smooth cycle, tension=0.7] coordinates {(1,0.5) (1,0.7) (1.3,0.7) (1.3,0.5)  };
\draw  plot [smooth cycle, tension=0.7] coordinates {(0.2,0) (0.8,1.8) (3.3,1.8)   (3.3,0) };
  \draw[densely dashed] (1.11,1.8) .. controls (1.78,1.59) and (2.4,1.6) .. (2.89,1.8);
  \node[draw=none] at (3.17,0.4) {\tiny{$D^1$}};
  \node[draw=none] at (3.57,-0.09) {\tiny{$D^2$}};
\end{tikzpicture}
\hspace{-0.3cm}
\begin{tikzpicture}[scale=0.9]
\filldraw[fill=gray!10, draw=gray!60, thick]  plot [smooth cycle, tension=0.7] coordinates {(0.5,0.5) (1,1.8) (1.8,1) (3,1.8) (3.5,0.5) (2,-0.2)};
 \filldraw[fill=white!30, draw=gray!60, thick]   plot [smooth cycle, tension=0.7] coordinates {(1,0.5) (1,0.7) (1.3,0.7) (1.3,0.5)  };
\draw  plot [smooth cycle, tension=0.7] coordinates {(0.2,0) (1,2) (2,1.4) (3.3,2)   (3.3,0) };
  \draw[densely dashed] (1.1,1.8) .. controls (1.29,1.68) and (1.47,1.6) .. (1.8,1.46);
  \draw[densely dashed] (2.32,1.51) .. controls (2.52,1.57) and (2.6,1.66) .. (2.73,1.73);
   \node[draw=none] at (3.17,0.4) {\tiny{$D^1$}};
  \node[draw=none] at (3.57,-0.09) {\tiny{$D^2$}};
\end{tikzpicture}
\hspace{-0.3cm}
\begin{tikzpicture}[scale=0.9]
\filldraw[fill=gray!10, draw=gray!60, thick,scale=0.45,shift={(0.2,1)}]  plot [smooth cycle, tension=0.7] coordinates {(0.5,0.5) (1,1.8) (1.8,1) (3,1.8) (3.5,0.5) (2,-0.2)};
\filldraw[fill=gray!10, draw=gray!60, thick,scale=0.45,shift={(3.9,1.2)}]  plot [smooth cycle, tension=0.7] coordinates {(0.5,0.5) (1,1.8) (1.8,1) (3,1.8) (3.5,0.5) (2,-0.2)};
\draw  plot [smooth cycle, tension=0.7] coordinates {(0.2,0) (0.8,1.8) (3.3,1.8)   (3.3,0) };
  \draw[densely dashed] (0.6,1.28) .. controls (0.9,1.2) and (1.1,1.2) .. (1.4,1.28);
   \draw[densely dashed] (1.4,1.28) .. controls (1.7,1.27) and (1.9,1.26) .. (2.27,1.36);
  \draw[densely dashed] (2.32,1.33) .. controls (2.52,1.27) and (2.7,1.26) .. (2.95,1.33);
  \draw[densely dashed] (1.3,0.38) .. controls (1.5,0.43) and (1.9,0.45) .. (2.52,0.43);
   \node[draw=none] at (3.17,0.4) {\tiny{$D^1$}};
  \node[draw=none] at (3.57,-0.09) {\tiny{$D^2$}};
\end{tikzpicture}
\hspace{-0.3cm}
\begin{tikzpicture}[scale=0.9]
\filldraw[fill=gray!10, draw=gray!60, thick,scale=0.45,shift={(0.2,1)}]  plot [smooth cycle, tension=0.7] coordinates {(0.5,0.5) (1,1.8) (1.8,1) (3,1.8) (3.5,0.5) (2,-0.2)};
\filldraw[fill=gray!10, draw=gray!60, thick,scale=0.45,shift={(3.9,1.2)}]  plot [smooth cycle, tension=0.7] coordinates {(0.5,0.5) (1,1.8) (1.8,1) (3,1.8) (3.5,0.5) (2,-0.2)};
\draw  plot [smooth cycle, tension=0.7] coordinates {(0.2,0) (0.8,1.8) (3.3,1.8)   (3.3,0) };
  \draw[densely dashed] (0.6,1.28) .. controls (0.9,1) and (1,1) .. (1.3,1.26);
  \draw[densely dashed] (2.32,1.32) .. controls (2.52,1.1) and (2.7,1.1) .. (2.94,1.33);
   \node[draw=none] at (3.17,0.4) {\tiny{$D^1$}};
  \node[draw=none] at (3.57,-0.09) {\tiny{$D^2$}};
\end{tikzpicture}
\caption{In the regime $\alpha \in (d-2,d-1]$, if $D^1$ is non-convex then a portion of the minimal cut-set may lie outside $D^1$ (dashed line). A portion of the minimal cut-set may also lie on $\partial D^2$ (second panel), and the minimal cut-set need not be connected (fourth panel). The parameter $\alpha$ is smaller in the fourth panel compared to the third. These figures are illustrative only.}
\label{f:mcs}
\end{figure}

Since $S = \partial^\mathrm{out} D^1$ is a candidate cut-set in $\mathcal{C}(D^1,D^2)$, it always holds that 
    \begin{equation}
        \label{e:ineq}
    \mathcal{I}_\alpha(D^1,D^2) \le \begin{cases} 
   \mathrm{Cap}_\alpha( \partial^\mathrm{out}  D^1), & \alpha \in (0,d-1), \\
   \gamma_{d-2}^{-1} \mathcal{H}_{d-1}( \partial^\mathrm{out}  D^1), & \alpha = d-1.
     \end{cases}  
     \end{equation}
     By Proposition \ref{p:mincut}, \eqref{e:ineq} is an equality if $\alpha \le d-2$ or $D^1$ is convex. On the other hand, for every $\alpha \in (d-2,d-1]$ we construct examples (see Lemma \ref{l:mscounter}) showing that \eqref{e:ineq}  can be strict for non-convex $D^1$. Hence an $\alpha$-Riesz cut-set/minimal surface can genuinely differ from the outer boundary $ \partial^\mathrm{out}  D^1$ in this regime. See Figure \ref{f:mcs} for an illustration.

\smallskip

\smallskip
We can now state our main results for planar Cauchy fields, showing how disconnection probabilities are determined by $\alpha$-Riesz minimal surfaces:

\begin{theorem}[Planar Cauchy fields]
\label{t:simple}
Let $d=2$, $\alpha \in (0,1]$, and let $f$ be the smooth centred Gaussian field on $\R^2$ with covariance $K(x) = (1 + |x|^2)^{-\alpha/2}$. Let $D^1 \subset D^2 \subset \R^2$ be smooth compact domains with $D^1 \subset \mathrm{int}(D^2)$ and $D^2$ simply connected; in the case $\alpha = 1$ we further assume that $D^1$ is connected and $\mathrm{conv}(D^1) \subseteq D^2$. Then for every $\ell > 0$, as $R \to \infty$,
\[ -\log \P \big[ \textup{Dis}_R(D^1,D^2; \ell) \big]  \sim   \frac{\ell^2 \mathcal{I}_{\alpha}(D^1,D^2)  R^\alpha ( 2 \log R)^{- \id_{\{\alpha = 1\}} }  }{2 }  .\]
\end{theorem}

\begin{remarks} $\,$

\begin{enumerate}  
\item For planar Cauchy fields the critical level is $\ell_c = 0$ \cite{mrv23}, as a special consequence of the self-duality of smooth isotropic planar Gaussian fields.

\item In the $\alpha = 1$ case of Theorem \ref{t:simple}, we can replace $\mathcal{I}_{\alpha}(D^1,D^2)$ with (half of) the boundary length of the convex hull of $D^1$ (see Proposition \ref{p:mincut}). We need the extra assumption that $D^1$ is connected and $\mathrm{conv}(D^1) \subseteq D^2$ for technical reasons; in particular we require the (classical) minimal surface separating $D^1$ and $D^2$ to coincide with $\partial \mathrm{conv}(D^1)$.

\item   For general fields in dimension $d \ge 2$ we expect analogous asymptotics throughout the regime $\alpha \in (0,d-1]$. More precisely, we expect that, if $K(x) \sim |x|^{-\alpha}$, then for every $\ell > \ell_c$, one has the asymptotics for $R \rightarrow \infty$,
\begin{equation}
\label{eq:General-result-Rem-1.3}
      -\log \P \big[ \textup{Dis}_R(D^1,D^2; \ell) \big]  \sim   \frac{(\ell-\ell_c)^2 \mathcal{I}_{\alpha}(D^1,D^2)  R^\alpha ( \gamma_{d-2} \log R)^{- \id_{\{\alpha = d-1\}} }  }{2} . 
      \end{equation}
In the next subsection we provide in Theorems~\ref{t:gen1} and~\ref{t:gen2} asymptotic upper and lower bounds on the probability on the left-hand side of~\eqref{eq:General-result-Rem-1.3} 
in each of the cases
\[ \hspace{-4cm}  \begin{cases}
   & \text{(i) $\alpha \in (0,d-2]$,} \\
    &\text{(ii) $D^1$ convex, and} \\
    &
    \text{(iii)  $d=2$ and $\alpha \in (0,1]$}.
    \end{cases}
\]
If the phase transition is \textit{sharp} (see below~\eqref{eq:Crit-par}), which is plausible but in general open, these bounds coincide and establish~\eqref{eq:General-result-Rem-1.3}. In the remaining case $(d \ge 3$, $\alpha \in (d-2,d-1)$, and $D^1$ non-convex) we prove that $R^\alpha$ is the correct order of decay without identifying the leading constant; see Theorem~\ref{t:order}.

\item  In the regime $\alpha = d-1$, the logarithmic correction in~\eqref{eq:General-result-Rem-1.3} is due to the local non-integrability of $|x|^{-(d-1)}$ on a smooth hypersurface of dimension $d-1$. Related to this, the appearance of the surface area in the disconnection cost is due to the \textit{uniformisation} of the $\alpha$-Riesz potential theory of smooth hypersurfaces as $\alpha \uparrow d-1$ (see \cite{ch09} and Appendix \ref{a:hom}). This is reminiscent of similar phenomena identified in \cite{grs22,ms24}.

 \item For fields with decay exponent $\alpha > d-1$, it is conjectured in \cite{sev22} that the disconnection asymptotics are of surface-order $\asymp R^{d-1}$ (and proved in the same reference for a class of fields with $\alpha > d$). It is unclear whether the leading-order constant is given by the Wulff construction throughout the regime $\alpha > d-1$.
 
\item  We restrict $D^1$ and $D^2$ to be smooth compact domains mainly for simplicity. In fact, using approximation arguments (see, e.g., Lemma \ref{l:contright} and Lemma \ref{l:approxwithin}), Theorem \ref{t:simple} (as well as the more general Theorems \ref{t:gen1}--\ref{t:order} below) could be extended to, e.g., piecewise smooth and Lipschitz domains.

\end{enumerate}
\end{remarks}

\subsection{General results}

We now present our results for general fields in dimension $d \ge 2$. To state these, we introduce standard assumptions on the Gaussian field $f$. Throughout we assume that $f$ is a continuous centred stationary Gaussian field on $\mathbf{T}$, with $\mathbf{T} \in \{\Z^d,\R^d\}$ (governed by a probability measure $\mathbb{P}$) with covariance kernel $K$, defined by $K(x) = \mathbb{E}[f(0)f(x)]$, $x \in \mathbf{T}$, satisfying
\begin{equation}
    \label{e:kdecay}
K(x) \sim c |x|^{-\alpha}, \qquad \text{as }|x| \rightarrow \infty,
\end{equation}
for some $\alpha \in (0,d)$ and $c > 0$. Without loss of generality we assume that $c = 1$, since the general case can be obtained by rescaling. We refer to  $\mathbf{T} = \Z^d$  and $\mathbf{T} = \R^d$ as the \textit{discrete} and \textit{continuous} cases respectively. We emphasise that we do \textit{not} assume that $K \ge 0$.

\smallskip
To state our results we assume the existence of a suitable \textit{square-root} of the kernel. Depending on whether we work in the discrete or continuous case, we use the notation $u \star v$ to denote either $\sum_{z \in \Z^d} u(z)v(\cdot - z)$, or $\int u(z) v(\cdot - z) \mathrm{d}z$, whenever the expression under the sum (resp.~integral) is absolutely summable~ (resp.~integrable).

\begin{assumption}[Square-root]
\label{a:sr}
There exists $q \in L^2(\mathbf{T})$, with $q(-x) = q(x)$ for all $x \in \mathbf{T}$, such that $K = q \star q$. Moreover as $|x| \to \infty$, one has
\[ q(x) \sim  \mu^{-1/2}|x|^{-(d+\alpha)/2}, \] 
where $\mu = \mu_{d,\alpha} > 0$ is the constant $\mu = \int |u|^{-(d+\alpha)/2} |u-v|^{-(d+\alpha)/2} \, \mathrm{d}u$ for arbitrary $v \in \mathbb{S}^{d-1}$. 
\end{assumption}

The choice of $\mu$ ensures that (via a change of variables and dominated convergence), as $|x| \to \infty$,
\begin{align*} |x|^\alpha K(x)  & = |x|^\alpha \int q(u) q(u-x) \,\mathrm{d}u = \mu^{-1}  \int \frac{q(u |x| )}{\mu^{-1/2} |x|^{-(d-\alpha)/2}} \frac{q( (u- (x / |x|)|x| )}{\mu^{-1/2} |x|^{-(d-\alpha)/2}} \, \mathrm{d}u \\
& \to \mu^{-1} \int |u|^{-(d+\alpha)/2} |u-v|^{-(d+\alpha)/2} \, \mathrm{d}u =  1   .
\end{align*}

\smallskip 
The existence of a decomposition $K = q\star q$ is equivalent to the existence of a \textit{white noise representation} $f \stackrel{d}{=} q \star W$, where $W$ denotes white noise on $\mathbf{T}$ (with $\stackrel{d}{=}$ denoting equality in distribution). It is also equivalent to the spectral measure (i.e.\ the finite measure $\mu$ on $\mathbb{R}^d$ whose Fourier transform $\mathcal{F}[\mu]$ is $K$) having a density $\mathcal{F}[q]^2$.

\smallskip
In the continuous case we further impose some minimal regularity:

\begin{assumption}[Regularity]
\label{a:reg}
Let $q$ be as in Assumption \ref{a:sr}. In the continuous case we assume that $q$ is $C^3$-smooth, and $\partial^k q \in L^2(\R^d)$ for each multi-index $|k| = 1$. 
\end{assumption}

\smallskip
The regularity in Assumption \ref{a:reg} ensures that the field $f$ is $C^2$-smooth almost surely. Under some minimal additional assumptions (e.g.\ the spectral density has an open set in its support) it also ensures that for any $\ell \in \R$, $\{f = \ell\}$ almost surely consists of a collection of $C^2$-smooth hypersurfaces (see \cite[Corollary A.3]{mui24}). However we do no use this latter property in the present article.

\smallskip
Following \cite{ms24}, the white noise representation $f \stackrel{d}{=} q \star W$ guaranteed by Assumption \ref{a:sr} can be used to derive a \textit{local-global decomposition} of the field (see Section \ref{s:lgd}). Roughly speaking, this states that we may decompose $f = f_L + g_L$ into a \textit{local field} $f_L$ which is $L$-range dependent, and a \textit{global field} $g_L$ which ‘carries’ the covariance structure on scales $\gg L$. We emphasise that $f_L$ and $g_L$ need \textit{not} be independent, which makes the decomposition quite general compared to the `harmonic average'-type decompositions commonly used to analyse the GFF (e.g.\ \cite{szn15,nit18,grs22}), and also more general than the `multi-scale' decompositions that appear in \cite{mui24,sch24}.

\smallskip
In fact, the existence of a suitable local-global decomposition can replace Assumptions \ref{a:sr} and \ref{a:reg} in all of our results (see Remark \ref{r:locglo}). In Section \ref{s:ex} we give examples of fields satisfying this decomposition, which include the GFF, the Gaussian membrane model, and Cauchy fields. In the latter example we do not  verify Assumptions \ref{a:sr} and \ref{a:reg} directly, although we believe they are satisfied.

\smallskip
For the rest of the section we suppose that $f$ satisfies Assumptions \ref{a:sr} and \ref{a:reg}, or alternatively that $f$ has a local-global decomposition as defined in Section \ref{s:lgd}.

\smallskip
As is standard in the literature on strongly correlated percolation models \cite{szn15,nit18,szn19,cn20,ms24}, we introduce auxiliary critical levels $\ell^\ast_c$ and $\widehat{\ell}_c$ delimiting \textit{strongly subcritical} and \textit{strongly supercritical} regimes respectively.

\smallskip
\noindent \textit{Strongly subcritical regime.} For $\ell \in \R$ and $R > 0$, let $\textrm{Ann}_{\ell}(R)$ denote the \textit{annulus crossing} event that $\{f \le \ell\}$ contains a path connecting $ \Lambda_R$ and $ \Lambda_{2R}^c$. Then
\begin{equation}
\label{eq:Strongly-subcritical-def}
\ell^\ast_c  := 
\begin{cases}   
  \sup \big\{ \ell \in \R :  \lim_{R \to \infty} \P[\textrm{Ann}_{\ell}(R) ]= 0 \big\}, & \text{if } \alpha \in (0,d-1) ,  \\ 
  \sup \big\{ \ell \in \R :  \lim_{R \to \infty} - \tfrac{\log \P[\textrm{Ann}_{\ell}(R) ]}{ \log R} = \infty \big\}, &  \text{if } \alpha = d-1.
\end{cases}
\end{equation} 

\noindent \textit{Strongly supercritical regime.}
For $\ell,\ell' \in \R$ with $\ell > \ell'$ and $R > 0$, let $\mathrm{LocUni}_{\ell,\ell'}(R)$ denote the \textit{local existence and (sprinkled) uniqueness} event that $\{ f \le \ell'\} \cap \Lambda_R$ contains a component of diameter $\ge R/10$, and any two components of diameter $\ge R/10$ in, respectively, $\{ f \le \ell'\} \cap \Lambda_R$ and $\{ f \le \ell'\} \cap (\pm R\mathrm{e}_i + \Lambda_R)$, for any $i \in \{1,...,d\}$ (with $(\mathrm{e}_i)_{i= 1}^d$ the canonical basis of $\R^d$), are connected in $\{ f \le \ell\} \cap \Lambda_{2R}$. Then
\begin{equation}
\label{eq:Strongly-supercritical-def}
\widehat{\ell}_c := \begin{cases} \inf \big\{ \ell' \in \R : \forall \ell > \ell', \lim_{R \to \infty}  - \tfrac{\log  \P[\mathrm{LocUni}^c_{\ell, \ell'}(R) ]}{ \log R} = \infty \big\} , & \text{if } \alpha \in (0,d-1), \\   \inf  \big\{ \ell' \in \R :  \forall \ell > \ell', \liminf_{R \to \infty}  \tfrac{\log ( -  \log  \P[\mathrm{LocUni}^c_{\ell,\ell'}(R) ] )}{ \log R} > \tfrac{1}{2}  \big\} ,  & \text{if } \alpha = d-1.
\end{cases} 
\end{equation} 
Note that we demand stronger quantitative decay rates in the regime $\alpha = d-1$: for the parameter $\ell^*_c$ corresponding to the strongly subcritical regime, we require a super-polynomial decay in second line of~\eqref{eq:Strongly-subcritical-def}; for the parameter $\widehat{\ell}_c$ corresponding to the strongly supercritical regime, we impose a stretched-exponential decay with exponent $>1/2$ in the second line of~\eqref{eq:Strongly-supercritical-def}. This is for technical reasons; we refer to the paragraph below~\eqref{eq:Scales-B} in Section \ref{s:outlineproof} for further comments on these choices.

\smallskip
As a consequence of the local-global decomposition, the finiteness and ordering of these critical levels follows by standard arguments (see, e.g, \cite[Proposition 1.9]{ms24}, \cite[Theorem 2.5]{drs14}, \cite[Remark 5.1]{szn15}):
\begin{equation}
\label{eq:Crit-par}
  -\infty <\ell^\ast_c \le \ell_c \le \widehat{\ell}_c < \infty . 
  \end{equation} 
It is expected that $ \ell_c^\ast = \ell_c =  \widehat{\ell}_c $ in wide generality -- known as the \textit{sharpness of the phase transition} -- however at present this has only been verified for (i) a class of smooth isotropic planar fields that includes the Cauchy fields \cite{mrv23,ms24}, where additionally $\ell_c^\ast = \ell_c =  \widehat{\ell}_c = 0$ (although $\widehat{\ell}_c$ is not formally considered in \cite{mrv23,ms24}, by planar duality we have $\widehat{\ell}_c \le - \ell^\ast_c = 0$), and (ii) the GFF in $d \ge 3$ \cite{dgrs23}, where additionally it is known that $ \ell_c < 0$ (see~\cite{dpr18}). The \textit{subcritical sharpness} $\ell^\ast_c = \ell_c$ has been shown for a wider class of models, including the Gaussian membrane model \cite{mui24}.

\smallskip
We are now ready to state our results. Fix $D^1 \subset D^2 \subset \R^d$ smooth compact domains with $D^1 \subset \mathrm{int}(D^2)$ and $D^2$ simply connected. Our first result establishes asymptotic upper and lower bounds on the disconnection probability, in either the superharmonic regime $(\alpha \in (0, d-2])$ or for convex $D^1$. These bounds match if the critical parameters $\ell^*_c$ and $\widehat{\ell}_c$ coincide. Recall from part (3) of Proposition~\ref{p:mincut} that in both of these regimes the disconnection cost $\mathcal{I}_\alpha(D^1,D^2)$, defined in \eqref{e:i}, is equal to $\mathrm{Cap}_\alpha(\partial D^1)$.

\begin{theorem}[Superharmonic or convex cases]
\label{t:gen1}
Let $d \ge 2$ and suppose either that (i) $\alpha \in (0,d-2]$, or (ii) $\alpha \in (0, d-1)$ and $D^1$ is convex. Then for every $\ell > \ell^\ast_c$,
\[ \liminf_{R \to \infty}  R^{-\alpha}  \log \P[ \textup{Dis}_R(D^1,D^2; \ell) ] \ge -  \frac{ (\ell-\ell^\ast_c)^2   \textup{Cap}_{\alpha}(\partial D^1) }{2}, \]
and for every $\ell > \widehat{\ell}_c$,
\[ \limsup_{R \to \infty}  R^{-\alpha} \log \P[ \textup{Dis}_R(D^1,D^2; \ell) ] \le -  \frac{  (\ell-\widehat{\ell}_c)^2 \textup{Cap}_{\alpha}(\partial D^1) }{2} . \]
\end{theorem}
\noindent In particular, if $ \ell^\ast_c = \ell_c = \widehat{\ell}_c $ as expected, then for every $\ell > \ell_c$,
\[ -\log \P[ \textup{Dis}_R(D^1,D^2; \ell) ]  \sim   \frac{   (\ell-\ell_c)^2    \textup{Cap}_{\alpha}(\partial D^1)  R^\alpha  }{2} , \qquad \text{as }R \rightarrow \infty. \]

\smallskip
Our next result concerns the general case, including the subharmonic regime $\alpha \in (d-2,d-1]$ which witnesses the essential role of $\alpha$-Riesz minimal cut-sets/surfaces. Our lower bound is established in full generality, whereas our upper bound is restricted to the planar case $d=2$:

 \begin{theorem}[General case]
 \label{t:gen2}
If $d \ge 2$ and $\alpha \in (0,d-1]$, then for every $\ell > \ell^\ast_c$
\[ \liminf_{R \to \infty}  R^{- \alpha} (\gamma_{d-2} \log R)^{\id_{\{\alpha=d-1\}}}    \log \P[ \textup{Dis}_R(D^1,D^2; \ell) ] \ge -  \frac{  (\ell-\ell^\ast_c)^2 \mathcal{I}_{\alpha}(D^1,D^2)}{2} . \]
If $d= 2$ and $\alpha \in (0,1)$, then for every $\ell > \widehat{\ell}_c$
\begin{equation}
    \label{e:gen1}
\limsup_{R \to \infty}  R^{-\alpha}  (2 \log R)^{\id_{\{\alpha=1\}}}  \log \P[ \textup{Dis}_R(D^1,D^2; \ell) ] \le -  \frac{  (\ell-\widehat{\ell}_c)^2 \mathcal{I}_{\alpha}(D^1,D^2) }{2} . 
\end{equation} 
If $d = 2$ and $\alpha = 1$,~\eqref{e:gen1} holds if we further assume that $D^1$ is connected and $\mathrm{conv}(D^1) \subseteq D^2$.
 \end{theorem}
\noindent In particular, if $d=2$, $\alpha \in (0,1]$, and if $  \ell^\ast_c = \ell_c = \widehat{\ell}_c $ as expected (and verified for, e.g., planar Cauchy fields \cite{mrv23,ms24}), then for every $\ell > \ell_c$,
\begin{equation*}
    -\log \P[ \textup{Dis}_R(D^1,D^2; \ell) ]  \sim   \frac{  (\ell-\ell_c)^2 R^\alpha  (2 \log R)^{-\id_{\{\alpha=1\}}}     \mathcal{I}_{\alpha}(D^1,D^2) }{2} . \end{equation*}

\smallskip
In the remaining regimes we establish an upper bound with non-optimum constant:

\begin{theorem}[Order of decay]
\label{t:order}
Let $d \ge 2$ and $\alpha \in (0,d-1)$. Then there exists a $c = c_{d,\alpha} > 0$ such that, for every $\ell > \widehat{\ell}_c$,
\[ 
\limsup_{R \to \infty}  R^{-\alpha}  \log \P[ \textup{Dis}_R(D^1,D^2; \ell) ] \le -  \frac{ c  (\ell-\widehat{\ell}_c)^2  r_-^\alpha }{2} .  \]
 \end{theorem}
Combining with the lower bound in Theorem \ref{t:gen2} yields the \textit{log-asymptotic order} of disconnection probabilities throughout the regime $d \ge 2$ and $\alpha \in (0,d-1)$: for every $\ell > \widehat{\ell}_c$,
\[ -\log \P \big[ \textup{Dis}_R(D^1,D^2; \ell) \big]  \asymp      R^\alpha  .  \]

 \begin{remarks} 
 \label{r:extend}
 $\,$
     \begin{enumerate}
         
\item Our results support (and in many cases confirm) an emergent \textit{universality} for disconnection probabilities in strongly correlated percolation models: if $\alpha \le d-1$, the leading-order decay is determined solely by the index $\alpha$ and not by local properties of the field. This is similar to the universality recently established for certain other events of percolation-type \cite{ms24,ffm26}. As mentioned above, for $\alpha > d-1$ we no longer expect this universality.

\item As in \cite{ms24,ffm26}, our methods could also handle slowly varying oscillations in the correlation. We have chosen to assume $K(x) \sim |x|^{-\alpha}$ for simplicity. 

\item In the regime $\alpha \in (d-2, d-1)$ our methods would allow us to obtain the following upper bound in every dimension $d \ge 2$. For $\delta,\eta > 0$, we define $ \mathcal{C}^{\delta,\eta}(D^1,D^2) \supseteq \mathcal{C}(D^1,D^2)$ to be the collection of compact sets $S$ such that there exists a collection $(B_i)_{i= 1}^I$ with $I \leq \eta \delta^{-\alpha}$ of translated copies of the Euclidean ball $B(\delta)$ such that  $S' \subseteq S \cup (\bigcup_{i=1}^I B_i)$ for some $S' \in \mathcal{C}(D^1, D^2)$. Then we can show that, for every $\ell > \widehat{\ell}_c$,
\[ \limsup_{R \to \infty}  R^{-\alpha}   \log \P[ \textup{Dis}_R(D^1,D^2; \ell) ] \le -  \frac{  (\ell-\widehat{\ell}_c)^2 \widehat{\mathcal{I}}_{\alpha}(D^1,D^2) }{2},  \]
where $\widehat{\mathcal{I}}_{\alpha}(D^1,D^2) \le \mathcal{I}_{\alpha}(D^1,D^2)$ is defined as
\[ \widehat{\mathcal{I}}_{\alpha}(D^1,D^2) = \liminf_{\delta \to 0} \liminf_{\eta \to 0}  \inf_{S \in \mathcal{C}^{\delta, \eta}(D^1,D^2)} \mathrm{Cap}_\alpha(S) .  \]
In words, $\widehat{\mathcal{I}}_{\alpha}(D^1,D^2)$ is the minimal capacity among sets which include a cut-set \textit{after adding copies of a small ball $B(\delta)$ of negligible total volume} $\ll \delta^{d-\alpha}$. It is an interesting question whether in fact $\widehat{\mathcal{I}}_{\alpha}(D^1,D^2) = \mathcal{I}_{\alpha}(D^1,D^2)$ in general. While we do not formally show this, we expect that our methods could be used to establish this if either (i) $\alpha \in (0,d-2])$, (ii) $d=2$ and $\alpha \in (0,1)$, or (iii) $D^1$ is convex.

\item Interestingly, our methods do not appear to be strong enough to extract the leading order log-asymptotics in the regime $\alpha = d-1$, $d \ge 3$, in which we expect a logarithmic correction to arise (c.f.\ \eqref{eq:General-result-Rem-1.3}). See further comments in Section \ref{s:outlineproof}.

\end{enumerate}
 \end{remarks}

\subsection{Outline of the proof} 
\label{s:outlineproof}
Let us briefly sketch our proof, which will also explain why we restrict to $d=2$ in our general upper bounds on the disconnection probability in Theorem~\ref{t:gen2}, and also why we omit the case $\alpha = d-1$ from Theorem \ref{t:gen1}, even for convex domains.

\smallskip
As usual in large deviation analysis, the main challenge is to establish an upper bound on the disconnection probability, which must simultaneously control all possible strategies that enable disconnection. Following \cite{szn15,nit18}, there are two main steps to the proof. The first is to implement a \textit{coarse graining} procedure (see Section \ref{s:cg}), which allows to estimate the cost of disconnection by the event that the \textit{global part} of the field has an exceedence in each one of a \textit{collection} of boxes that form a \textit{porous interface}. This interface is a (sparse) collection of boxes on some well-chosen mesoscopic scale $1 \ll L \ll R$ which form an approximate cut-set in the sense that, if one `thickens' the boxes on a certain larger scale $\widehat{L}$ satisfying $R \gg \widehat{L} \ge  L $, then the collection of thickened boxes forms a genuine cut-set. 

\smallskip
We enact two distinct coarse graining procedures to extract the porous interface depending on the regime. In the regime $\alpha \in (0, d-1)$ we use a \textit{two-scale} coarse graining using scales
\begin{equation}
\label{eq:Scales-A}
R \approx \widehat{L}  \gg L \approx R^{1 - \frac{\alpha}{d-1} }. \end{equation}
This closely follows an approach introduced in~\cite{ns20}, later adapted to the context of GFF level-set percolation in~\cite{nit18}, 
 
The two-scale scheme becomes ineffective in the regime $d=2$ and $\alpha = 1$. Instead we use a \textit{one-scale} coarse graining, similar to in~\cite{szn15}, using scales
  \begin{equation}
  \label{eq:Scales-B}
 R \gg \widehat{L} \asymp L  = R^{o(1)}  
 \end{equation}
  (or put differently, the thickening occurs `on the same scale'). This harnesses the availability of certain `non-convex' projection arguments that are specific to dimension $d=2$.

\smallskip
In the regime $\alpha \in (0, d-1)$, the fact that $L$ grows polynomially with $R$ makes the scheme work with weak (merely super-polynomial) a priori input from our definition of the threshold for the strongly supercritical regime $\widehat{\ell}_c$, see~\eqref{eq:Strongly-supercritical-def}. By contrast, if $\alpha = d-1$, the scheme requires us to take $L= R^{o(1)}$, and stronger (stretched-exponential) a priori input.

\smallskip
Once one has extracted the porous interface, standard Gaussian estimates (see Proposition \ref{p:exceed2}) allow us to bound the probability of disconnection in terms of the \textit{capacity} of the porous interface. One important difference to \cite{szn15,nit18} is that the relevant notion of capacity that arises is the $\alpha$-Riesz capacity, not the harmonic capacity as in \cite{szn15,nit18}.

\smallskip
The second step is to apply certain \textit{solidification} estimates for the porous interfaces, showing that their ($\alpha$-Riesz) capacity can asymptotically be well-approximated by the capacity of the associated (genuine) cut-set (see Section \ref{s:solid}). Crucially, we need these estimates to hold uniformly over a large class of candidate porous interfaces, regardless of how rough or brittle they are. Here our arguments again diverge depending on the regime:
\begin{itemize}
\item In the case $d=2$, $\alpha \in (0,1)$, the uniform control is provided by a novel Beurling-type estimate on the $\alpha$-harmonic measure, see Section \ref{ss:be}, which harnesses a connection between Riesz potential theory and symmetric stable processes.
\item For convex $D^1$ we bypass the need for uniform estimates by using projection arguments; these already suggest that the minimal cut-set is $\partial^\mathrm{out} D^1$, so we can leverage the smoothness of $D^1$ to enact solidification. The case $d=2$ and $\alpha = 1$ is treated in a similar way using projection arguments, taking advantage of the fact that in $d=2$ the (classical) minimal surface coincides with the convex hull.
\item In the regime $\alpha  \in (0, d-2]$, by using a pointwise comparison between the $\alpha$-Riesz equilibrium potential with $\alpha < d-2$ and $\alpha = d-2$, it turns out to be sufficient to have solidification estimates just in the harmonic regime $\alpha = d-2$. This allows us to apply existing solidification estimates for the harmonic capacity \cite{ns20}, which leverage a connection to Brownian motion.
\end{itemize}

Extending our upper bounds to the regime $\alpha \in (d-2,d-1]$ for general $d \ge 3$ would require substantial new ideas. First, we would need a new method to enact solidification in the absence of uniform control on the harmonic measure. Second, if $\alpha = d-1$, the existing coarse graining procedures require too strong (super-exponential) a priori input than is available at supercritical levels. See Remarks \ref{r:extend} for comments on what our current methods do provide for an upper bound in the regime $\alpha \in (d-2,d-1)$ and $d \ge 3$.

\subsection{A Beurling-type estimate}
\label{ss:be}

As explained in Section \ref{s:outlineproof}, a key role in our results is played by a \textit{Beurling-type estimate} for the $\alpha$-harmonic measure in the regime $\alpha \in (0,1) \cap (d-2,d)$, which we use to enact \textit{solidification} in this regime. We believe this result to be of independent interest, so we highlight it here. 

\smallskip
For $d \ge 1$, $\alpha \in (0,d)$, and a compact $D \subset \R^d$ such that $\mathrm{Cap}_\alpha(D) > 0$, let $\mu_{D,\alpha}$ denote the minimising probability measure $\nu$ on the right-hand side of \eqref{e:cap}, which exists and is unique; we refer to this as the \textit{$\alpha$-harmonic measure} (see Section~\ref{s:riesz} for a more detailed description). In the case $\alpha = d-2$ it corresponds (up to the constant $\eta_d = \frac{1}{2}\pi^{-d/2}\Gamma(\frac{d}{2}-1)$) to the usual (normalised) harmonic measure. 

\smallskip
It is easy to see (Lemma \ref{l:weakbe}) that the $\alpha$-harmonic measure cannot be too concentrated, in the sense that, for every compact set $D \subset \R^d$ with $\mathrm{Cap}_\alpha(D) > 0$ and every $r > 0$,
\begin{equation}
    \label{e:roughdeloc}
    \sup_{x \in \R^d} \mu_{D,\alpha}(B_x(r)) \le (2r)^\alpha /  \, \mathrm{Cap}_\alpha(D). 
    \end{equation}

\smallskip
For the upper bounds in Theorems \ref{t:simple} and \ref{t:gen2} we need an essential improvement on \eqref{e:roughdeloc} for candidate cut-sets. In Section \ref{s:be} we prove such an improvement if $\alpha \in (0,1) \cap (d-2,d)$:

\begin{proposition}[Beurling-type estimate]
\label{p:be}
Let $d \ge 1$ and $\alpha \in (0,1) \cap (d-2,d)$. Then there exists $c = c_\alpha > 0$ such that, for every compact set $D \subset \R^d$ with $\mathrm{Cap}_\alpha(D) > 0$ such that each path-connected component $\mathcal{C}$ of $D$ satisfies $\mathrm{diam}(\mathcal{C}) \ge 1$, and every $r > 0$,
\[  \sup_{x \in \R^d}  \mu_{D,\alpha}(B_x(r))  \leq c r^{(\alpha+1)/2}. \]
\end{proposition}

We prove Proposition \ref{p:be} by exploiting a connection to the symmetric stable process, which is only available if $\alpha \ge d-2$. Hence Proposition \ref{p:be} is only non-trivial if $d =2$ (if $d=1$ it is an immediate consequence of Proposition \ref{p:ball} below). It is plausible that the conclusion holds throughout the regime $d \ge 3$, $\alpha \in (0,1)$, although this would not lead to an improvement in our main results (which cover this regime using other methods).

\subsection{Examples}
\label{s:ex}

Let us give examples of Gaussian fields to which our results apply.

\smallskip
First we consider discrete fields arising in statistical mechanics, beginning with the discrete GFF. We denote by $\mathsf{P}^{\mathrm{SRW}}_x$ the canonical law of a simple random walk $(X_k)_{k \geq 0}$ starting from $x \in \Z^d$, and recall that for $d \ge 3$ the lattice Green's function $G_d$ is defined as
\begin{equation}
    \label{eq:Lattice-Green-function}
    G_d(x) = \sum_{k \ge 0} \mathsf{P}^{\mathrm{SRW}}_0[X_k = x], \qquad x \in \Z^d.
\end{equation}
 It can also be viewed as the inverse of the lattice Laplacian, $G_d = \Delta^{-1}$.

\begin{example}[Discrete GFF]
\label{ex:gff}
The (discrete) GFF is the stationary centred Gaussian field on $\Z^d$, $d \ge 3$, with covariance kernel $K(x) = G_d(x)$, $x \in \Z^d$. The GFF satisfies Assumption \ref{a:sr} for $\alpha = d-2$ (after normalising by a constant), and so satisfies the conclusion of Theorem \ref{t:gen1}. This is the only field in our set-up (namely $d \geq 2$, $\alpha \in (0,d-1]$) for which our results were already known \cite{szn15, nit18} (but see also~\cite[Section 1.2]{rodriguez2025anomalous} for the case of the GFF on $\Z^2$ with mass-regularisation).
\end{example}

We generalise this to new examples related to fractional powers of the lattice Laplacian. For $s \in (0,d/2)$, let $\Delta^s$ be the $s$-Laplacian on $\mathbb{Z}^d$, and $\Delta^{-s}$ the corresponding Green's function (see \cite{ms22} for a rigorous definition). This is a positive definite function on $\Z^d$ which satisfies \cite[Theorem 1.3]{ms22}, as $|x| \to \infty$, 
\begin{equation}
    \label{e:ldecay}
 (\Delta^{-s})(x) \sim c_{d,s} |x|^{2s-d} \ , \quad c_{d,s} > 0 .  
 \end{equation}
\begin{example}[Fractional GFFs]
\label{ex:fgff}
Let $\alpha \in (0,d)$, and let $f$ be the stationary centred Gaussian field on $\Z^d$ with covariance kernel $K(x) = \Delta^{-s}(x)$, $x \in \Z^d$, for $s = (d-\alpha)/2$. The Gaussian membrane model corresponds to the case $d \ge 5$ and $\alpha = d-4$. Then $f$ satisfies Assumption \ref{a:sr} (after normalising by a constant). Hence these fields satisfy the conclusion of Theorem \ref{t:gen1} if $\alpha \in (0,d-2]$ (or $D^1$ is convex), the lower bound in Theorem \ref{t:gen2} for all $\alpha \in (0,d-1]$, the upper bound in Theorem \ref{t:gen2} if $d=2$ and $\alpha \in (0,1]$, and Theorem \ref{t:order} for all $\alpha \in (0,d-1)$.
\end{example}

The validity of Assumption \ref{a:sr} in Examples \ref{ex:gff}--\ref{ex:fgff} is immediate from \eqref{e:ldecay} and the semi-group property $\Delta^{-s} \star \Delta^{-t} = \Delta^{-s-t}$ (take $q = \Delta^{-s/2}$ in Assumption~\ref{a:sr}). 

\smallskip
A variant of these examples is given by restricting a (fractional) GFF to a linear subspace, e.g.\ restricting the GFF in $d=3$ to $\mathbb{Z}^2 \times \{0\}$ gives rise to a field on $\mathbb{Z}^2$ with covariance $K(x) \sim c |x|^{-1} $. Although it is not clear how to validate Assumption \ref{a:sr} in such examples, these fields possess a suitable local-global decomposition, so our results apply (see Remark~\ref{r:locglo}).

\smallskip
Next we consider smooth isotropic fields, beginning with the Cauchy fields:

\begin{example}[Cauchy fields]
\label{ex:cf}
Recall that the \textit{Cauchy fields} are the smooth isotropic fields on $\R^d$ with covariance $K(x) = (1+|x|^2)^{-\alpha/2}$, $\alpha > 0$. These fields satisfy the conclusions of Theorem \ref{t:gen1} if $\alpha \in (0,d-2]$ (or $D^1$ is convex), the lower bound in Theorem \ref{t:gen2} for all $\alpha \in (0,d-1]$, and Theorem \ref{t:order} for all $\alpha \in (0,d-1)$. Moreover if $d=2$ and $\alpha \in (0,1]$ then these fields satisfy the conclusion of Theorem \ref{t:simple}.
\end{example}

It is not clear how to validate Assumptions \ref{a:sr}--\ref{a:reg} in Example \ref{ex:cf} (although we believe they hold), however since the Cauchy fields have a suitable local-global decomposition, our results apply (see Remark~\ref{r:locglo}). Examples of smooth isotropic Gaussian fields satisfying Assumptions \ref{a:sr}--\ref{a:reg} can be found in \cite[Remark 3.5]{ms24}.

\subsection{Outline of the paper}
In Section \ref{s:riesz} we introduce Riesz potential theory, and establish fundamental properties of the capacity and harmonic measure. In Section \ref{s:ms} we study $\alpha$-Riesz minimal surfaces and their basic properties, in particular, we prove Proposition~\ref{p:mincut}. In Section \ref{s:be} we prove the Beurling-type estimate of Proposition~\ref{p:be}. In Section \ref{s:solid} we establish solidification estimates for porous interfaces. In Section \ref{s:gauss} we collect properties of stationary Gaussian fields. In Section \ref{s:cg} we complete the proof of our main results, Theorems~\ref{t:gen1}--\ref{t:order}. Appendix \ref{a:hom} contains auxiliary results pertaining to the uniformisation of $\alpha$-Riesz potential theory with $\alpha = d-1$ on $(d-1)$-dimensional surfaces.

\subsection{Acknowledgments} While this work was written, A.C.\ was associated with INdAM and the group GNAMPA,
S.M.\ was supported by the Australian Research Council Future Fellowship FT240100396, and M.N.\ was partially supported by Hong Kong RGC grants ECS 26301824 and GRF 16303825. M.N.
also benefited from a Robert Bartnik Fellowship from Monash University which allowed for a research visit to S.M., and the authors would like to thank Pierre-François Rodriguez for pointing out their result~\cite{rodriguez2025anomalous}, and Cale Rankin and Enrico Valdinoci for helpful discussions on minimal surfaces.  

\smallskip
\noindent \textbf{AI Declaration.} No generative AI models were used in the preparation of the manuscript or the research underpinning it. 

\medskip
\section{Riesz potential theory}
\label{s:riesz}

In this section we collect basic elements of Riesz potential theory and introduce the connection to symmetric stable processes. Our main reference is \cite{lan72} (but using a different parameterisation for $\alpha$ and also a different normalisation for the  $\alpha$-Riesz kernel). Despite the fact that the results are mostly standard, where we did not find a reference in the literature we provide a proof.

\subsection{Energy, capacity, harmonic measure, equilibrium potential}
\label{ss:rpt}

Let $d \ge 1$, let $\alpha \in (0,d)$, and let $k_\alpha(x) = |x|^{-\alpha}$ denote the $\alpha$-Riesz kernel, which is strictly positive definite. 

\smallskip
The \textit{energy} of a compactly supported signed measure $\nu$ on $\R^d$ is defined as 
\[ E_\alpha[\nu] = \iint_{\R^d \times \R^d} k_\alpha(x-y) \, \nu(\mathrm{d} x) \nu(\mathrm{d}y)  . \]
The energy is strictly convex and lower semi-continuous with respect to the topology of weak convergence \cite[pp.~78--79]{lan72}. The \textit{cross-energy} 
\[ E_\alpha[\nu,\eta] = \iint_{\R^d \times \R^d} k_\alpha(x-y) \, \nu(\mathrm{d}x) \eta(\mathrm{d}y)\]
defines an inner product on the space of compactly supported signed measures. If $E_\alpha[\nu] \in (0,\infty)$, the \textit{potential} of $\nu$ is the function 
\begin{equation}
\label{eq:General-potential}    
 h_\nu(x) = (E_\alpha[\nu])^{-1} (k_\alpha \star \nu)(x) = (E_\alpha[\nu])^{-1} \int_{y \in \R^d} k_\alpha(x-y) \, \nu(\mathrm{ d}y), \qquad x \in \R^d, 
 \end{equation}
which is lower semi-continuous (see~\cite[(1.3.7), p.~59]{lan72}).

\smallskip
Let $D \subset \R^d$ be a 
non-empty compact set. Recall that the \textit{$\alpha$-Riesz capacity} is defined as
\begin{equation}
    \label{e:cap3}
\mathrm{Cap}_\alpha(D)  =   \Big( \inf_{\nu \in \mathcal{P}(D)} E_\alpha[\nu] \Big)^{-1} .
\end{equation} 
Suppose $D$ is such that $\mathrm{Cap}_\alpha(D) > 0$. Then the \textit{$\alpha$-harmonic measure} (or \textrm{equilibrium measure}) $\mu_{D,\alpha} \in \mathcal{P}(D)$ is the unique probability measure such that $E_\alpha[\mu_{D,\alpha}] = (\mathrm{Cap}_\alpha(D))^{-1}$ \cite[pp.~131--133]{lan72}. The \textit{equilibrium potential} is the non-negative and lower semi-continuous function
\begin{equation}
\begin{split}
    \label{eq:equilibrium-potential}    
 h_{D,\alpha}(x)  = h_{\mu_{D,\alpha}}(x)  &= \mathrm{Cap}_\alpha(D)(k_\alpha \star \mu_{D,\alpha})(x) \\
 & = \mathrm{Cap}_\alpha(D)\int_{y \in \R^d} k_\alpha(x-y) \, \mu_{D,\alpha}(\mathrm{d}y), \qquad x \in \R^d.
 \end{split}
 \end{equation}
 The normalization in~\eqref{eq:equilibrium-potential} is chosen such that the equilibrium potential satisfies $h_{D,\alpha} \ge 1$ on $D$ outside a set of inner capacity zero (a set $E$ has inner capacity zero if $\mathrm{Cap}_\alpha(K) = 0$ for every compact $K \subset E$) and $h_{D,\alpha} = 1$, $\mu_{D,\alpha}$-a.e. In the subharmonic regime $\alpha \ge d-2$ it further satisfies $h_{D,\alpha} = 1$ on $D$ outside a set of inner capacity zero, and $h_{D,\alpha} \le 1$ everywhere \cite[pp.~136--137]{lan72}.

\subsubsection{Capacity}

The following bounds are fundamental:
\begin{proposition}[Capacity bounds]
\label{p:capbounds}
Let $D \subset \R^d$ be a non-empty compact set, let $\nu \in \mathcal{P}(D)$, and let $\eta$ be a compactly supported signed measure such that $k_\alpha \star \eta \ge 1$ on $D$. Then
\begin{equation}
    \label{eq:Standard-Cap-bounds}
 (E_\alpha[\nu])^{-1} \le   \mathrm{Cap}_\alpha(D)  \le E_\alpha[\eta]   . \end{equation} 
\end{proposition}
\begin{proof}
The left-hand side is immediate from \eqref{e:cap3}. For the right-hand side, suppose $k_\alpha \star \eta \ge 1$ on $D$, and let $\mu \in \mathcal{P}(D)$. Then by the Cauchy-Schwarz inequality 
\[ 1 \le \Big( \int_D (k_\alpha \star \eta) \mathrm{d} \mu \Big)^2 = E_\alpha[ \eta,\mu]^2 \le  E_\alpha[\eta] E_\alpha[\mu]  ,  \]
and the claim follows by taking $\mu = \mu_{D,\alpha}$.
\end{proof}

We draw some simple consequences:
\begin{lemma}
\label{l:capbounds}
    Let $\Sigma, D \subset \R^d$ be non-empty compact sets with $\mathrm{Cap}_\alpha(\Sigma) > 0$. Then
    \[  \mathrm{Cap}_\alpha(D)  \inf_{x \in D}h^2_{\Sigma,\alpha}(x)  \le \mathrm{Cap}_\alpha(\Sigma). \]
    Moreover if $\Sigma \subseteq D$ then $\mathrm{Cap}_\alpha( \Sigma) \le \mathrm{Cap}_\alpha(D) $. 
\end{lemma}
\begin{proof}
  Abbreviating $h_0 = \inf_{x \in D}h_{\Sigma,\alpha}(x) (>0) $,  since 
\[ (k_\alpha \star ( \mu_{\Sigma, \alpha}  / h_0 ))(x) = h_{\Sigma,\alpha}(x) / h_0  \ge 1 \]
for all  $x \in D$, the right-hand side of~\eqref{eq:Standard-Cap-bounds} gives
    \begin{equation*} \mathrm{Cap}_\alpha(D)   \le  E[ \mu_{\Sigma, \alpha}  / h_0 ] = E[\mu_{\Sigma,\alpha}] / h_0^2  = \mathrm{Cap}_\alpha(\Sigma) / h_0^2 .
    \end{equation*}
  Moreover, since $\mu_{\Sigma,\alpha} \in \mathcal{P}(\Sigma) \subseteq \mathcal{P}(D)$ if $\Sigma \subseteq D$, the left-hand side of~\eqref{eq:Standard-Cap-bounds} gives 
\begin{equation*}  \mathrm{Cap}_\alpha(D)  \ge  (E_\alpha[\mu_{\Sigma,\alpha}])^{-1}  = \mathrm{Cap}_\alpha(\Sigma) .  \qedhere 
\end{equation*}
\end{proof}

\begin{lemma}
\label{l:capbounds2}
Let $r > 0$, $D \subseteq B(r)$ a non-empty compact set, and $0 < \alpha < \alpha' < d$. Then
\[ \mathrm{Cap}_{\alpha'}(D)  \le (2r) ^{\alpha'-\alpha} \mathrm{Cap}_\alpha(D) . \]
\end{lemma}
\begin{proof}
By scaling we may suppose $r=1$. Then the left-hand side of~\eqref{eq:Standard-Cap-bounds} gives 
\[  \mathrm{Cap}_{\alpha}(D)  \ge  (E_{\alpha}[\mu_{D,\alpha'}])^{-1}  \ge  ( 2^{\alpha'-\alpha} E_{\alpha'}[\mu_{D,\alpha'}])^{-1} =  2^{\alpha-\alpha'}  \mathrm{Cap}_\alpha'(D)  \]  since $k_{\alpha}(x-y) \le  2^{\alpha'-\alpha } k_{\alpha'}(x-y)$ for $|x-y| \le 2$.
\end{proof}

\begin{lemma}
    \label{l:capbound3}
    There exists $c = c_{\alpha,d}$ such that, for any non-empty compact set $D \subseteq \R^d$, 
    \[
 \mathrm{Cap}_\alpha(D) \ge c_{d,\alpha} \mathrm{Vol}(D)^{\alpha/d} .\]
\end{lemma}
\begin{proof}
Without loss of generality, we can assume that $\mathrm{Vol}(D) > 0$. Let $\nu \in \mathcal{P}(D)$ be the uniform distribution on $D$, and let $r > 0$ be such that $\text{Vol}(B(r)) = \text{Vol}(D)$. Then by the first inequality in~\eqref{eq:Standard-Cap-bounds}, and since $k_\alpha$ is radially decreasing,
\begin{equation*}  \mathrm{Cap}_\alpha(D) \ge \frac{ 1 }{\sup_{x \in D} \int|x-y|^{-\alpha} \nu(\mathrm{d} y) } \ge  \frac{ \textrm{Vol}(D) }{\int_{B(r)} |y|^{-\alpha} \mathrm{d}y } =  \frac{ \textrm{Vol}(D) }{c_{d,\alpha} r^{d-\alpha} } =c'_{d,\alpha} \textrm{Vol}(D)^{\alpha/d} . \qedhere \end{equation*}
\end{proof}

For later use we collect some standard properties of the capacity:

\begin{lemma}[Subadditivity {\cite[p.~141]{lan72}}]
    \label{l:subadd}
    Let $D^1, D^2 \subseteq \R^d$ be non-empty compact sets. Then
    \[ \mathrm{Cap}_\alpha(D^1 \cup D^2) \le \mathrm{Cap}_\alpha(D^1) +  \mathrm{Cap}_\alpha(D^2) .  \]
\end{lemma}

\begin{lemma}[Continuity from the right {\cite[p.~141]{lan72}}]
\label{l:contright}
Let $D \subset \R^d$ be a non-empty compact set. Then for every $\eps > 0$, there exist an open set $U \supseteq D$ such that, for every $D \subseteq D' \subseteq U$, and $D'$ compact, one has
\[ \mathrm{Cap}_\alpha(D') \le \mathrm{Cap}_\alpha(D) + \eps. \]
\end{lemma}

\begin{lemma}[Contraction {\cite[Theorem 2.9]{lan72}}]
\label{l:cont}
Let $D \subset \R^d$ be a non-empty compact set, and let $f:D \to \R^d$ be a contraction (i.e.\ such that $|f(x) - f(y)| \le |x-y|$ for every $x,y \in D$). Then, $f(D)$ is compact and
\[ \mathrm{Cap}_\alpha(f(D)) \le \mathrm{Cap}_\alpha(D). \]
\end{lemma}

\begin{lemma}[Superharmonic regime {\cite[p.~162]{lan72}}]
\label{l:super}
Let $\alpha \le d-2$, and let $D \subset \R^d$ be a non-empty compact set, with $\partial^{\mathrm{out}} D$ its outer boundary. Then 
\[ \mathrm{Cap}_\alpha(D) = \mathrm{Cap}_\alpha(\partial^{\mathrm{out}}D) .\]
\end{lemma}

We also state a novel uniformisation property of the capacity of the boundary of smooth domains as $\alpha \uparrow d-1$. The proof is deferred to Appendix \ref{a:hom}.

\begin{proposition}
\label{p:hom}
Let $D \subset \R^d$ be a non-empty compact domain that is either (i) smooth, or (ii) planar and piecewise linear (see Definition \ref{d:regpla} for the definition). Then
\[ \lim_{\alpha \uparrow d-1}  (d-1-\alpha)^{-1} \mathrm{Cap}_\alpha(\partial D) = \gamma_{d-2}^{-1} \mathcal{H}_{d-1}(\partial D)    ,\]
where we recall that $\gamma_{d-2} = \mathcal{H}_{d-2}(\mathbb{S}^{d-2})$ and $ \mathcal{H}_{r}$ is the $r$-dimensional Hausdorff measure, normalized to correspond to the surface area for $r = d-1$.
\end{proposition}

\begin{remark}
This result complements \cite[Theorem 1.3]{ch09} which, under weaker regularity assumptions (namely that $\partial D$ is strongly $(d-1)$-rectifiable), established the weak convergence of $\mu_{\partial D, \alpha}$ to the uniform distribution on $\partial D$ as $\alpha \uparrow d-1$. 
\end{remark}

\subsubsection{Harmonic measure}

Controlling the \textit{regularity} of the $\alpha$-harmonic measure is essential for our applications. For $s > 0$, we say that a measure $\mu$ on $\R^d$ is \textit{upper $s$-regular} if
\[\sup_{r \in (0,1)} \sup_{x \in \R^d} r^{-s} \mu(B_r(x)) < \infty . \]

\begin{lemma}
\label{l:weakbe}
 Let $d \ge 1$, $\alpha \in (0,d)$, and $D \subset \R^d$ a compact set with $\mathrm{Cap}_\alpha(D) >0$. Then for every $r > 0$
\[   \sup_{x \in \R^d} \mu_{D,\alpha}(B_x(r)) \le (2r)^\alpha /  \, \mathrm{Cap}_\alpha(D). \]
In particular, $\mu_{D,\alpha}$ is upper $\alpha$-regular.
\end{lemma}
\begin{proof}
 Suppose $\mu_{D,\alpha}(B_x(r)) >  (2r)^\alpha /  \mathrm{Cap}_\alpha(D)$. Then for every $y \in B_x(r)$, 
\[ (k_\alpha \star \mu_{D,\alpha}) (y) \ge \int_{w \in B_x(r)} k_\alpha(w-y) \mu_{D,\alpha}(\mathrm{d}w ) \ge  (2 r)^{-\alpha} \mu_{D,\alpha}(B_x(r)) > 1/\mathrm{Cap}_\alpha(D) . \]
However $k_\alpha \star \mu_{D,\alpha}  = 1/\mathrm{Cap}_\alpha(D)$, $\mu_{D,\alpha}$-a.e., which is a contradiction
\end{proof}

The equilibrium measure associated with the boundary of smooth domains enjoys stronger regularity:

\begin{proposition}[{\cite[Corollary 2.9]{hrsv19}}]  
\label{p:smooth}
Let $d \ge 2$, $\alpha \in [d-2,d-1)$, and let $D \subset \R^d$ be a smooth compact domain. Then $\mu_{\partial D,\alpha}$ is upper $(d-1)$-regular. 
\end{proposition}

The regularity provided by Proposition \ref{p:smooth} is not uniform over all smooth compact domains. Our Beurling-type estimate (see Proposition \ref{p:be} above) provides such a uniform control in the regime $d=2$ and $\alpha \in (0,1)$ with regularity exponent $(1+\alpha)/2 \in (\alpha, d-1)$.

\smallskip
For the unit ball the equilibrium measure, and hence also the equilibrium potential and capacity, are fully explicit:

\begin{proposition}[{\cite[p.~163]{lan72}}]
\label{p:ball}
If $\alpha \in (d-2,d)$ then $\mu_{B(1),\alpha}$ is absolutely continuous with respect to the Lebesgue measure on $\mathbb{R}^d$ with density proportional to $(1-|x|^2)^{(\alpha-d)/2} \id_{B(1)}$, and so is upper $(d+\alpha)/2$-regular, whereas if $\alpha \le d-2$ then $\mu_{B(1),\alpha}$ is the uniform distribution on $\partial B(1)$, so is upper $(d-1)$-regular.
\end{proposition}

A useful corollary is that, in the subharmonic regime $\alpha \in (d-2,d-1)$, one has
\begin{equation}
    \label{c:strict}
 \mathrm{Cap}_\alpha(\partial B(1))  <  \mathrm{Cap}_\alpha(B(1))  .
 \end{equation}
Indeed, if \eqref{c:strict} were an equality, by the uniqueness of equilibrium measures it would imply that $\mu_{B(1),\alpha}$ is supported on $\partial B(1)$, which contradicts Proposition \ref{p:ball}.

\smallskip
Here we also record a useful characterisation of weak convergence towards the harmonic measure. We denote by $\nu_n \Rightarrow \nu$ the weak convergence of a sequence $(\nu_n)_{n \geq 1}$ of measures to a measure $\nu$. 
\begin{lemma}
\label{l:conv}
Let $D \subset \R^d$ be a compact set such that $\mathrm{Cap}_\alpha(D) > 0$. Suppose $(\nu_n)_{n \geq 1} \subseteq  \mathcal{P}(D)$ is such that $E_\alpha[\nu_n] \to (\mathrm{Cap}_\alpha(D))^{-1}$. Then $\nu_n \Rightarrow \mu_{D,\alpha}$.
\end{lemma}
\begin{proof}
Suppose for the sake of contradiction that the weak convergence does not hold. Then by compactness one can extract a subsequence $(\nu_{n_m})_{m \geq 1} \subseteq \mathcal{P}(D)$ such that, as $m \to \infty$, $\nu_{n_m} \Rightarrow \mu' \in \mathcal{P}(D)$ for some $\mu' \neq \mu_{D,\alpha}$. By the lower semi-continuity of $E[\, \cdot\, ]$, this implies that 
\[ E[ \mu'] \le \lim_{m \to \infty} E_\alpha[\nu_{n_m} ]  = (\mathrm{Cap}_\alpha(D))^{-1}, \]
which contradicts the uniqueness of the harmonic measure.
\end{proof}

\subsubsection{Equilibrium potential}

As well as the properties already mentioned, the equilibrium potential (in fact any potential $h_{\nu}$ of a compactly supported signed measure $\nu$) satisfies the following:
\begin{enumerate}
    \item As $|x| \to \infty$, $h_{D,\alpha}(x) \sim \mathrm{Cap}_\alpha(D) |x|^{-\alpha}$.
     \item If $\alpha \le d-2$ (resp.\ $\alpha \ge d-2)$, $h_{D,\alpha}$ is a superharmonic (resp.\ subharmonic) function outside the support of $\mu_{D,\alpha}$. In particular, if $\alpha\geq d-2$ then $h_{D,\alpha}$ is continuous outside the support of $\mu_{D,\alpha}$.
\end{enumerate}
The first property is clear from the definition of $h_\nu$, and for the second see \cite[p.~66]{lan72}.

\smallskip
We can obtain stronger information by assuming some regularity. A compact set $D \subset \R^d$ is called \textit{s-regular}, $s > 0$, if for some measure $\lambda$ supported on $D$ there exists $c > 0$ such that, for every $x \in D$ and $r < \textrm{diam}(D)$,  
\[ c^{-1} r^{s} \le \lambda(B_x(r)) \le c r^{s} .\]
In particular an $s$-regular $D$ satisfies $\mathrm{Cap}_\alpha(D) > 0$ for $\alpha < s$. Note also that if $D$ is a smooth compact domain, then it is $d$-regular by choosing $\lambda$ to be the uniform distribution.

\begin{proposition}[{\cite[Theorem 4.2]{hrsv19}, \cite[Theorem 1.7, p.~69]{lan72}}]
\label{p:regular}
Let $\alpha \in (0,d)$, and let $D \subset \R^d$ be $s$-regular for $s > \alpha$. Then $h_{D,\alpha} \ge 1$ on $D$. In particular, if $\alpha \in [d-2,d)$ then $h_{D,\alpha} = 1$ on $D$ and $h_{D,\alpha}$ is continuous.
\end{proposition}

We draw two consequences for the subharmonic $\alpha \in [d-2,d)$ and superharmonic regimes $\alpha \le d-2$ respectively:

\begin{proposition}
    \label{p:subhar}
Let $\alpha \in [d-2,d)$, and let $D^1 \subset D^2 \subset \R^d$ be compact sets such that $D^i$ is $s_i$-regular for $s_i > \alpha$, $i=1,2$. Then $h_{D^1,\alpha} \le h_{D^2,\alpha}$.
\end{proposition}
\begin{proof}
By~\cite[(1.6.5)]{lan72}, $h_{D^2,\alpha}$ is $\alpha$-superharmonic on $\R^d$ and fulfills (by Proposition \ref{p:regular}) that $h_{D^2,\alpha} = 1 = h_{D^1,\alpha} = \mathrm{Cap}_\alpha(D^1) (k_\alpha \star \mu_{D^1,\alpha})$ on $ D^1$. Therefore, the claim follows by~\cite[Theorem 1.29]{lan72}.
\end{proof}
 
\begin{proposition}
\label{p:suphar}
Let $\alpha \le d-2$, and let $D \subset \R^d$ be an $s$-regular compact set for $s > d-2$. Then $ h_{D,\alpha} \ge h_{D,d-2}$.
\end{proposition}
\begin{proof} 
By Proposition \ref{p:regular} we have $h_{D,\alpha} \ge 1 = h_{D,d-2}$ on $D$, so it suffices to consider $x \in D^c$. By the lower semi-continuity of $h_{D,\alpha}$, for $\delta > 0$ sufficiently small there exists a closed neighbourhood $A_\delta$ of $D$ such that  $x \in A_\delta^c$ and $h_{D,\alpha} \ge 1-\delta \ge (1-\delta)h_{D,d-2}$ on $A_\delta$. Moreover, since $h_{D,\alpha}(z) \sim \mathrm{Cap}_\alpha(D) |z|^{-\alpha}$ as $|z| \to \infty$, we can find an large enough open ball $\mathrm{int} (B(R)) \supset A_\delta$, $R > 0$, containing $x$ so that $h_{D,\alpha} \ge  (1-\delta)h_{D,d-2}$ on $\partial B$. Define the open set $U = \mathrm{int} (B(R)) \setminus A_\delta$. Since $h_{D,\alpha} \ge (1-\delta)h_{D,d-2}$ on $\partial U$, and $h_{D,\alpha}$ and $h_{D,d-2}$ are respectively superharmonic and harmonic on $U$, by the principle of the harmonic minorant \cite[p.~53]{lan72} we have $h_{D,\alpha} \ge  (1-\delta)h_{D,d-2} $ on $U$. Since $x \in U$, upon taking $\delta \to 0$, we see that $h_{D,\alpha}(x) \ge h_{D,d-2}(x)$.
\end{proof}

To complement the right-continuity property of the capacity in Lemma \ref{l:contright}, we state an analogous left-continuity property for smooth domains:

\begin{lemma}
\label{l:approxwithin}
Let $\alpha \in (0,d)$, and let $D \subset \R^d$ be a smooth compact domain. Then for every $\eps > 0$ there exists a compact  $D' \subset \mathrm{int}(D)$ such that $\mathrm{Cap}_\alpha(D') > \mathrm{Cap}_\alpha(D) - \eps$.
\end{lemma}

\begin{proof}
By Lemma \ref{l:capbounds} it is enough to show that, for every $\delta > 0$, there exists a compact $D' \subset \textrm{int}(D)$ such that $\inf_{x \in D} h_{D',\alpha}(x) > 1-\delta$. By monotonicity (Proposition \ref{p:suphar}) we may restrict to the subharmonic regime $\alpha \in [d-2,d)$. Observe that, since $D$ is smooth, for every $M > 0$  we can find a compact $D' \subset \textrm{int}(D)$ such that, for every $x \in D$ there exists a ball $\widehat{B}_x = B_y(r) \subset D'$ such that $r = M d(x,\widehat{B}_x)$. By Proposition \ref{p:subhar}, $h_{D',\alpha} \ge h_{\widehat{B}_x,\alpha}$. Combining with scale invariance and the continuity of $h_{B(1),\alpha}$ (Proposition \ref{p:regular}),  as $M \to \infty$,
\begin{equation*}
h_{D',\alpha} (x) \ge h_{\widehat{B}_x}(x) = h_{B(1)}\big( (1+1/M) \mathrm{e}_1 \big) \to 1 . \qedhere
\end{equation*}
\end{proof}

\subsection{Connection to symmetric stable processes}
\label{ss:ssp}
Let $d \ge 1$ and $\alpha \in [d-2,d)$. We denote by $\mathsf{P}_x$ the law of the \textit{symmetric stable process of index $\alpha$} ($\mathrm{SSP}_\alpha$) starting from $x \in \R^d$, namely the unique transient L\'{e}vy process on $\R^d$ whose Green's kernel $G_Y(x,\cdot)$ coincides with the Riesz kernel $k_\alpha(x,\cdot)$, and denote by $(Y_s)_{s \geq 0}$ the canonical process (this agrees with the standard definition after reparametrising $\alpha \mapsto d-\alpha$ and applying a linear time-change).  
Starting from the origin, $\mathrm{SSP}_\alpha$ is scale invariant: for every $R > 0$, $(Y_{s^{d-\alpha} R}/R)_{s \ge 0} \stackrel{d}{=} (Y_s)_{s \ge 0}$ under $\mathsf{P}_0$. If $\alpha = d-2$, $\mathrm{SSP}_\alpha$ coincides with canonical Brownian motion up to a linear time-change, whereas if $\alpha \in (d-2,d)$ it is a pure-jump process. 

\smallskip
Our interest in SSPs lies in the fact that the $\alpha$-Riesz harmonic measure coincides with the hitting distribution for the SSP$_\alpha$ `starting from infinity'.

\smallskip
For a Borel set $D \subseteq \R^d$, let $H(D) = \inf\{ t > 0 : Y_s \in D\}$ denote the first hitting time of $D$ by a SSP$_\alpha$. Let $e_{x,D}(\cdot) = \mathsf{P}_x[ Y_{H(D)} \in \cdot, H(D) < \infty]$ be the associated entrance distribution; this defines a measure on $D$ with total mass $ e_{x,D}(D) = \mathsf{P}_x[ H(D) < \infty] $.

\begin{lemma}
\label{l:hit}
Let $D \subset \R^d$ be a compact domain such that $\mathrm{Cap}_\alpha(D) > 0$. Then 
\begin{equation}
\label{e:ssp1}
\mathsf{P}_x[ H(D) < \infty] = h_{\mu_{D,\alpha}} (x), \qquad x \in \R^d. 
\end{equation}
Moreover, as $|x| \to \infty$,
\[  \frac{ e_{x,D} }{ \mathrm{Cap}_\alpha(D) |x|^{-\alpha} } \Rightarrow \mu_{D,\alpha} .\] 
\end{lemma}
\begin{proof}
For the first statement, see \cite[Theorem 8.1]{ps71} (for the general existence of a measure $\mu'$ satisfying $\mathsf{P}_\cdot[H(D) < \infty]= h_{\mu'}$) and \cite[Chapter 5]{chu82} (for the equality $\mu' = \mu_{D,\alpha}$ in the case of the SSP). For the second statement, by the first-passage decomposition
\[ k_\alpha(x-y) = \int k_{\alpha}(u-y) e_{x,D}(\mathrm{d} u), \qquad  x,  y \in \R^d, x \neq y, \]
so that, as $|x| \to \infty$,
\begin{align*}
 E_\alpha[ e_{x,D}  ] & = \iint  k_{\alpha}(u-y) e_{x,D}( \mathrm{d}u) e_{x,D}(\mathrm{d} y)  = \int k_{\alpha}(x-y)e_{x,D}(\mathrm{d} y) \sim |x|^{-\alpha}  \mathsf{P}_x[ H(D) < \infty]  .
\end{align*}
 Moreover, by \eqref{e:ssp1}, as $|x| \to \infty$,
\[   \mathsf{P}_x[ H(D) < \infty]  \sim |x|^{-\alpha} \mathrm{Cap}_\alpha(D). \]
Hence, as $|x| \to \infty$,
\[ \frac{  E_\alpha[ e_{x,D} ]  }{ \big( \mathrm{Cap}_\alpha(D) |x|^{-\alpha} \big)^2  }    \to (\mathrm{Cap}_\alpha(D))^{-1},     \]
and we conclude by Lemma \ref{l:conv}.
\end{proof}

We shall need two hitting estimates for the SSP. The first is elementary:

\begin{lemma}
    \label{l:hit1}
For every $m > 0$, $M > 1$, and closed set $A \subseteq \R^d$,
\[ \inf_{x \in B(m)} \mathsf{P}_x[ H(A) < H(B(M)^c) ] \ge (m+1)^{-\alpha} \mathrm{Cap}_\alpha(A \cap B(1) ) - \mathrm{Cap}_\alpha( B(1) )  (M-1)^{-\alpha} .\]
\end{lemma}
\begin{proof}
On one hand, by~\eqref{eq:equilibrium-potential} and~\eqref{e:ssp1}, we have for $x\in B(m)$
\[\mathsf{P}_x[ H(A \cap B(1) ) < \infty ] \ge  \mathrm{Cap}_\alpha(A \cap B(1) )(m+1)^{-\alpha} .\]
On the other hand, by the strong Markov property at $H(B(M)^c)$, and using again~\eqref{eq:equilibrium-potential} and~\eqref{e:ssp1}, 
\begin{align*} 
\mathsf{P}_x[ H(A \cap B(1) ) < \infty] -  \mathsf{P}_x[ H(A) < H(B(M)^c) ] & \le \sup_{x \in B(M)^c} \mathsf{P}_x[ H(B(1)) < \infty] \\
& \le   (M-1)^{-\alpha} \mathrm{Cap}_\alpha( B(1) ),
\end{align*}
and the claim follows upon combining the previous two displays.
\end{proof}

As a corollary we derive a quantitative Wiener-type criterion for the SSP:
 \begin{lemma}
 \label{l:hit2}
 For every $\eta > 0$ there exists $c = c_{\eta,\alpha} > 0$ such that for every $t \ge 2 $ and closed $A \subseteq \R^d$ satisfying
\begin{equation}
    \label{e:assumecap}
 \mathrm{Cap}_\alpha(A \cap B(s) ) > \eta \mathrm{Cap}_\alpha(B(s))  \quad \forall s \in [1, t)  ,
 \end{equation}
we have 
\[ \mathsf{P}_0[ H(A) < H(B(t)^c)] > 1 -  t^{-c} .\]
\end{lemma}

\begin{proof}
Fix $\eta > 0$, and let $\eta' \in (0,1)$ and $M > 1$ be chosen such that
\[ 2^{-\alpha} \eta \mathrm{Cap}_\alpha(B(1) ) -  (M-1)^{-\alpha} \mathrm{Cap}_\alpha( B(1) )   > \eta' . \]
Let $(\tau_i)_{i \geq 1}$ be the increasing sequence of stopping times defined iteratively as \[ 
\tau_1 = H(B(1)^c) , \quad  \tau_{i+1} =  \inf\{ t > \tau_i : Y_t \in B(M R_i )^c \}  \ , \quad i \ge 1,  \]
where $R_i = |Y_{\tau_{i}}|$. Let $(\mathcal{F}_i)_{i \geq 1}$ be the associated filtration and let $I_t = \min\{ i \geq 1 : R_i \ge t \}$. Define the events 
\[ E_i = \big\{ \tau_i \le H(A \cap B(R_i) ) < \tau_{i+1}   \big\}   \in \mathcal{F}_{i+1}, \quad i \geq 1. \]
Observe that $\{i <  I_t \} \in \mathcal{F}_i$ for $i \geq 1$. By the strong Markov property applied at $\tau_i$, scale-invariance, Lemma \ref{l:hit1}, and \eqref{e:assumecap}, we record that for $i \geq 1$,
\[ \mathsf{P}_0[E_i | \mathcal{F}_i] > \eta'  \ \ \text{ on } \{i < I_t \} .\]

Let $N_i = \log R_{i+1} - \log R_i$, for $i \geq 1$, so that $I_t \ge I'_t := \min\{ i \geq 1 : \sum_{j \le i} N_j \ge \log t\}$. Observe that, by the strong Markov property, scale-invariance, and isotropy, 
$N_i$ is independent of $\mathcal{F}_i$ and its law does not depend on $i$. On the other hand, $N_1$,...,$N_{i-1}$ are $\mathcal{F}_i$-measurable, for $i \geq 1$, so that $(N_i)_{i \geq 1}$ are i.i.d.~under $\mathsf{P}_0$.
The explicit law of $N_i$ is derived in \cite[Theorem A]{bgr61}, but we need only that $\mathsf{P}_0[N_i \ge s] \le c_{d,\alpha} e^{-(d-\alpha) s} $ for some $c_{d,\alpha} > 0$. In particular, 
$N_i$ is stochastically dominated by $\widetilde{N} \stackrel{d}{=} c' + 1/(d-\alpha) \mathcal{E}$, where $c' = c'_{d,\alpha} > 0$ is a constant, and $\mathcal{E} \stackrel{d}{=} \textrm{Exp}(1)$.

To finish, we have
\[\mathsf{P}_0 \big[ H(A) < H(B(t)^c) \big] \ge \mathsf{P}_0\Big[ \bigcup_{i < I_t}  E_i \Big] \ge 1 - \mathsf{P}_0\Big[ \bigcap_{i < I_t} E_i^c \Big]  . \]
Let $\widetilde{I}_t = \min\{ i \geq 1 : \sum_{j \le i} \widetilde{N}_j \ge \log t \}$ for $(\widetilde{N}_i)_{\geq 1}$ an i.i.d.\ sequence on some auxiliary probability space $(S,\mathcal{S},\bar{\mathsf{P}})$, with common law $\widetilde{N}$, and fix $\nu > 0$ such that $(1 - c' \nu)(d-\alpha) = 2\nu$. We note that, for any $k \geq 1$, 
\begin{equation}
\label{eq:I-t-bound}
\begin{split}
    \mathsf{P}_0\Big[\{I_t = k \} \cap \bigcap_{i < I_t} E_i^c  \Big] & \stackrel{\{I_t > k-1 \} \in \mathcal{F}_{k-1} }{\leq} \mathsf{E}_0\Big[  \id_{  \{I_t > k-1 \} \cap \bigcap_{i < k-1} E_i^c} \underbrace{\mathsf{P}_0[E_{k-1}^c|\mathcal{F}_{k-1}]}_{\leq 1-\eta'} \Big] \\ & 
 \leq (1-\eta') \mathsf{E}_0\Big[  \id_{  \{I_t > k-2 \} \cap \bigcap_{i < k-1} E_i^c} \underbrace{\mathsf{P}_0[E_{k-2}^c|\mathcal{F}_{k-2}]}_{\leq 1-\eta'} \Big] 
    \\
    &\stackrel{\text{(iteration)}}{\leq} (1-\eta')^{ k  -1 }.
    \end{split}
\end{equation}
By the above discussion, $\sum_{j \leq i} N_j$ (under $\mathsf{P}_0$) is stochastically dominated by $\sum_{j \leq i} \widetilde{N}_j$ (under $\bar{\mathsf{P}}$), and therefore $(I_t \geq )I'_t$ (under $\mathsf{P}_0$) stochastically dominates $\widetilde{I}_t$ (under $\bar{\mathsf{P}}$). It follows that
\begin{align*}
  \mathsf{P}_0\Big[ \bigcap_{i < I_t} E_i^c \Big]  & \stackrel{\eqref{eq:I-t-bound}}{\leq} \mathsf{P}_0[I_t \leq \nu \log t] +\sum_{k \geq \nu \log t} (1-\eta')^{k-1} \\
  & \leq \bar{\mathsf{P}}[\widetilde{I}_t \leq \nu \log t] + c_{\eta'}(1-\eta')^{\nu \log t }
  \end{align*}
On the other hand, letting $(\mathcal{E}_i)_{i \geq 1}$ be an i.i.d.\ sequence under $\bar{\mathsf{P}}$ with common law $\textrm{Exp}(1)$,
\begin{align*} 
\bar{\mathsf{P}}[ \widetilde{I}_t \le \nu  \log t] & = \bar{\mathsf{P}} \Big[ \sum_{j \le \nu \log t } (c' + 1/(d-\alpha) \mathcal{E}_i) \ge \log t \Big] =  \bar{\mathsf{P}} \Big[ \sum_{j \le \nu \log t } \mathcal{E}_i \ge (1- c'\nu) (d-\alpha) \log t \Big]  \\
& = \bar{\mathsf{P}} \big[ \textrm{Poi}\big( 2\nu \log t )  < \nu \log t \big]  \le  e^{- c_0 \nu \log t} ,
\end{align*}
where the third equality used the definition of $\nu$, and the final step is a standard concentration bound for Poisson variables (with $c_0 > 0$ absolute). Taking into account the previous displays, we have 
\[ \mathsf{P}_0[ H(A) < H(B(t)^c)]  \ge 1 - c_{\eta'}(1-\eta')^{-1} t^{ \nu \log (1-\eta') } -  t^{-c_0 \nu} \]
which gives the result after adjusting constants.
\end{proof}

\medskip
\section{Minimal surfaces}
\label{s:ms}

In this section we establish basic properties of ($\alpha$-Riesz) minimal cut-sets and surfaces, in particular those stated in Proposition \ref{p:mincut} above.

\subsection{Convex and non-convex projection}
We shall need some properties of convex projections, and we also introduce a certain notion of non-convex projection.

\smallskip
Recall that to a compact convex set $D \subset \R^d$ we can associate its \textit{convex projection} $\pi_D : \R^d \to D$, which is the map that takes $x$ to its (unique) closest point in $D$. The map $\pi_D$ is continuous and defines a contraction on $\R^d$. We shall also use the fact that, to every measure $\nu \in \mathcal{P}(D)$ and closed $S \subseteq \R^d$ such that $\nu(\pi_D(S)) = 1$, there exists a measure $\mu \in \mathcal{P}(S)$ such that $\nu$ is the push-forward of $\mu$ under $\pi_D$ (see the construction in \cite[p.~159]{lan72}).

\smallskip
Convex projection also preserves certain properties of cut-sets:

\begin{lemma}
\label{l:cutproj}
Let $D^1 \subseteq D^2 \subset \R^d$ be compact sets. Let $S \in \mathcal{C}(D^1,D^2)$ and let $P$ be a compact convex set containing $D^1$. Then $\pi_{P}(S) \in \mathcal{C}(D^1,P) \cap \mathcal{C}(D^1,D^2)$. In particular, if $D^1$ is convex, then $\pi_{D^1}(S) \supseteq \partial D^1$.
\end{lemma}
\begin{proof} 
We first show that $\pi_P(S) \in \mathcal{C}(D^1,P)$. Let $\gamma : [0,1] \rightarrow \R^d$ be a path from $\partial D^1$ to $\partial P$ inside $P$. We claim that $\gamma[0,1]$ intersects $\pi_P(S)$, which will show that $\pi_{P}(S) \in \mathcal{C}(D^1,P)$. Let $x = \gamma(1) \in \partial P$ be the endpoint of $\gamma$. There are three cases: (i) $x \notin D^2$, (ii) $x \in D^2$ and $\gamma[0,1]$ intersects $S$, and (iii) $x \in D^2$ and $\gamma[0,1]$ does not intersect $S$. In case (i), $\gamma[0,1]$ intersects $\partial D^2$, and so also intersects $S$. Since $\pi_P$ is the identity on $\gamma[0,1]$, $\gamma[0,1]$ intersects $\pi_P(S)$ as well. In case (ii), $\gamma[0,1]$ intersects $S$ by definition, so also intersects $\pi_P(S)$ by the same reasoning as in case (i). In case (iii), let $\rho = \{x + tv \, : \, t \geq 0 \}$ (with $v \in \mathbb{S}^{d-1}$) be a ray from $x$ to infinity such that $\rho \subseteq \pi^{-1}_P(\{x\})$ (this exists since $\pi_P$ is a projection onto the convex set $P$). Then $\rho$ must intersect~$S$, since otherwise the concatenation of $\gamma$ and $\rho$ contains a path from $\partial D^1$ to infinity that does not intersect $S$, which is a contradiction. Therefore, $x \in \pi_P(\rho) \subset \pi_P(S)$ so that $\gamma[0,1]$ intersects $\pi_P(S)$ in this case also.

Next, we show that $\pi_P(S) \in \mathcal{C}(D^1,D^2)$. To that end, let $\gamma : [0,1] \rightarrow \R^d$ be a path from $\partial D^1$ to $\partial D^2$. We claim that $\gamma[0,1]$ intersects $\pi_P(S)$. Since $S \in \mathcal{C}(D^1,D^2)$, $\gamma[0,1]$ must intersect $S$. There are two cases: (i) $\gamma[0,1]$ intersects $\partial P$, and (ii) $\gamma[0,1] \subseteq P$. In case (i), $\gamma$ contains a subpath from $\partial D^1$ to $\partial P$, and we already argued that such a path must intersect $\pi_P(S)$. In case (ii), since $\pi_P$ is the identity on $\gamma[0,1]$, $\gamma[0,1]$ intersects $\pi_P(S)$ in this case also.

The final statement follows by taking $P = D^1$, and observing that every $S \in \mathcal{C}(D^1,D^1)$ must contain $\partial D^1$.
\end{proof}

We now introduce a notion of `non-convex' projection onto the boundary of the convex hull $H = \textrm{conv}(D)$ of certain piecewise linear domains $D \subset \R^2$; this will be used in the proof  of item (6) of Proposition \ref{p:mincut}. In the following, we say that a set of the form $\{tv + (1-t)w \, : \, t \in [0,1]\}$, (resp.~$\{tv + (1-t)w \, : \, t \in (0,1)\}$), $v \neq w \in \mathbb{R}^2$ is a \textit{line-segment} (resp.~\textit{open line-segment}).

\begin{definition}[Regular planar domains]
\label{d:regpla} 
Let $D \subset \R^2$ be the closure of a bounded simply connected open set and let $H = \textrm{conv}(D)$. Then $D$ is a \textit{piecewise linear domain} if $\partial D$ is the finite union of line-segments. We associate with $D$ the minimal collection $(\gamma_i)_{i = 1}^J$ of open line-segments such that the closure of $\bigcup_{i = 1}^J \gamma_i$ is $\partial H$, and let $(R_i^j)_{j = 1}^{J_i}$ be the connected components of $\textrm{int}(H) \setminus D$ whose closure intersects $\gamma_i$, for any $1 \leq i \leq J$. We say that $\bar{R}_i^j$ is \textit{acute} if both of the angles that $\partial R_i^j$ makes with $\gamma_i^j := \partial R_i^j \cap \partial H$ are acute.

Further, we say that $D$ is a \textit{regular planar domain} if $(\bar{R}_i^j)_{1 \le i \le J, 1 \le j \le J_i}$ (i) do not intersect the set $F = \bigcup_{i = 1}^J \partial \gamma_i$ of `corners' of $\partial H$, (ii) are pairwise disjoint, and (iii) are all acute. The collection of regular planar domains is denoted~$\mathcal{R}$.
\end{definition}

Recall that the convex hull $H$ of a smooth compact planar domain $D$ is at least $C^1$-smooth, so that $\text{Len}(\partial H)$ is well-defined and finite. As the following lemma attests, we can approximate such $D$ with a regular planar domain while making a negligible change to $\text{Len}(\partial H)$.

\begin{lemma}
\label{l:plapprox}
Let $D \subset \R^2$ be a smooth compact domain that is connected, and define $L = \mathrm{Len}(\partial H)$. Then, for every $\eps > 0$ there exists $D', D'' \in \mathcal{R}$ such that $D' \subset D^{\mathrm{fill}} \subset D''$, and 
\[ \mathrm{Len}(\partial \mathrm{conv}(D''))  - \eps  <  L < \mathrm{Len}(\partial \mathrm{conv}(D'))  + \eps . \]
\end{lemma}
\begin{proof}
We shall call a piecewise linear domain $D$ \textit{pre-regular} if $(\bar{R}_i^j)_{1 \le i \le J, 1 \le j \le J_i}$ do not intersect the set $F = \bigcup_{i = 1}^J \partial \gamma_i$ of `corners' of $\partial H$. It is easy to see that we can always modify a pre-regular $D$ into a $\widehat{D} \in \mathcal{R}$ such that (i) $\widehat{D} \subseteq D$, (ii) $D$ and $\widehat{D}$ coincide outside a neighbourhood of $\partial D$, and (iii) $\textrm{conv}(D) = \textrm{conv}(\widehat{D})$. So it suffices to prove the existence of suitable pre-regular $D',D''$.

To define $D'$, let $\delta > 0$, and let $\widetilde{D}$ be a piecewise linear domain such that $\widetilde{D} \subset D^{\mathrm{fill}}$ and $\partial \widetilde{D} \subset (\partial D)^{+\delta}$. Then, for every $x \in F$ (where $F$ are the `corners' of $\partial \mathrm{conv}(\widetilde{D})$), define $g: x \mapsto y_x  \in \mathrm{int}(\widetilde{D})$ such that $d(x,y_x) < \delta$ for all $x \in F$, and let $D' = \widetilde{D} \cap \mathrm{conv}( g(F))$. It is easy to check that $D'$ has the desired properties if  $\delta > 0$ is chosen sufficiently small. To define $D''$ we similarly take $\delta > 0$ sufficiently small, let $\widetilde{D}$ be a piecewise linear domain such that $D \subset \widetilde{D} \subset D^{+\delta}$ and $d(\partial \widetilde{D}, \partial D) > 2\delta$, let $g: x \mapsto y_x$ be defined as before, and then define $D'' = \widetilde{D} \cap \mathrm{conv}(g(F))$.
\end{proof}

We now define a notion of non-convex projection for piecewise linear domains:

\begin{definition}[Non-convex projection]
\label{d:ncproj}
Let $D$ be a piecewise linear domain and let $(\gamma_i)_{i = 1}^J$ and $(R_i^j)_{1 \le i \le J, 1 \le j \le J_i}$ be as in Definition \ref{d:regpla}. We further recall $\gamma_i^j = \partial R_i^j \cap \partial H \subset  \gamma_i$, and for every $x \in R_i^j$, let $\pi_i^j(x)$ be the unique closest point in $\gamma_i^j$. Then define the map $\widehat{\pi}_D : \R^2 \to  H$ as
\begin{equation}
    \label{e:nonconvexop}
 \widehat{\pi}_D(x) = \begin{cases}  \pi_i^j(x) & \text{if } x \in R_i^j ,  \\  \pi_{H}(x) & \text{else.} \end{cases} 
\end{equation}
For $1 \le i \le J$ and $1 \le j \le J_i$, we let $I_i$, $I_i^j$, and $I_i^0$ be respectively the sets $\widehat{\pi}_D^{-1}(\gamma_i)$, $\widehat{\pi}_D^{-1}(\gamma_i^j)$, and $\widehat{\pi}_D^{-1}(\gamma_i^0)$, where $\gamma_i^0 = \gamma_i \setminus \bigcup_{j = 1}^{J_i} \gamma_i^j$, and also abbreviate $I = \bigcup_{1 \le i \le J, 0 \le j \le J_i} I_i^j$ (see also Figure~\ref{fig:Nonconvex-Projection}). 

\begin{figure}[htbp]
\begin{center}
\includegraphics[scale=.7]{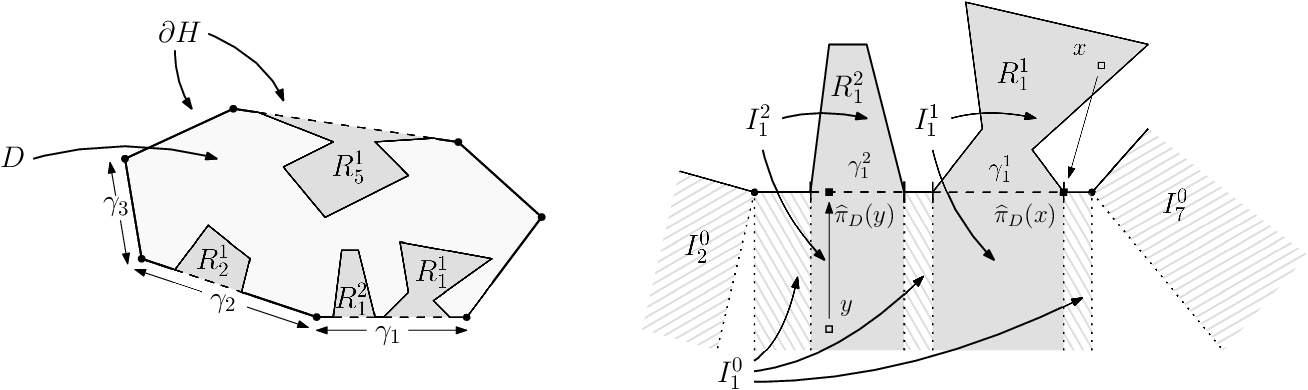}
\end{center}
\caption{Left panel: A depiction of a regular planar domain $D \in \mathcal{R}$, and the associated line-segments $(\gamma_i)_{i=1}^J$ and sets $(R_i^j)_{1 \leq i \leq J, 1 \leq j \leq J_i}$ (shaded). In the example, $J = 7$, $J_1=2$, $J_i = 1$ for $2 \leq i \leq 7$. The dashed lines correspond to $\partial H$. Right panel: For this $D$, a depiction of $I_i^j$, $i=1,2,7$, and the action of $\widehat{\pi}_D$ on two points in $I_1$.}
\label{fig:Nonconvex-Projection}
\end{figure}
\end{definition}

\smallskip
We call $\widehat{\pi}_D$ a `projection' since it defines a projection when restricted to the components of~$I$. More precisely, for every $1 \le i \le J$ and $0 \le j \le J_i$,  $\widehat{\pi}_D |_{I_i^j} : I_i^j \to \gamma_i^j$ is a convex projection. For $D \in \mathcal{R}$, $\widehat{\pi}_D$ also possesses the following approximate contractive property when restricted to $I$:

\begin{lemma}
\label{l:contract}
Let $D \in \mathcal{R}$. Then there exists $\delta = \delta_D > 0$ such that, for every $x,y \in I$ with $d(x,y) \le \delta$, $|\widehat{\pi}_D(x) - \widehat{\pi}_D(y)| \le |x-y|$.
\end{lemma}
\begin{proof}
The map $\widehat{\pi}_D$ is a contraction on $H$, and also on each $I_i^j$. Moreover, since $D \in \mathcal{R}$, $(R_i^j)_{i,j}$ are bounded away from each other and the `corners' $F$. Finally, observe that, since $R_i^j$ is acute by assumption, for sufficiently small $\delta  > 0$, $\widehat{\pi}_D$ is contractive on $ (R_i^j \cap \gamma_i^{+\delta}) \cup (I_i \setminus \textrm{int}(H) )$, which completes the proof. 
\end{proof}

\subsection{Basic properties}
We now establish the basic properties of minimal cut-sets stated in Proposition \ref{p:mincut}. For item (5), we will use the following `reduction' property of cut-sets: 

\begin{lemma}
\label{l:reduce} Let $D^1 \subseteq D^2 \subseteq \R^d$ such that $D^i$ is the closure of a bounded open set  for $i \in \{1,2\}$, with $D^2$ simply connected.
\begin{enumerate}
    \item Let $U$ be an open set such that $\mathrm{int}(D^1) \subseteq U  \subseteq \mathrm{int}(D^2)$. Then $\partial^{\mathrm{out}} U \in \mathcal{C}(D^1,D^2)$.
    \item Let $S \in \mathcal{C}(D^1,D^2)$. Then there exists an open set $U$ such that $\mathrm{int}(D^1) \subseteq U  \subseteq \mathrm{int}(D^2)$ and $\partial U \subseteq S$. Moreover every component of $U$ contains at least one component of $\mathrm{int}(D^1)$.
\end{enumerate}
\end{lemma}
\begin{proof}
For the first item, let $V = U^{\text{fill}}$, and note that $\partial D^1 = \partial (\mathrm{int}(D^1)  ) \subseteq \bar{V}$ and $\partial D^2 = \partial (\mathrm{int}(D^2)  )  \subseteq V^c$. Hence any path connecting $\partial D^1$ and $\partial D^2$ must intersect $\partial V = \partial^{\text{out}} U$.

For the second item define \[U := \{ x \in \mathrm{int}(D^2) : \text{there is a path inside $S^c$ connecting $\{x\}$ to } \mathrm{int}(D^1)  \}.\] 
Since $S$ is closed, it is clear that $U$ is open, $\mathrm{int}(D^1) \subseteq U  \subseteq \mathrm{int}(D^2)$, and every component of $U$ contains at least one component of $\mathrm{int}(D^1)$. Now suppose there is a point $x \in \partial U \setminus S$. Then $\{x\} \subset \partial D^2$ is connected inside $S^c$ by a path to $\mathrm{int}(D^1)$, which contradicts $S \in \mathcal{C}(D^1,D^2)$.
\end{proof}

\begin{proof}[Proof of Proposition {\ref{p:mincut}}]
For simplicity we assume that $\alpha < d-1$, since the proof in the case $\alpha = d-1$ is similar. Let $H = \mathrm{conv}(D^1)$ be the convex hull of $D^1$.

\smallskip
\noindent \textbf{(1).} Let $S \in \mathcal{C}(D^1,D^2)$. First suppose $D^1$ is convex, so that $\pi_{D^1}(S) \supseteq \partial D^1$, using Lemma \ref{l:cutproj}. Hence by Lemma \ref{l:cont}, 
\[ \mathrm{Cap}_\alpha(S) \ge \mathrm{Cap}_\alpha(\pi_{D^1}(S)) \geq  \mathrm{Cap}_\alpha(\partial D^1) ,\] 
which confirms that $\partial D^1$ is a minimal cut-set. In the general case, by Lemma \ref{l:cont}, 
\[ \mathrm{Cap}_\alpha(S) \ge \mathrm{Cap}_\alpha(\pi_{H}(S)).\]
Since $\pi_{H}(S) \in \mathcal{C}(D^1,D^2)$ by Lemma \ref{l:cutproj}, and $\pi_H(S) \subseteq H$, a minimal cut-set is contained in $H$ if it exists.

\smallskip
\noindent \textbf{(2).} Similarly to the proof of the previous item, applying Lemmas \ref{l:cutproj} and \ref{l:cont} we see that 
    \[ \mathcal{I}_\alpha(D^1,H)  \le \mathcal{I}_\alpha(D^1,D^2) . \]
Since the reverse inequality follows from the containment $H \subseteq D^2 $,  this shows that
\[ \mathcal{I}_\alpha(D^1, D^2)  =  \mathcal{I}_\alpha(D^1,H) . \] 
Next let $r > r_{0,+}$. The same argument, with $B(r)$  replacing $D^2$, gives $\mathcal{I}_\alpha(D^1, B(r)) = \mathcal{I}_\alpha(D^1, H) $. Hence 
 \[ \mathcal{I}_\alpha(D^1, \R^d ) = \lim_{r \to \infty} \mathcal{I}_\alpha(D^1, B(r)) = \mathcal{I}_\alpha(D^1,H) = \mathcal{I}_\alpha(D^1, D^2). \]  
    
\smallskip
\noindent \textbf{(3).} Let $S \in \mathcal{C}(D^1,D^2)$ and $\alpha \le d-2$. Observe that $D^1 \subseteq S^\text{fill}$, so that by Lemmas \ref{l:capbounds} and~\ref{l:super}
\[ \mathrm{Cap}_\alpha(S) = \mathrm{Cap}_\alpha(\partial^{\mathrm{out}} S)  = \mathrm{Cap}_\alpha(S^{\text{fill}})  \ge \mathrm{Cap}_\alpha(D^1) =  \mathrm{Cap}_\alpha(\partial^{\mathrm{out}} D^1) .\]

\smallskip
\noindent \textbf{(4).}
Let $S \in \mathcal{C}(D^1,D^2)$. Since $B(r_-) \subset D^1$ is convex, and $\mathcal{C}(D^1,D^2) \subset \mathcal{C}(B(r_-),D^2)$, we have $\pi_{B(r_-)}(S) \supseteq  \partial B(r_-)$, in view of Lemma \ref{l:cutproj}. Hence by Lemma \ref{l:cont}, 
\[ \mathrm{Cap}_\alpha(S) \ge  \mathrm{Cap}_\alpha(\partial B(r_-)) = r_-^\alpha \mathrm{Cap}_\alpha(\partial B(1)) .\]
On the other hand, since $\partial D^1 \in \mathcal{C}(D^1,D^2)$,
\[ \mathcal{I}_\alpha(D^1,D^2) \le \mathrm{Cap}_\alpha(\partial D^1) \le \mathrm{Cap}_\alpha(B(r_+) ) = r_+^\alpha \mathrm{Cap}_\alpha(B(1)) \]
where we also used Lemma \ref{l:capbounds}.

\smallskip
\noindent \textbf{(5).} It suffices to show that, for every $S \in \mathcal{C}(D^1,D^2)$ and $\eps > 0$, there exists a $S' \in \mathcal{C}_0(D^1,D^2)$ such that $\mathrm{Cap}_\alpha(S') < \mathrm{Cap}_\alpha(S) + \eps$. By Lemma \ref{l:reduce}, we may assume that $S = \partial^{\text{out}} U$ for an open set $U$ such that $\mathrm{int}(D^1) \subseteq U  \subseteq \mathrm{int}(D^2)$. By the right-continuity of the capacity (Lemma \ref{l:contright}), it remains to argue that, for every $\delta > 0$, we can find $S' \subset S^{+\delta}$ such that $S' = \partial^{\text{out}} D'$ for $D'$ a smooth compact domain such that $D^1 \subset \mathrm{int}(D')$ and $D' \subset \mathrm{int}(D^2)$. For this, let $U^{\text{in}}$ be the union of $\mathrm{int}(D^1)$ and the bounded components of $(S^{\delta})^c$, and let $U^{\text{out}}$ be the union of $(D^2)^c$ and the unbounded component of $(S^{\delta})^c$. Recalling that we assume $D^1 \subset \mathrm{int}(D^2)$, if $\delta > 0$ is sufficiently small then $U^{\text{in}}$ and $U^{\text{out}}$ are open sets with disjoint closure, so by the (smooth) Urysohn lemma there exists a smooth function $\Phi$ such that $\Phi = 0$ on  $U^{\text{in}}$ and $\Phi = 1$ on $U^{\text{out}}$. Since the set of critical values $t \in (0,1)$ (i.e.\ such that there exists $x$ with $\Phi(x) = t$ and $\nabla \Phi(x) = 0$) has measure zero by Sard's theorem, there exists a $t \in (0,1)$ such that $D' = \{ x \in \R^d : \Phi(x) \le t\}$ and $S' = \{ x \in \R^d : \Phi(x) = t \}$ have the desired properties.

\smallskip
\noindent \textbf{(6).} 
Since we assume $H \subset D^2$, by standard properties of (classical) minimal surfaces
$\mathcal{I}_1(D^1,D^2)  =  L/2$. Hence, recalling the second item of Proposition \ref{p:mincut}, it remains to prove that
\[   \lim_{\alpha \uparrow 1} (1-\alpha)^{-1}  \mathcal{I}_\alpha(D^1,D^2) =  \frac{L}{2} . \] 

\textit{Lower bound.}  By Lemma \ref{l:plapprox}, and since $\mathcal{I}_\alpha(D',D^2) \le\mathcal{I}_\alpha(D^1,D^2)$ for  $D' \subset D^1$, we may assume that $D \in \mathcal{R}$. Let $\widehat{\pi} = \widehat{\pi}_{D^1}$ be the associated `projection' in Definition \ref{d:ncproj}, and let  $(\gamma_i^j)_{1 \le i \le J, 0 \le j \le J_i}$, $(I_i^j)_{1 \le i \le J, 0 \le j \le J_i}$, and $I$ be defined as in the latter. 

Let $S \in \mathcal{C}(D^1,D^2)$. For every $x \in \partial H$ the pre-image $\widehat{\pi}
^{-1}(\{x\})$ contains a ray $\rho = \{x +tv \, : \, t \geq 0 \}$ (with $v \in \mathbb{S}^{d-1})$ that joins $\partial D^1$ to infinity, and so in particular $\widehat{\pi}(S) = \partial H$. 

Let $\mu = \mu_{\partial H,\alpha}$, and let $\nu$ be a measure on $S \cap I$ defined as follows. First, for $1 \le i \le J$ and $0 \le j \le J_i$, let $\nu_i^j$ be a measure on $S \cap I_i^j $ such that $\mu|_{\gamma_i^j}$ is the push-forward of $\nu_i^j$ under $\widehat{\pi}$. Then set $\nu = \sum_{1 \le i \le J, 0 \le j \le J_i} \nu_i^j$. Recalling that $\mu$ does not contain atoms (Lemma \ref{l:weakbe}), $\mu$ is the push-forward of $\nu$ under $\widehat{\pi}$. Since $\nu$ is supported on $I$, by Lemma \ref{l:contract} we have, for some $\delta = \delta_D > 0$,
  \begin{align*} 
  E_\alpha[ \nu ]  &= \iint \id_{\{|x-y| \le \delta\}} |x-y|^{-\alpha} \, \nu(\mathrm{d} x) \nu(\mathrm{d}y)  + \iint \id_{\{|x-y| > \delta\}} |x-y|^{-\alpha} \, \nu(\mathrm{d}x) \nu(\mathrm{d}y) \\
  & \le \iint   |x-y|^{-\alpha} \, \mu(\mathrm{d}x) \mu(\mathrm{d}y)  + \delta^{-\alpha}  = E_\alpha[\mu] + \delta^{-\alpha}.
  \end{align*}
By Proposition \ref{l:capbounds} we then have
\begin{equation}
    \label{e:hom3}
    \mathcal{I}_\alpha(D^1,D^2) \ge  \mathrm{Cap}_\alpha(S)  \ge  (E_\alpha[\nu])^{-1} \ge \frac{1}{E_\alpha[\mu] + \delta^{-\alpha}} =  \frac{1}{ (\mathrm{Cap}_\alpha(\partial H))^{-1} + \delta^{-\alpha}}  .
    \end{equation}
By Proposition \ref{p:hom} we have $\lim_{\alpha \uparrow 1} (1-\alpha)^{-1} \mathrm{Cap}_\alpha(\partial H)  = L/2$, which together with \eqref{e:hom3} gives 
\[  \liminf_{\alpha \uparrow 1} (1-\alpha)^{-1}  \mathcal{I}_\alpha(D^1,D^2) \ge  \frac{L}{2} . \]

\textit{Upper bound.} As in the proof for the lower bound, by Lemma \ref{l:plapprox} (and replacing $D^2$ by a larger ball if necessary) we may assume that $D$ is piecewise linear. Since $\partial H \in \mathcal{C}(D^1,D^2)$, by Proposition \ref{p:hom} we then have 
\[  \limsup_{\alpha \uparrow 1} (1-\alpha)^{-1}  \mathcal{I}_\alpha(D^1,D^2) \le  \lim_{\alpha \uparrow 1} (1-\alpha)^{-1}  \mathrm{Cap}_\alpha(\partial H)  =   \frac{L}{2} . \qedhere \]
\end{proof}

\subsection{Non-triviality}
Next we provide an example showing that the minimal cut-set/surface is distinct from the outer boundary $\partial^{\textrm{out}} D^1$ in general:

\begin{lemma}
\label{l:mscounter}
For every $\alpha \in (d-2, d-1]$ there exist smooth compact domains $D^1 \subset D^2 \subset \R^d$, with $D^1 \subset \mathrm{int}(D^2)$ and $D^2$ simply connected, such that
\[\mathcal{I}_\alpha(D^1,D^2) <   \begin{cases} 
   \mathrm{Cap}_\alpha(\partial D^1) & \alpha \in (0,d-1), \\
      \gamma_{d-2}^{-1} \mathcal{H}_{d-1}(\partial D^1) & \alpha = d-1 .
     \end{cases} 
\]
\end{lemma}

\begin{proof}
We construct an explicit example. Let $D^2 = B(2)$. Fix $\delta \in (0,1)$ and define the thickened $(d-1)$-dimensional hyperplanes 
\[ H_k = [2k \delta, (2k+1) \delta] \times \R^{d-1}  \, ,  \ k \in \Z .\]
Define the set $E = E_\delta = B(1) \cap (\bigcup_{k \in \Z} H_k)$. We then define $D^1_\delta$ to be a smooth domain contained in $B(1)$ such that the restriction $D^1_\delta|_{\mathrm{int}( B(1-\delta))}$ coincides with $E|_{\mathrm{int}( B(1-\delta))}$. The point of this construction is that every $x$ in the bulk of $B(1)$ is uniformly close to a (part of a) $(d-1)$-dimensional hyperplane contained in $\partial D^1_\delta$.

\begin{figure}[htbp]
\begin{center}
\includegraphics[scale=.55]{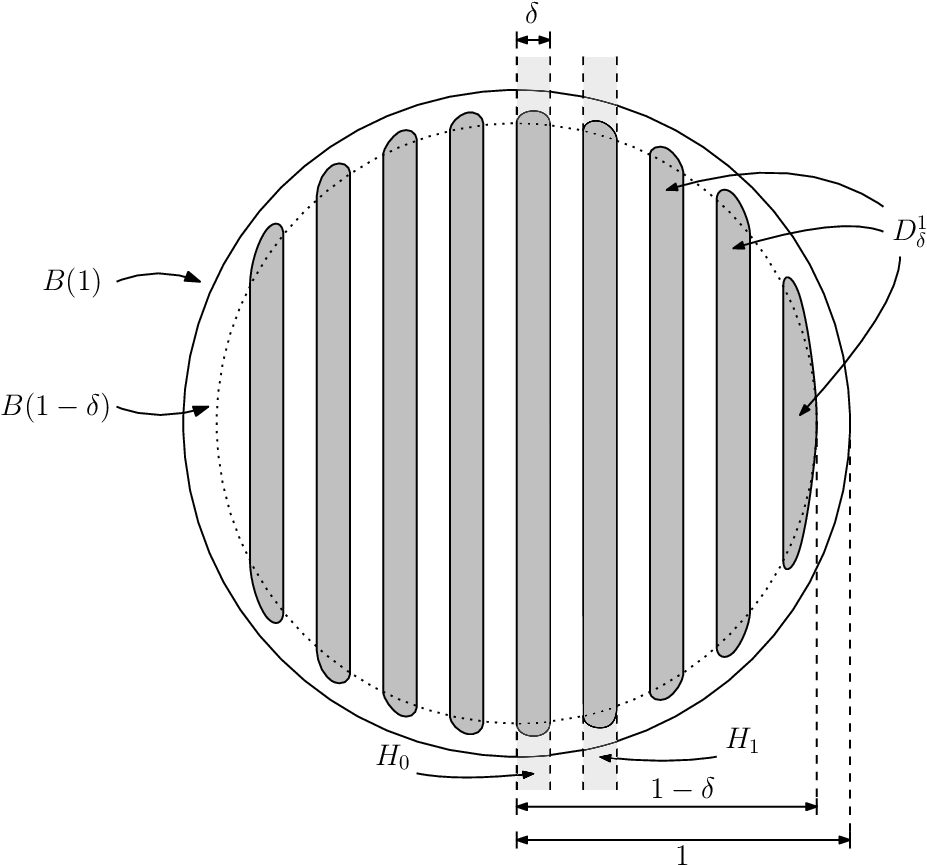}
\end{center}
\caption{A depiction of the set $D^1_\delta$ in the proof of Lemma \ref{l:mscounter}.}
\label{fig:Nonconvex-Projection}
\end{figure}

Fix $\alpha \in (d-2,d-1)$. We claim that
\begin{equation}
    \label{e:claim1}
\lim_{\delta \to 0} \mathrm{Cap}_\alpha(\partial D^1_\delta) = \mathrm{Cap}_\alpha(B(1))  . 
\end{equation} 
Since $\partial B(1) \in \mathcal{C}(D^1_\delta, D^2)$, and since, by Corollary \ref{c:strict}, $\mathrm{Cap}_\alpha(\partial B(1)) < \mathrm{Cap}_\alpha(B(1))$, this yields
\[ \mathcal{I}_\alpha(D^1_\delta,D^2) \le   \mathrm{Cap}_\alpha(\partial B(1))  < \mathrm{Cap}_\alpha(\partial D^1_\delta),  \]
for sufficiently small $\delta > 0$. The proof in the the case $\alpha = d-1$ is similar, replacing \eqref{e:claim1} with the obvious fact that $\mathcal{H}_{d-1}(\partial D^1_\delta)  \to \infty$, so that for sufficiently small $\delta > 0$, 
\[ \mathcal{I}_\alpha(D^1_\delta,D^2)  \le  \gamma_{d-2}^{-1} \mathcal{H}_{d-1}(\partial B(1))  <  \gamma_{d-2}^{-1} \mathcal{H}_{d-1}(\partial D^1_\delta) . \]

It remains to prove \eqref{e:claim1}. Since $D^1_\delta \subseteq B(1)$, it follows from Lemma~\ref{l:capbounds} that
\[ \mathrm{Cap}_\alpha(D^1_\delta ) \le \mathrm{Cap}_\alpha(B(1)) ,\] 
so it remains to prove the complementary bound. Let $\rho = 1 - \delta - \sqrt{\delta}$ and let $x \in B(\rho)$. Let $B' = B'(x)$ be the $(d-1)$-dimensional ball of radius $\sqrt{\delta}$ contained in $\partial D^1_\delta$ such that its center is the closest point $p \in \partial D^1_\delta$ to $x$ (breaking ties arbitrarily). By Proposition \ref{p:subhar} we have $h_{D^1_\delta,\alpha} \ge h_{B',\alpha}$.
Since $|p-x| \le \delta$, by rescaling we have
\[ h_{B',\alpha}(x) \ge \inf_{s \le \sqrt{\delta}} h_{D,\alpha}( s \mathrm{e}_1), \]
where $D$ is the unit ball in $\{0\} \times \R^{d-1}$. By Proposition \ref{p:regular}, $h_{D,\alpha}$ is continuous and $h_{D,\alpha}(x) = 1$ on $D$. Combining we see that, for arbitrary $\eps > 0$,
\[ \inf_{x \in B(\rho)} h_{D^1_\delta,\alpha}(x) > 1 - \eps,  \]
for sufficiently small $\delta > 0$. By Lemma \ref{l:capbounds} and scaling we deduce that
\[  \mathrm{Cap}_\alpha(D_\delta^1 ) \ge (1-\eps)^{-2} \mathrm{Cap}_\alpha(B(\rho)) = (1-\eps)^{-2}  \rho^\alpha \mathrm{Cap}_\alpha(B(1)) .  \]
Recalling that $\rho = 1 - \delta - \sqrt{\delta}$, taking first $\delta \to 0$ and then $\eps \to 0$ we obtain that
\[ \liminf_{\delta \to 0}  \mathrm{Cap}_\alpha(D^1_\delta ) \ge \mathrm{Cap}_\alpha(B(1)) ,\]
which completes the proof of \eqref{e:claim1}.
\end{proof}

\medskip
\section{Beurling-type estimate}
\label{s:be}

In this section we prove the Beurling-type estimate (Proposition \ref{p:be}) using the connection to symmetric stable processes (Section \ref{ss:ssp}). We proceed in two steps, first using a polarisation procedure to reduce to the case of a \textit{pin} (defined below), and then bounding the equilibrium measure at the tip of a pin. The polarisation arguments are similar to those in \cite{oks83} (for Brownian motion) and \cite{bet03} (for the symmetric stable process).

\subsection{Polarisation} 

\begin{figure}[htbp]
\begin{center}
\includegraphics[scale=.6]{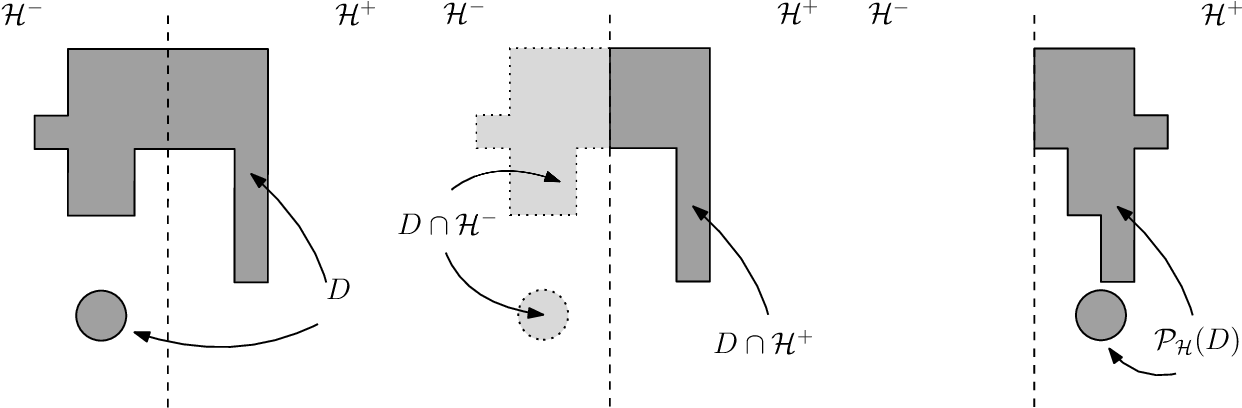}
\end{center}
\caption{A depiction of the polarisation of a compact set $D$ (left panel). After decomposing into $D \cap \mathcal{H}^+$ and $D \cap \mathcal{H}^-$ (middle panel), the latter is reflected in the hyperplane $\mathcal{H}$ (dashed line) to produce $\mathcal{P}_{\mathcal{H}}(D)$ (right panel).}
\label{fig:Polarisation}
\end{figure}

Let $\mathcal{H}$ denote the (oriented) hyperplane $\{ x = (x_1, \ldots, x_d) \in \mathbb{R}^d  : x_1 = 0 \}$ and let $D \subset \R^d$ be a compact set. The \textit{polarisation of $D$ in $\mathcal{H}$} is defined as
\[  \mathcal{P}_\mathcal{H}(D) = ( D \cap \mathcal{H}^+)  \cup \mathcal{R}_\mathcal{H} (D \cap \mathcal{H}^-), \]
where $\mathcal{H}^\pm = \{ x \in \R^d  : x_1 \gtreqless  0 \} $ and $\mathcal{R}_\mathcal{H}$ denotes reflection with respect to $\mathcal{H}$ (see Figure~\ref{fig:Polarisation}). 

\begin{lemma}[Polarisation]
\label{l:pol}
Let $d \ge 1$, $\alpha \in [d-2,d)$.  Then for every $x \in \mathcal{H}^-$, compact $D \subset \R^d$, and compact $B \subset \R^{d}$ such that $\mathcal{R}_\mathcal{H}(B) = B$,
\[ e_{x,D}(B) \le e_{ x,\mathcal{P}_\mathcal{H}(D) \cup B}(B),  \]
where $e_{x,D}(\cdot)  :=  \mathsf{P}_x[ Y_{H(D)} \in \cdot, H(D) < \infty]$ is the hitting distribution for the $\mathrm{SSP}_{\alpha}$.
\end{lemma}

\begin{remark}
By the rotation invariance of the SSP, the same conclusion holds for $\mathcal{H}$ replaced by any (orientated) hyperplane through the origin.
\end{remark}

\begin{corollary}[Reduction to a pin]
\label{c:pin}
Let $d=2$, $\alpha \in (0,1)$, and let $D \subset \R^2$ be compact set such that each path-connected component $\mathcal{C}$ of $D$ satisfies $\mathrm{diam}(\mathcal{C}) \ge 2$. Then for every $x \in \R^2$ and $r > 0$
\[ \mu_{D,\alpha}(B_x(r)) \le \mu_{P_r,\alpha}(B(r)) ,\]
 where $P_r = B(r) \cup ( [r,1] \times \{0\} ) $.
\end{corollary}

In the proof of Lemma \ref{l:pol} it will be convenient to work with a  `lift' of the SSP to a continuous process on $\mathbb{R}^{d+1}$. Let $W = (W_t)_{t \ge 0}$ be a standard Brownian motion on $\R^d$ and let $X = (X_t)_{t \ge 0}$ be an independent Bessel process on $\mathbb{R}^+$ of dimension $\alpha - (d-2)$. The process $(W,X) = (W_t,X_t)_{t \ge 0}$ is a transient continuous strong Markov on $\mathbb{R}^d \times \mathbb{R}^+$ that is isotropic in its first coordinate. Let $\widehat{\mathsf{P}}_x$ denote the law of $(W,X)$ starting from $x \in \mathbb{R}^d \times \mathbb{R}^+$.

It is well-known (\cite{mo69}) that the SSP can be viewed as the boundary trace of $(W,X)$ on the hyperplane $\R^d \times \{0\}$. In particular, denoting by $H$ the first hitting time associated with $(W,X)$, for every compact $D \subset \R^d$ and $x \in \R^d$,
\begin{equation}
    \label{e:lift}
e_{x,D}(\cdot) = \widehat{\mathsf{P}}_{ (x,0) }[ W_{H(D \times \{0\} )} \in \cdot, H(D \times \{0\} )  < \infty ] .
\end{equation} 

\begin{proof}[Proof of Lemma \ref{l:pol}]
Let $Z = (Z_t)_{t \ge 0}$ be a continuous strong Markov and transient process in $\R^d$, symmetric in $\mathcal{H}$, and let $\widehat{P}_x$ denote its law starting from $x \in \R^{d}$. By \eqref{e:lift} (and after replacing $d$ with $d+1$) it suffices to establish the analogous polarisation property for $Z$, namely that for every $x \in \mathcal{H}^-$, compact $D \subset \R^{d}$, and compact $B \subset \R^{d}$ such that $\mathcal{R}_\mathcal{H}(B) = B$,
\[ \widehat{P}_x [ Z_{H(D)} \in B,H(D)  < \infty ] \le \widehat{P}_x [ Z_{H( \mathcal{P}_\mathcal{H}(D) \cup B)} \in B, H( \mathcal{P}_\mathcal{H}(D) \cup B)  < \infty ] .\]
This follows by considering an excursion decomposition of $Z$ with respect to $\mathcal{H}$, see e.g.\ the proof of \cite[Lemma 1]{oks83} (which, while written for Brownian motion on $\R^2$, extends to any continuous strong Markov and transient processes that is symmetric in $\mathcal{H}$).
\end{proof}

\begin{proof}[Proof of Corollary \ref{c:pin}]
We may assume that $r \in (0,1/2)$ and that $B_x(r)$ has non-empty intersection with $D$. Recall that every path-connected component of $D$ has diameter at least $2$. In particular, there exists a simple path $\gamma: [0,1] \to \R^2$ such that $\gamma(0) \in \partial B_x(r)$, $\gamma(1) \in \partial B_x(1)$, and $\gamma(0,1) \subseteq (D \cap \mathrm{int}(B_x(1)) ) \setminus B_x(r)$.
Since $\mu_{D,\alpha}(B(r))$ is increasing (resp.\ decreasing) with respect to $D \cap B(r)$ (resp.\ $D \cap B(r)^c$), and by the translation and rotation invariance of the SSP, we may assume that $x = 0$, $D = B(r) \cup \gamma[0,1]$, and $\gamma(1) = (1,0) \in \partial B(1)$. In particular, considering the projection of $\gamma$ onto $\R \times \{0\}$, and by the monotonicity of capacity under projection (see Lemma \ref{l:cont}), 
\begin{equation}
    \label{e:capmon}
\mathrm{Cap}_\alpha(D) \ge \mathrm{Cap}_\alpha(P_r) .
\end{equation}
Fix $\eps > 0$, let $w \in (-\infty, 0] \times \{0\}$, and let $\eta \in (r,1/2)$ be sufficiently close to $r$ so that $e_{w,P_r}( (r,\eta] \times \{0\} ) < \eps$.  For $j \in \N$, define the (oriented) line $\mathcal{H}_j$ that forms angle $\pi/j$ with $\{x_2 = 0\}$, oriented so that $\mathcal{H}_1^- = \{ x_2 \le 0 \}$ and $w \in \mathcal{H}_j^-$ for $j \ge 1$, and consider the associated polarisation $\mathcal{P}_{\mathcal{H}_j}$. Since each $\mathcal{P}_{\mathcal{H}_j}$, $j \geq 1$, preserves path-connectivity and the point $\gamma(1) = (1,0)$, and also $B(r)$ and $B(1) \setminus B(r)$ are both invariant under the reflections $\mathcal{R}_{\mathcal{H}_j}$, $j \geq 1$, we obtain that for $n \in \N$, the iterated polarisation $\mathcal{P}_{\mathcal{H}_n} \circ \mathcal{P}_{\mathcal{H}_{n-1}}  \circ \cdots \circ \mathcal{P}_{\mathcal{H}_1} (\gamma) $ is a path $\gamma_n = \mathcal{P}_{\mathcal{H}_n} \circ \mathcal{P}_{\mathcal{H}_{n-1}}  \circ \cdots \circ  \mathcal{P}_{\mathcal{H}_1}(\gamma)$ lying inside the wedge $\{ s\exp(i\theta) : s> 0, \theta \in [0,1/n]\}$ connecting $\partial B(r)$ to $\gamma(1) = (1,0)$. Hence applying Lemma \ref{l:pol} iteratively, with $\mathcal{H}$ replaced by, successively, $\mathcal{H}_j$, $j =1,2,\ldots, n$, we obtain
\[ e_{w,D}(B(r)) \le e_{w, B(r) \cup \gamma_n[0,1]}(B(r))   \]
(see also Figure~\ref{fig:Pin} for an illustration of the procedure).

\begin{figure}[htbp]
\begin{center}
\includegraphics[scale=.7]{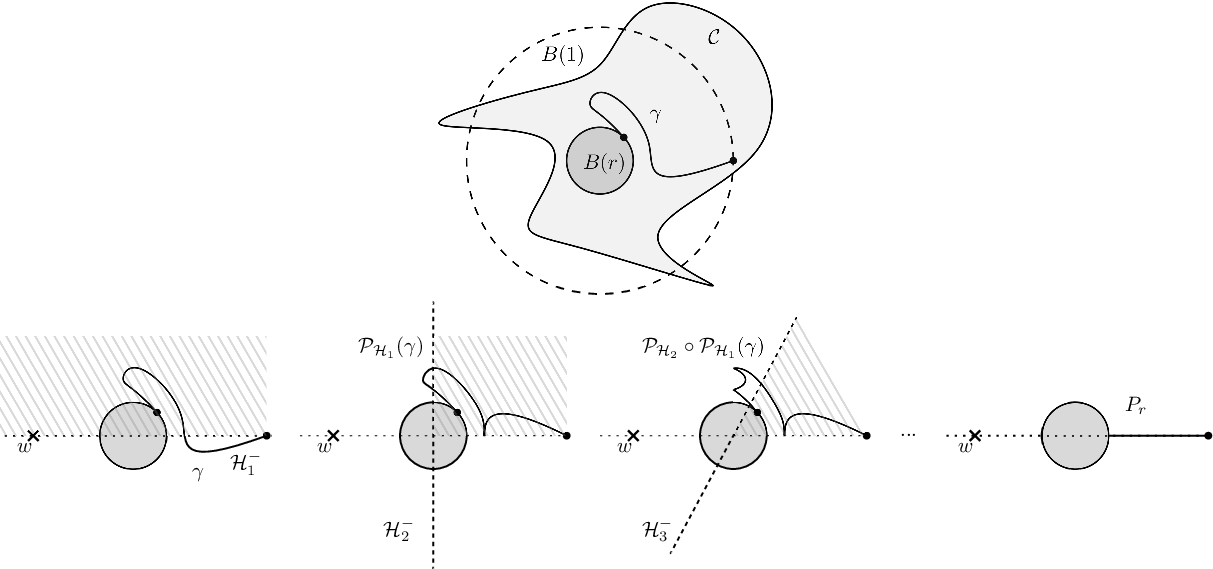}
\end{center}
\caption{An illustration of the  proof of Corollary \ref{c:pin}. Top panel: the path $\gamma$ in a connected component $\mathcal{C}$ of $D$. Bottom panel: the first three iterated polarisations of $\gamma$ and the limiting pin $P_r$.}
\label{fig:Pin}
\end{figure}

Write $P_r = B(r) \cup L_r$, where $L_r = [r,1] \times \{0\}$. By the strong Markov property at $H(P_r)$ we have
\begin{align*}
 e_{ w, B(r) \cup \gamma_n[0,1]}(B(r))  - e_{ w, P_r}(B(r)) & \le \int_{L_r}  \mathsf{P}_y[ H(B(r)) < H(\gamma_n[0,1]) ]  e_{w,P_r}( \mathrm{d} y) \\
 & \le \eps + \sup_{y \in (\eta,1] \times \{0\} }   \mathsf{P}_y[ H(B_y(\eta)^c) < H(\gamma_n[0,1]) ]  .  
 \end{align*}
By projecting $\gamma_n[0,1]$ onto $\R \times \{0\}$, and using Lemma \ref{l:cont}, for every  $y \in (\eta,1] \times \{0\}$ and $t \in [1/n, \eta] $
\[ \mathrm{Cap}_\alpha( B_y(t) \cap \gamma_n[0,1] )\ge  \mathrm{Cap}_\alpha ( B_y(t) \cap ( [r,1] \times \{0\} ). \] 
Since $[r,1] \times \{0\}$ contains either $[y,y+t] \times \{0\}$ or $[y-t,y] \times \{0\}$, by monotonicity, scaling, and the fact that $\mathrm{Cap}_\alpha([0,1] \times \{0\}) > 0$ (since $\alpha \in (0,1)$), we have
\[ \mathrm{Cap}_\alpha( B_y(t) \cap ( [r,1] \times \{0\} ) ) \ge  \mathrm{Cap}_\alpha( [y,y+t] \times \{0\}  )  \ge c_\alpha \mathrm{Cap}_\alpha( B_y(t) ) .\]
Hence by Lemma \ref{l:hit2}, and the scaling properties of the SSP, there is $c = c_{\alpha,\eta} > 0$ such that $\mathsf{P}_y[ H(B_y(\eta)^c) < H(\gamma_n[0,1]) ] < c n^{-c} $ for all $y \in (\eta,1] \times \{0\}$. Taking $n \to \infty$ and then $\eps \to 0$, we see that
\[  e_{w,D}(B(r)) \le e_{w, P_r}(B(r)) . \]
Combining with \eqref{e:capmon}, and by Lemma \ref{l:hit} and the portmanteau lemma (recall that $D = B(r) \cup \gamma[0,1]$, and note that $\mu_{D,\alpha}$ cannot charge $\gamma(0)$), we conclude that
\begin{equation*} 
\mu_{D,\alpha}( B(r)) = \lim_{|w| \to \infty}  \frac{ e_{w,D}(B(r))}{\mathrm{Cap}_\alpha(D) |w|^{-\alpha} }  \le  \lim_{|w| \to \infty} \frac{ e_{w,P_r}(B(r))}{\mathrm{Cap}_\alpha(P_r) |w|^{-\alpha} }  =  \mu_{P_r,\alpha}(B(r))  . \qedhere 
\end{equation*}
\end{proof}

\subsection{Proof of Proposition \ref{p:be}}
 As discussed after the statement of Proposition \ref{p:be}, we may assume that $d=2$ and $\alpha \in (0,1)$. Fix $x \in \R^2$ and $M \ge 2$, and suppose $r \in (0,1/M)$. Abbreviate $L_t = [0,t] \times \{0\}$. By the strong Markov property at $H(B(r))$ we have, for any $x \in \R^d$,
\[e_{ x, P_r }(B(r))  - e_{ x, L_1 }( L_{Mr} )  \le \int_{B(r)}  \mathsf{P}_y[ H(B(Mr)^c) < H(L_{Mr} ) ]  e_{x,P_r}(\mathrm{d} y),  \]
 and so
 \[  e_{x,P_r}(B(r)) \le \frac{e_{ x, L_{1}}(L_{Mr} )}{ 1 - \sup_{y \in B(r)} \mathsf{P}_y \big[ H(B(Mr)^c) < H(L_{Mr} )  \big]  }  .  \]
Recalling that $\alpha < 1$, for every  $y \in B(r)$ and $t \in [r, (M-1)r] $ we have
\[ \mathrm{Cap}_\alpha( B_y(t) \cap ( L_{Mr} ) ) \ge  \mathrm{Cap}_\alpha(  L_t   ) \ge \eta \mathrm{Cap}_\alpha( B(t)  ), \]
for some $\eta = \eta_\alpha > 0$. Hence by Lemma \ref{l:hit2}, and the scaling properties of the SSP, there is $c = c_{\alpha} > 0$ such that 
\[ \mathsf{P}_y \big[ H(B(Mr)^c) < H(L_{Mr} )  \big]  \le \mathsf{P}_y \big[ H(B_y((M-1)r)^c) < H( L_{Mr} ) \big]  <  (M-1) ^{-c},  \] 
for all $y \in B(r)$. In particular, since also $\mathrm{Cap}_\alpha(P_r) \ge   \mathrm{Cap}_\alpha(L_{1} )$ (see Lemma \ref{l:capbounds}), for $M = M_\alpha$ sufficiently large we have
\[ \frac{ e_{ x, P_r }(B(r)) }{ \mathrm{Cap}_\alpha(P_r) |x|^{-\alpha} } \le \frac{ 2 e_{ x, L_{1} }( L_{Mr} ) }{ \mathrm{Cap}_\alpha(L_{1} ) |x|^{-\alpha}} . \]
By Lemma \ref{l:hit} and the portmanteau lemma (and noting that $\mu_{P_r,\alpha}$ cannot charge the point $(r,0)$), we therefore have, for $r$ sufficiently small (depending on $\alpha$),
\[ \mu_{P_r,\alpha}(B(r)) = \lim_{|x| \to \infty} \frac{ e_{ x, P_r }(B(r)) }{ \mathrm{Cap}_\alpha(P_r) |x|^{-\alpha} } \le \lim_{|x| \to \infty}   \frac{ 2 e_{ x, L_{1} }( L_{Mr} ) }{ \mathrm{Cap}_\alpha(L_{1} ) |x|^{-\alpha}}  = 2 \mu_{L_{1} , \alpha}( L_{Mr} ) .\]
By Proposition \ref{p:ball},  there exists a $c = c_\alpha > 0$ such that $\mu_{L_1 , \alpha}( L_{Mr} ) \le c(Mr)^{(1+\alpha)/2}$. Combining with Corollary \ref{c:pin} gives the result for $r$ sufficiently small, which is enough to conclude.

\medskip
\section{Solidification of porous interfaces}
\label{s:solid}

In this section we establish \textit{solidification}-type estimates for the $\alpha$-Riesz capacity of \textit{porous interfaces}. These bound from below the capacity of certain `porous' approximation of cut-sets by the cost of the $\alpha$-Riesz minimal surface. The porous approximations we consider are similar in spirit to the ones in~\cite{ns20}, where such solidification estimates were established for the harmonic capacity. We establish two variants of these estimates: the first concerns sets which form a cut-set upon suitable expansion, the second concerns a broader class of sets which form a cut-set upon projection \textit{and} expansion.

Throughout this section we let $D^1 \subseteq D^2 \subset \R^d$, $d \geq 2$, be compact sets, with $D^2$ simply connected, and let $\delta > 0$, $\eta \in (0,1)$ be parameters.

\subsection{Solidification for porous interfaces}
A \textit{porous interface} (with parameters $\delta > 0$, $\eta \in (0,1)$) is a $d$-regular compact set $V \subset \R^d$ such that there exists a finite collection $\{B_i\}_{i = 1}^{\mathcal{N}}$ of translations of the ball $B(\delta)$ satisfying the following properties:
\begin{enumerate}
\item $S := \bigcup_{i = 1}^{\mathcal{N}} B_i  \in \mathcal{C}(D^1,D^2)$;
\item For every $i \in \{1,...,\mathcal{N}\}$, $\mathrm{Cap}_\alpha( V \cap B_i) \ge \eta \mathrm{Cap}_\alpha(B(\delta))$.
\end{enumerate}
In words, one can approximate $V$ by the cut-set $S = \bigcup_{i=1}^{\mathcal{N}} B_i$ whose local capacity (on scale $\delta)$ is comparable to that of $V$. Let $\mathcal{S}^\eta_{\delta}$ denote the collection of porous interfaces with parameters $(\delta,\eta)$. Our assumption that $V$ be $d$-regular is only so that we may apply Proposition \ref{p:suphar} to $V$, and is relevant only in the regime $\alpha \in (0, d-2)$. 

\begin{figure}[htbp]
\begin{center}
\includegraphics[scale=.47]{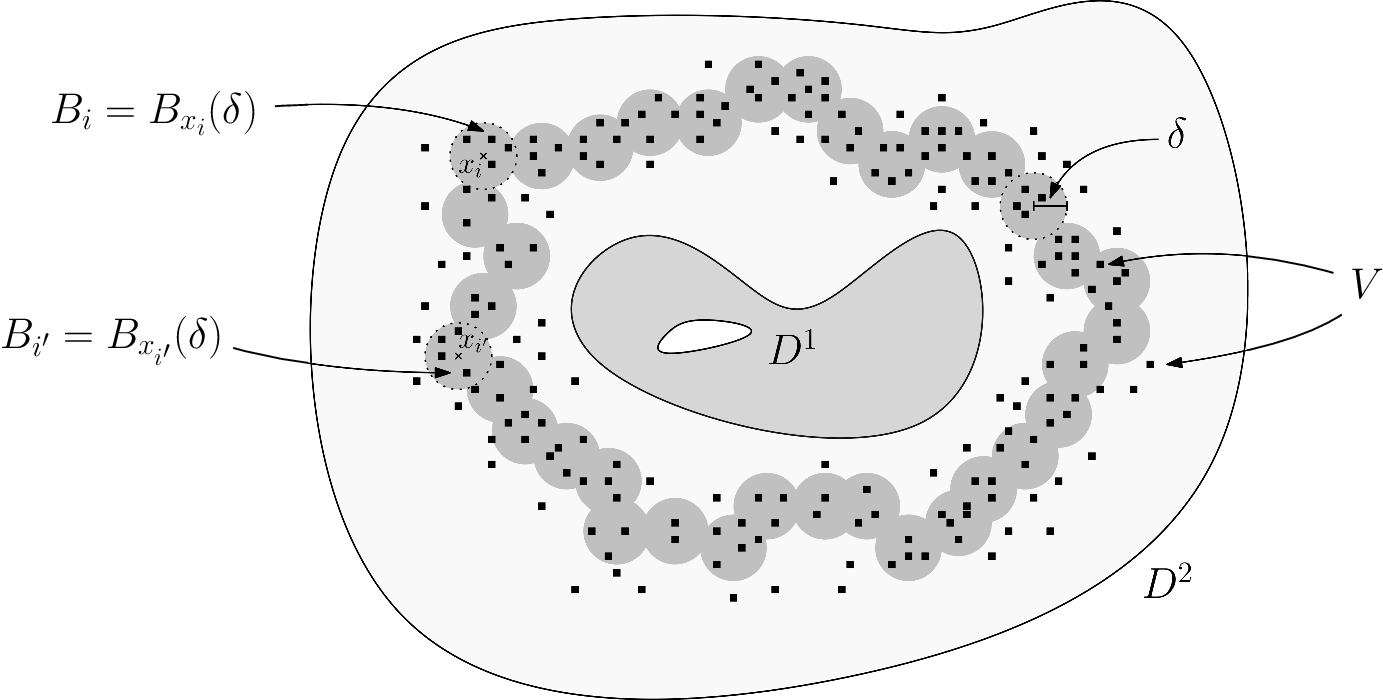}
\end{center}
\caption{An illustration of a porous interface  $V \in \mathcal{S}^\eta_\delta$, with the sets $D^1$, $D^2$, and $S \in \mathcal{C}(D^1,D^2)$ depicted. In each ball $B_i$ constituting $S$, there is a substantial presence of $V$, as measured by the `local capacity' $\mathrm{Cap}_\alpha( V \cap B_i)$.}
\label{fig:Porous-interface}
\end{figure}

Observe that, by a suitable thinning of $\{B_i\}_{i = 1}^{\mathcal{N}}$, and up to possibly replacing $\delta \mapsto 3\delta$ and taking $\delta$ sufficiently small, we can and will assume that the $\{B_i\}_{i = 1}^{\mathcal{N}}$ associated with some $V \in \mathcal{S}^\eta_{\delta}$ are relatively sparse, in the precise sense that there exists a $c_d > 0$ such that, for all $L \ge 1$, 
\begin{equation}
\label{eq:sparsity-bound}
\sup_{1 \leq i \leq \mathcal{N}} | \{ j \in \{1,...,  \mathcal{N}\} \, : \, d(B_i, B_j) \le L \delta \} | \le c_d L^d.
\end{equation}
If $D^1$ and $D^2$ are smooth compact domains, then by further thinning (for instance replacing $S = \bigcup_{i =1}^{\mathcal{N}} B_i$ by the union over all the balls in $\{B_i\}_{i = 1}^{\mathcal{N}}$ that intersect $\partial^{\textrm{out}} U \in \mathcal{C}(D^1,D^2)$, where $U$ is the set open set with $\mathrm{int}(D^1) \subseteq U \subseteq \mathrm{int}(D^2) $ with $\partial U \subseteq S$ guaranteed to exist by Lemma \ref{l:reduce} (2)), we may also assume that every connected component of $S$ has diameter larger than some fixed positive constant (namely the diameter of the smallest connected component of $D^1$).

\smallskip
The following proposition guarantees that, in certain regimes, the capacity of a porous interface is asymptotically bounded below by that of a minimal cut-set. 

\begin{proposition}
\label{p:solid1}
Suppose $D^1 \subseteq D^2 \subset \mathbb{R}^d$ are smooth compact domains, and either (i) $\alpha \in (0,d-2]$, (ii) $d=2$ and $\alpha \in (0,1)$, or (iii) $\alpha \in (d-2,d-1)$ and $D^1$ is convex. Then for every $\eta \in (0,1)$, 
\[  \liminf_{\delta \to 0} \inf_{V \in \mathcal{S}^\eta_{\delta} } \mathrm{Cap}_\alpha(V) \ge \mathcal{I}_\alpha(D^1, D^2) . \]
\end{proposition}

In the harmonic regime $\alpha = d-2$, Proposition \ref{p:solid1} will follow easily from more general solidification estimates for Brownian motion in \cite{ns20}. We extend this to other regimes using three distinct arguments: in the superharmonic regime $\alpha \in (0, d-2]$ we make directly a comparison to the harmonic case $\alpha = d-2$; if $d=2$ and $\alpha \in (0,1)$ we use a strategy similar to in \cite{ms24}, in which a crucial role is played by the Beurling-type estimate on $\mu_{S,\alpha}$ (Proposition \ref{p:be}); if $D^1$ is convex we take advantage of the contractive property of projection and use the regularity of $\mu_{\partial D^1, \alpha}$ in place of the Beurling-type estimate.

\begin{proof}[Proof of Proposition \ref{p:solid1}]
Fix $\eta \in (0,1)$, let $V \in \mathcal{S}^\eta_{\delta}$, let $\{B_i\}_{i= 1}^{\mathcal{N}}$ be the collection of translations of $B(\delta)$ associated with $V$ in the definition, and recall that $S = \bigcup_{i=1}^{\mathcal{N}} B_i$.

\smallskip
\noindent \textit{Harmonic regime $\alpha  = d-2$.}  
Recall that $H(A)$ is the first hitting time of a Borel set $A \subseteq \R^d$ by Brownian motion, and let $\mathsf{P}_x$ be the Wiener measure starting from $x \in \R^d$.

Fix $\eps' > 0$, and a compact domain $D' \subset \mathrm{int}(D^1)$ such that $\mathrm{Cap}_{d-2}(D') > \mathrm{Cap}_{d-2}(D^1) - \eps'$ (the latter is possible by Lemma \ref{l:approxwithin}). By Lemma \ref{l:capbounds} we have, for every $V \in \mathcal{S}_\delta^\eta$, 
\begin{align}
    \label{e:compare}
 \mathrm{Cap}_{d-2}(V)  &\ge \mathrm{Cap}_{d-2}(D') \inf_{x \in D'} h^2_{V,d-2}(x)   = \mathrm{Cap}_{d-2}(D')  \inf_{x \in D'} ( 1 - \mathsf{P}_x[ H(V) = \infty] )^2   \\
\nonumber & >  \big( \mathrm{Cap}_{d-2}(D^1)  - \eps'\big)  \inf_{x \in D'} ( 1 - \mathsf{P}_x[ H(V) = \infty] )^2  . 
 \end{align}
Recalling that $ \mathcal{I}_{d-2}(D^1, D^2) = \mathrm{Cap}_{d-2}(\partial^{\mathrm{out}} D^1) =  \mathrm{Cap}_{d-2}(D^1)$ by Proposition \ref{p:mincut} and Lemma \ref{l:super}, and since $\eps' > 0$ was arbitrary, it remains to argue that
\begin{equation}
    \label{e:hitting2}
\lim_{\delta \to 0} \sup_{V \in \mathcal{S}^\eta_{\delta} } \sup_{x \in D'} \mathsf{P}_x[ H(V) = \infty] = 0 , 
\end{equation}  
which will follow by comparing with \cite[Theorem 3.1]{ns20}, as we now explain.

To that end, we define for $\ell_* \geq 0$,
\begin{equation}
\label{eq:Segmentation}
\begin{split}
\mathcal{U}_{\ell_*,D'} = & \;\mbox{the collection of bounded Borel subsets $\widetilde{U}_0$ for which the}
\\[-0.5ex]
&\; \mbox{local density of $\R^d \setminus \widetilde{U}_0 $ for any box centered at a point of $D'$}
\\[-1ex]
&\; \mbox{with side-length $2 \cdot 2^{-\ell}$ is at most $\frac{1}{2}$ when $\ell \ge \ell_*$}
\end{split}
\end{equation}
(see~\cite[(2.6)]{ns20} for the precise definition), and for $\widetilde{U}_0 \in \mathcal{U}_{\ell_*,D'}$, $\eps > 0$, and $\eta' \in (0,1)$ the class of compact sets 
\[
\mathcal{S}_{\widetilde{U}_0, \eps, \eta' } = \{ \Sigma \subset \R^d \text{ compact } :  \inf_{x \in \partial \widetilde{U}_0} \mathsf{P}_x[H(\Sigma) < \tau_{\eps}] \geq \eta' \}
\]
(with $\tau_\eps := \inf\{t \geq 0 \, : \, |X_t - X_0| \geq \eps \}$). Let $U_0 = S^{\text{fill}}$, so that $\partial^{\mathrm{out}} S = \partial U_0 = \partial U_0^c$. Noting that the distance from $U_0$ to $D'$ is larger than $2^{-\ell_\ast}$ for some fixed integer $\ell_\ast$ (depending on $D^1$ and $D'$), we obtain immediately from the definition~\eqref{eq:Segmentation} that  $U_0 \in \mathcal{U}_{\ell_\ast,D'}$, see also below (0.1) in~\cite{ns20}. 

Moreover, by Lemma \ref{l:hit1}, and since $\mathrm{Cap}_{d-2}( V \cap B_i) \ge \eta \mathrm{Cap}_{d-2}(B(\delta))$ for all $i \in \{1,...,\mathcal{N}\}$ by assumption, there exists $\eta' \in (0,1)$ such that, for every $\eps > 0$ and sufficiently small $\delta > 0$ (depending on $\eps > 0$), 
\begin{equation}
    \label{e:hitting}
 \inf_{x \in \partial B_i } \mathsf{P}_x \big( H(V \cap B_i)  < H(\partial (B_i^{+(\eps-\delta) } ) \big) \geq \eta' , 
 \end{equation}
which ensures that $V \in \mathcal{S}_{U_0, \eps, \eta' }$. 

Taking first $\delta \to 0$ and then $\eps \to 0$ we deduce that 
\begin{equation}
    \label{e:harmonic-B}
 \limsup_{\delta \to 0} \sup_{V \in \mathcal{S}^\eta_{\delta} } \sup_{x \in D'} \mathsf{P}_x[ H(V) = \infty] \le   \limsup_{\eps \to 0} \sup_{\widetilde{U}_0 \in  \mathcal{U}_{\ell_\ast,D'}  } \sup_{V \in \mathcal{S}_{\widetilde{U}_0, \eps, \eta' } }   \sup_{x \in D'} \mathsf{P}_x[ H(V) = \infty]  . 
\end{equation}
By~\cite[Theorem 3.1]{ns20}, the right-hand side of \eqref{e:harmonic-B} is $0$, which establishes~\eqref{e:hitting2}.

\smallskip

\noindent \textit{Superharmonic regime $\alpha \in (0,d-2)$.} The proof is the same as in the harmonic regime with two modifications.

First, using Proposition \ref{p:suphar}, we replace the left-hand side of \eqref{e:compare} with 
\[  \mathrm{Cap}_{\alpha}(V)  \ge \mathrm{Cap}_{\alpha}(D')  \inf_{x \in D'} h^2_{V,\alpha}(x)   \ge \mathrm{Cap}_{\alpha}(D')  \inf_{x \in D'} h^2_{V,d-2}(x)   , \] 
and hence it is still sufficient to establish  \eqref{e:hitting2}. 

Second, in deducing  \eqref{e:hitting}, we may replace the assumption $\mathrm{Cap}_{d-2}( V \cap B_i) \ge \eta \mathrm{Cap}_{d-2}(B(\delta))$  with
$\mathrm{Cap}_\alpha( V \cap B_i) \ge \eta \mathrm{Cap}_\alpha(B(\delta))$. This is since, by Lemma \ref{l:capbounds2} and scale-invariance, for every compact $A \subseteq B(\delta)$
\begin{align*} 
\frac{ \mathrm{Cap}_{d-2}( A) }{  \mathrm{Cap}_{d-2}(B(\delta))  } & \ge  (2\delta)^{d-2-\alpha}   \frac{ \mathrm{Cap}_{\alpha}( B(\delta)) }{  \mathrm{Cap}_{d-2}(B(\delta))  } \frac{ \mathrm{Cap}_{\alpha}( A) }{  \mathrm{Cap}_{\alpha}(B(\delta))  } \\
& =  \frac{2^\alpha  \mathrm{Cap}_{\alpha}( B(1)) }{  2^{d-2} \mathrm{Cap}_{d-2}(B(1))  }   \frac{ \mathrm{Cap}_{\alpha}( A) }{  \mathrm{Cap}_{\alpha}(B(\delta))  } ,
\end{align*}
and so we can simply replace $\eta'$ in \eqref{e:hitting} with a smaller constant.

\smallskip
\noindent \textit{Regime $d=2$ and $\alpha \in (0,1)$.} Let $\mu' = \mu_{S,\alpha}$ and fix $\eps > 0$.  Observing that  $ \mathcal{I}_{\alpha}(D^1, D^2) \le \mathrm{Cap}_{\alpha}(S)$, it suffices to prove that, for $\eta \in (0,1)$,
\begin{equation}
    \label{e:energy}
  \text{for sufficiently small $\delta > 0$ and all $V \in \mathcal{S}_\delta^\eta$, } \inf_{\mu \in \mathcal{P}(V) } E_\alpha[\mu]   \le  E_\alpha[ \mu']  ( 1 + \eps) , \end{equation}
since then we have
\[   \mathrm{Cap}_{\alpha}(V) \stackrel{\eqref{eq:Standard-Cap-bounds}}{ \ge}   \big( E_\alpha[ \mu' ] (1+ \eps) \big)^{-1} = \mathrm{Cap}_{\alpha}(S) \big(1 + \eps \big)^{-1}  \ge \mathcal{I}_{\alpha}(D^1, D^2) \big(1 + \eps \big)^{-1}   , \]
which completes the proof by taking $\delta \to 0$ and then $\eps \to 0$.

Let us define a suitable $\mu \in \mathcal{P}(V)$.  First, let $\{\widehat B_i\}_{i = 1}^{\mathcal{N}}$ be the disjoint collection of Borel sets defined as $\widehat{B}_1 = B_1$ and inductively as $\widehat{B}_i = B_i \setminus \bigcup_{j < i} \widehat{B}_j$, for $i \in \{2,...,\mathcal{N}\}$ so that $\bigcup_{i =1}^{\mathcal{N}} \widehat{B}_i = S$. Then, for each $1 \leq i \leq \mathcal{N}$, we define a measure $\mu_i$ on $B_i$ via
\begin{equation}
    \label{eq:mu-restriction-def}
\mathrm{d} \mu_i =  \mu'(\widehat{B}_i)  \mathrm{d}\mu_{V \cap B_i, \alpha} , 
\end{equation}
and finally define $\mu = \sum_{i = 1}^{\mathcal{N}} \mu_i \in \mathcal{P}(V)$.

Let $K \ge 1$ be a parameter and $\delta > 0$. Recall from~\eqref{eq:sparsity-bound} that, possibly after replacing $\delta \mapsto 3 \delta$, we can and will assume that $\sup_i | \{j : d(B_i, B_j) \le K \delta \} | \le c_d K^d$ for some $c_d > 0$. We define `near-diagonal' and `off-diagonal' index sets 
\begin{equation}
\label{eq:Diagonal-off-diagonal-index-sets}
    \begin{cases}
        &\mathcal{D}_K = \{(i,j) \in  \{1,...,\mathcal{N}\}^2 : d(B_i , B_j ) \le K \delta \}, \text{ and}\\
        &\mathcal{O}_K = \{(i,j) \in  \{1,...,\mathcal{N}\}^2 : d(B_i , B_j ) > K \delta \}.
    \end{cases}
\end{equation}
We bound their respective contribution to $E_\alpha[\mu]$ separately.

For the diagonal set,
\begin{equation}
\label{eq:Diagonal-part-def}
\begin{split}
D  & := \sum_{(i,j) \in \mathcal{D}_K} \iint k_\alpha(x-y) \, \mu_i(\mathrm{d} x) \mu_j(\mathrm{d}y) \\ 
& = \sum_{(i,j) \in \mathcal{D}_K}  \mu'(\widehat{B}_i)  \mu'(\widehat{B}_j) E_\alpha \big[ \mu_{V \cap B_i,\alpha}, \mu_{V \cap B_j,\alpha} \big] \\
& \le  c_d K^d \sup_{i \in \{1,...,\mathcal{N}\} }  \mu'(B_i) \sup_{i \in \{1,...,\mathcal{N}\} }  \big( \mathrm{Cap}_\alpha(V \cap B_i) \big)^{-1},
\end{split}
\end{equation}
where the last step uses $\sum_{i =1}^{\mathcal{N}} \mu'( \widehat{B}_i) = 1$, $ \widehat{B}_i \subseteq B_i$, $| \{ j \in \{1,...,\mathcal{N}\} : (i,j) \in \mathcal{D}_K  \} | \le c_d K^d$, the Cauchy-Schwarz inequality, and the definition of capacity. Recall that we may assume that every component of $S$ has diameter bounded below by a positive constant depending only on $D^1$. Hence by the Beurling-type estimate (Proposition \ref{p:be}) there exists $c_{D^1,\alpha} > 0$ such that
\[   \sup_{i \in \{1,...,\mathcal{N}\} } \mu'(B_i) < c_{D^1,\alpha} \delta^{(\alpha+1)/2}. \]
Moreover by assumption we have 
\[ \sup_{i \in \{1,...,\mathcal{N}\} } \big( \mathrm{Cap}_\alpha(V \cap B_i) \big)^{-1} \le \eta^{-1} \mathrm{Cap}_\alpha(B(\delta)) ^{-1}  = \eta^{-1} \delta^{-\alpha}  \mathrm{Cap}_\alpha(B(1))^{-1}  .\]
Combining, we see that $D \le  c_{D^1,\alpha,\eta, K} \delta^{(1-\alpha)/2}$.  

For the off-diagonal set, we define for $K \geq 1$ the expression $h_K := \left( 1 + 2/K\right)^{\alpha} (\to 1$, as $K \to \infty$), and bound
\begin{equation}
\label{eq:Off-Diagonal-part-def}
\begin{split}
O & := \sum_{(i,j) \in \mathcal{O}_K}    \iint k_\alpha(x-y) \, \mu_i(\mathrm{d} x) \mu_j(\mathrm{d}y)  \\
& \le  h_K  \sum_{(i,j) \in \mathcal{O}_K}  \iint  k_\alpha(x-y) \, \mu'|_{\widehat{B}_i} ( \mathrm{d}x) \mu'|_{\widehat{B}_j}(\mathrm{d}y) \\
& \le  h_K   \iint  k_\alpha(x-y) \, \mu'(\mathrm{d} x) \mu'(\mathrm{d}y) = h_K E_\alpha[\mu' ] , 
\end{split}
\end{equation}
where the first inequality used that
\begin{equation}
    \label{e:hk}
 \sup_{(i,j) \in \mathcal{O}_K}  \frac{  \sup_{x \in B_i, y \in B_j} k_\alpha(x-y) }{  \inf_{x \in B_i, y \in B_j} k_\alpha(x-y) }  \le \Big( \frac{ (K \delta)^{-\alpha} } { ((K+2)\delta)^{-\alpha} } \Big) = h_K. 
\end{equation} 
Combining, we have 
\[ E_\alpha[\mu] = D + O \le c_{D^1,\alpha,\eta, K}  \delta^{(1-\alpha)/2} + h_K E_\alpha[\mu' ], \] 
which completes the proof of \eqref{e:energy} by taking $K$ sufficiently large.

\smallskip
\noindent \textit{Regime $\alpha \in (d-2,d-1)$ and $D^1$ convex.} The proof is similar to the previous regime. Let $\nu = \mu_{\partial D^1, \alpha}$ and fix $\eps > 0$. Similarly to the strategy in the previous regime (c.f.\ \eqref{e:energy}), it suffices to prove that, 
\begin{equation}
    \label{e:energy2}
  \text{for sufficiently small $\delta > 0$, and all $V \in \mathcal{S}^\eta_\delta$, } \inf_{\mu \in \mathcal{P}(V) } E_\alpha[\mu]   \le  E_\alpha[ \nu]  ( 1 + \eps)  . \end{equation}

Let us define a suitable $\mu \in \mathcal{P}(V)$. Let $I = \pi_{D^1}^{-1}(\partial D^1) = \R^d \setminus \mathrm{int}(D^1)$. Let $\mu'$ be a measure on $S \cap I$ such that $\nu$ is the push-forward of $\mu'$ under $\pi_D$ (the existence of such a $\mu'$ is guaranteed since $\pi_D|_I$ is a convex projection that maps $S \cap I$ onto $\partial D$). Then define the disjoint Borel sets $\{\widehat{B}_i\}_{i = 1}^{\mathcal{N}}$, the  measures $\mu_i$, $i \in \{1,...,\mathcal{N}\}$ and the measure $\mu = \sum_{i =1}^{\mathcal{N}} \mu_i$, exactly as in the proof of the previous regime (see~\eqref{eq:mu-restriction-def}).

Let $K \ge 1$ be a parameter. Possibly after replacing $\delta \mapsto 3 \delta$, we can and will assume that $\sup_i | \{j : d( \pi_{D^1}(B_i), \pi_{D^1}(B_j) ) \le K \delta \} | \le c_d K^{d-1}$. In analogy to~\eqref{eq:Diagonal-off-diagonal-index-sets}, we define `near-diagonal' and `off-diagonal' index sets
\begin{equation}
\label{eq:Diagonal-off-diagonal-index-sets-subharmonic-regime}
\begin{cases}
     & \bar{\mathcal{D}}_K = \{(i,j)  \in  \{1,...,\mathcal{N}\}^2: d( \pi_{D^1}(B_i) , \pi_{D^1}(B_j) ) \le K \delta \}, \text{ and}\\
        &\bar{\mathcal{O}}_K = \{(i,j) \in  \{1,...,\mathcal{N}\}^2 :  d( \pi_{D^1}(B_i) , \pi_{D^1}( B_j)  ) > K \delta  \}.
        \end{cases}
\end{equation}
and define $\bar{D}$, $\bar{O}$ as in~\eqref{eq:Diagonal-part-def},~\eqref{eq:Off-Diagonal-part-def} the previous regime (with the index sets $\bar{\mathcal{D}}_K$ and $\bar{\mathcal{O}}_K$ defined in~\eqref{eq:Diagonal-off-diagonal-index-sets-subharmonic-regime}). Then, similarly to the bound in the previous regime, 
\begin{align*} 
\bar{D} \le  c_d K^{d-1} \sup_{i \in \{1,...,\mathcal{N}\}} \mu'( B_i)  \sup_{i \in \{1,...,\mathcal{N}\}}  \big( \mathrm{Cap}_\alpha(V \cap B_i) \big)^{-1} .
\end{align*}
Since $D^1$ is a smooth compact domain, there exist a constant $c_{D^1}$ such that, for all $\delta > 0$, $\mathcal{H}_{d-1}( \pi_{D^1}(B_i \cap I) ) \le c_{D^1}  \delta^{d-1} $. Since $\nu$ is upper $(d-1)$-regular (Proposition \ref{p:smooth}) we therefore have  
\[ \mu'(B_i) =\nu(\pi_{D^1}(B_i \cap I) ) \le c'_{D^1} \delta^{d-1}  . \]
Since also (using the definition of porous interfaces)  
\[   \big( \mathrm{Cap}_\alpha(V \cap B_i) \big)^{-1}  \le    \eta^{-1} \delta^{-\alpha}  \mathrm{Cap}_\alpha(B(1))^{-1}, \] 
we see that  $\bar{D} \le  c_{D^1,\alpha,d,\eta,K} \delta^{d-1-\alpha}$.  On the other hand, with $h_K$ as in \eqref{e:hk}, we have
\begin{align*}
\bar{O}  &= \sum_{(i,j) \in \bar{\mathcal{O}}_K}  E_\alpha[\mu_i,\mu_j]  \le \sum_{(i,j) \in \bar{\mathcal{O}}_K}   E_\alpha \big[\mu_i \circ \pi_{D^1}^{-1} ,\mu_j \circ \pi_{D^1}^{-1} \big]  \\
& \le \sum_{(i,j) \in \bar{\mathcal{O}}_K}  h_K E_\alpha \big[\mu'|_{\widehat{B}_i} \circ \pi_{D^1}^{-1} ,\mu'|_{\widehat{B}_i}  \circ \pi_{D^1}^{-1} \big]  \\
& \le  h_K \sum_{(i,j) \in \bar{\mathcal{O}}_K} E_\alpha \big[\mu'|_{\widehat{B}_i} \circ \pi_{D^1}^{-1} ,\mu'|_{\widehat{B}_i}  \circ \pi_{D^1}^{-1} \big]   = h_K E_\alpha[ \nu] ,
\end{align*}
where the first inequality is since $\pi_{D^1}$ is a contraction, and the second is by the same reasoning as in the previous regime. Combining we have 
\[ E_\alpha[\mu] = \bar{D} + \bar{O} \le c_{D^1, \alpha,d,\eta,K}  \delta^{d-1-\alpha} + h_K E_\alpha[\nu], \] 
which completes the proof of \eqref{e:energy2} by taking $K$ sufficiently large.
\end{proof}

\begin{remark}
 The proof in the regime $d=2$ and $\alpha \in (0,1)$ would extend  to arbitrary $d \ge 2$ and $\alpha \in (0,d-1)$ if we had a uniform anti-concentration estimate, of order $\ll \delta^\alpha$, for the mass of the equilibrium measure of $S= \bigcup_{i =1}^{\mathcal{N}} B_i$ on each $B_i$. The general anti-concentration bound \eqref{e:roughdeloc} falls just short, which is why we need the Beurling-type estimate and to restrict to the regime $d=2$ and $\alpha \in (0,1)$. 
\end{remark}

\subsection{Solidification for projected porous interfaces}

Next we introduce a `projected' notion of solidification that we shall use to handle the regime $d=2$ and $\alpha = 1$.

 Assume that $D^1 \in \mathcal{R}$ is a regular planar domain (see Definition \ref{d:regpla}) and introduce an extra parameter $\rho \in (0,1)$. Recall that $\widehat{\pi}_{D^1}$ is the `projection' defined in Definition \ref{d:ncproj}, and let $H = \mathrm{conv}(D^1)$ and $L = \mathrm{Len}(H)$. A \textit{projected porous interface} (with parameters $\delta > 0$, $\eta,\rho \in (0,1)$) is a compact set $V \subset \R^d$ such that there exists a finite collection $\{B_i\}_{i = 1}^{\mathcal{N}}$ of translations of the ball $B(\delta)$ satisfying the following properties:
\begin{enumerate}
\item $\mathrm{Len}( \widehat{\pi}_{D^1}( \bigcup_{i =1}^{\mathcal{N}} B_i ) \cap \partial H) \ge (1-\rho) \mathrm{Len}(\partial H)$;
\item For every $i \in \{1,...,\mathcal{N}\}$, $\mathrm{Cap}_\alpha( V \cap B_i) \ge \eta \mathrm{Cap}_\alpha(B(\delta))$.
\end{enumerate}
In words, one can approximate $V$ by the set $\bigcup_{i = 1 }^{\mathcal{N}} B_i$ whose `projection' onto $H$ covers a $(1-\rho)$ fraction of the boundary $\partial H$, and whose local capacity is comparable to that of $V$. Let $\widehat{\mathcal{S}}^\eta_{\delta,\rho}$ denote the collection of projected porous interfaces with parameters $(\delta,\eta,\rho)$.

\begin{proposition}
\label{p:solid2}
Let $\eta > 0$, and let $\rho : (0,\infty) \rightarrow (0,1)$ with $\rho(\delta) \to 0$ as $\delta \to 0$. Then
\[  \liminf_{\delta \to 0} |\!\log \delta| \inf_{V \in \widehat{\mathcal{S}}^\eta_{\delta,\rho(\delta)} }  \mathrm{Cap}_1(V) \ge \mathcal{I}_1(D^1,D^2) = \frac{L}{2}  .\]
\end{proposition}

\begin{proof}
The proof follows closely that of Proposition \ref{p:solid1} in the regime $\alpha \in (d-2,d-1)$ and $D^1$ convex. Fix $\eps > 0$. Then it suffices to prove that (c.f.\ \eqref{e:energy} and \eqref{e:energy2}), for sufficiently small $\delta > 0$, $\rho_0 \in (0,1)$, a constant $c_\eps > 0$, and all $V \in \widehat{\mathcal{S}}^\eta_{\delta,\rho_0}$,
 \begin{equation}
    \label{e:energy3}
  \inf_{\mu \in \mathcal{P}(V) } E_1[\mu]   \le \frac{2}{L} |\!\log \delta|  ( 1 + \eps)  + c_\eps . 
  \end{equation}
Let us define a suitable $\mu \in \mathcal{P}(V)$. Let  $(\gamma_i)_{i=1}^J$, $(\gamma_i^j)_{1 \le i \le J, 0 \le j \le J_i}$, $(R_i)_{1 \le i \le J, 0 \le j \le J_i}$, and $(I_i)_{1 \le i \le J, 0 \le j \le J_i}$ be defined as in Definition \ref{d:ncproj}. Let $1 \leq i \leq J$. For $s > 0$ sufficiently small, let $\gamma^{-s}_i = \gamma^0_i \cap ( \partial \gamma^0_i)^{+s}$ stand for the union of open line-segments formed by removing length $s$ from the ends of the line-segments comprising $\gamma^0_i$, and let $(I^0_i)^{-s} = \widehat{\pi}_{D^1}^{-1}(\gamma_i^{-s})$. For ease of indexing, for $j \ge 1$ we also set $(I_i^j)^{-s} = I_i^j$. Recalling that $D^1 \in \mathcal{R}$ is regular, there exists a $c_{D^1} > 0$ such that, for $s$ sufficiently small (depending only on $D^1$), $d( (I_i^j)^{-s}, (I_\ell^k)^{-s}  )  > c_{D^1}$ for all $(i,j) \neq (\ell,k)$.

Fix $1 \leq i \leq J$, $0 \leq j \leq J_i$. Let $\{B_k\}_{k = 1}^{\mathcal{N}}$ be the collection of translations of $B(\delta)$ in the definition of $V$, and let $\nu_i^j$ be the Lebesgue measure on $\widehat{\pi}_{D^1}(\bigcup_{k=1}^{\mathcal{N}} B_k) \cap (\gamma_i^j)^{-s}$. Let $\bar{\mu}_i^j$ be a measure on $\bigcup_{k=1}^{\mathcal{N}} B_k \cap (I_i^j)^{-s}$ such that $\nu_i^j$ is the push-forward of $\bar{\mu}_i^j$ under $\widehat{\pi}_{D^1}$ (the existence of such a $\bar{\mu}_i$ is guaranteed since $\widehat{\pi}_{D^1}|_{(I_i^j)^{-s}}$ is a convex projection that maps $\bigcup_{k =1}^{\mathcal{N}} B_k \cap (I_i^j)^{-s}$ onto $(\gamma_i^j)^{-s}$). Let $(\widehat{B}_k)_{k = 1}^{\mathcal{N}}$ be the disjoint Borel sets defined as in the proof of Proposition \ref{p:solid1} (regime $d=2$ and $\alpha \in (0,1)$). Then define the measures $\mu^j_{i,k}$ on $B_k \cap ((I_i^j)^{-s} )^{+2\delta}$ via
\[ \mathrm{d} \mu^j_{i,k} =  \bar{\mu}_i^j(\widehat{B}_k)  \mathrm{d}\mu_{V \cap B_k, 1} , \] 
and finally define $\mu^j_i = \sum_{k = 1}^{\mathcal{N}} \mu^j_{i,k}$ and $\mu = (\sum_{i = 1}^J \sum_{j = 0}^{J_i} |\mu^j_i|)^{-1}  \sum_{i = 1}^J \sum_{j = 0}^{J_i} \mu^j_i \in \mathcal{P}(V)$. Note that $\mu$ depends on $s > 0$ (as well as $V$), but we have suppressed this notation.

Observe that, since  $V \in \widehat{\mathcal{S}}^\eta_{\delta,\rho}$,
\[ \sum_{i = 1}^J \sum_{j = 0}^{J_i} |\mu^j_i| = \sum_{i = 1}^J \sum_{j = 0}^{J_i} |\nu^j_i| = \text{Len} \Big( \widehat{\pi}_{D^1}\Big(\bigcup_{k =1}^{\mathcal{N}} B_k \Big) \cap \Big(\bigcup_{i = 1}^J  \bigcup_{j=0}^{J_i} (\gamma_i^j)^{-s} \Big) \Big) \ge  L (1-\rho) - 2 \mathcal{J} s,  \] 
where $\mathcal{J} = \sum_{i =0}^{J} J_i$. Moreover
\begin{align*}
\sum_{(i,j) \neq (\ell,k)  } E_1[\mu^j_i, \mu^k_\ell] & \le \Big( \sum_{i = 1}^J \sum_{j = 0}^{J_i} |\mu_i^j| \Big)^2 \Big(  \min_{(i,j)  \neq (\ell,k)} d( (I_i^j)^{-s} , (I_\ell^k)^{-s})  -2\delta \Big) ^{-1} \\
& < c_{D^1}' \Big( \sum_{i = 1}^J \sum_{j = 0}^{J_i} |\mu_i^j| \Big)^2 ,
\end{align*} 
where the final inequality holds as long as $\delta,s > 0$ are sufficiently small (depending on $D^1$). Hence, defining $L_i^j = \mathrm{Len}(\gamma_i^j)$, it suffices to show that, for every $1 \leq i \leq J, 0 \leq j \leq J_i$,
 \begin{equation}
    \label{e:energy4}
    E_1[\mu_i^j] \le 2 |\!\log \delta| L_i^j (1+\eps) + c'_\eps, 
    \end{equation}
since \eqref{e:energy3} follows by summing over $i$ and $j$.

Fix again $1 \leq i \leq J, 0 \leq j \leq J_i$. The proof of \eqref{e:energy4} is very similar to the proof of \eqref{e:energy2}. Let $K \ge 1$, define a `near-diagonal' index set $\bar{\mathcal{D}}_K^{i,j}$ and an `off-diagonal' index set $\bar{\mathcal{O}}^{i,j}_K$ as in the proof of \eqref{e:energy2}, except with $\widehat{\pi}_{D^1}|_{I_i^j}$ replacing $\pi_{D^1}$. Then $E_\alpha[\mu_i^j] = \bar{D}_i^j + \bar{O}_i^j$ where, similarly to in the proof of \eqref{e:energy2},
\begin{align*} 
\bar{D}_i^j \le  c K L_i^j \sup_{k \in \{1,...,\mathcal{N}\}} \bar{\mu}_i^j(B_k) \sup_{k \in \{1,...,\mathcal{N}\}}  \big( \mathrm{Cap}_1(V \cap B_k) \big)^{-1}  ,
\end{align*}
and
\begin{align*}  
\bar{O}_i^j &=   \sum_{(k,\ell) \in \bar{\mathcal{O}}_K^{i,j}}  E_1[ \mu^j_{i,k}, \mu^j_{i,\ell} ]  \le \sum_{(k,\ell) \in \bar{\mathcal{O}}_K^{i,j}}   E_1 \big[ \mu^j_{i,k} \circ (\widehat{\pi}_{D^1}|_{I^j_i})^{-1}, \mu^j_{i,\ell} \circ (\widehat{\pi}_{D^1}|_{I^j_i})^{-1} \big] \\
& \le h_K \sum_{(k,\ell) \in \bar{\mathcal{O}}_K^{i,j}}  E_1 \big[ \bar{\mu}^j_i|_{\widehat{B}_k}  \circ (\widehat{\pi}_{D^1}|_{I^j_i})^{-1}, \bar{\mu}^j_i|_{\widehat{B}_\ell}  \circ (\widehat{\pi}_{D^1}|_{I^j_i})^{-1} \big]  \\ 
& \le h_K  \iint  \id_{\{|x-y| \ge K \delta\}} |x-y|^{-1} \nu^j_i(\mathrm{d} x) \nu^j_i(\mathrm{d}y)  , 
\end{align*}
where $h_K$ is defined above \eqref{eq:Off-Diagonal-part-def}. 

To finish, we observe that  $\bar{\mu}^j_i(B_k) \le 2\delta$, $\big( \mathrm{Cap}_1(V \cap B_k) \big)^{-1} \le  c \eta^{-1} \delta^{-1}  $, and 
\begin{align*}
 \iint  \id_{\{|x-y| \ge K \delta\}}|x-y|^{-1} \nu^j_i(\mathrm{d} x) \nu^j_i(\mathrm{d}y) & \le  \int_{[0,L^j_i]} \int_{[0,L^j_i]} \id_{\{|x-y| \ge K \delta\}} |x-y|^{-1} \, \mathrm{d}x \mathrm{d}y  \\
 &\le   2 L^j_i |\!\log (K\delta) | .
\end{align*}
Combining we see that  
\[ E_1[\mu^j_i] \le c_{D^1, \eta,K}   + h_K 2 L^j_i |\!\log (K\delta)|, \] 
which completes the proof of \eqref{e:energy4} by taking $K$ sufficiently large.
\end{proof}

\medskip
\section{Gaussian field preliminaries}
\label{s:gauss}
In this section we collect preliminaries on Gaussian fields, their associated potential theory, and a certain `local-global decomposition' introduced in \cite{ms24}. 

\subsection{Associated potential theory}
We introduce the potential theory associated with Gaussian fields which closely mirrors the theory in Section \ref{s:riesz}. In this subsection $f$ is a continuous centred Gaussian field on $\mathbf{T} \in \{\Z^d,\R^d\}$, not necessarily stationary, with arbitrary continuous covariance kernel $K(x, y)$. 

\smallskip
The \textit{energy} of a signed measure $\nu$ on $\mathbf{T}$ is defined as
\[ E_K(\nu)  =  \iint_{\mathbf{T} \times \mathbf{T}} K(x,y)  \nu(\mathrm{d} x) \nu(\mathrm{d}y)  , \]
where we naturally interpret the integral as a sum if $\mathbf{T}= \Z^d$. The energy is positive definite and convex, but not strictly convex in general (see \cite[Proposition 2.1]{ms24} for a simple sufficient condition for stationary fields). If  $E_K[\nu] \in (0,\infty)$, the \textit{potential} of $\nu$ is the continuous function
\[ h_{\nu}(x) = (E_K(\nu))^{-1} (K \star \nu)(x) = (E_K(\nu))^{-1} \int_{\mathbf{T}} K(x,y) \nu(\mathrm{d} y). \]

\smallskip
The \textit{cross-energy} of signed measures $\nu, \eta$ on $\mathbf{T}$ is defined as
\[ E_K[\nu,\eta] =\iint_{\mathbf{T}  \times \mathbf{T}}  K(x,y) \nu(\mathrm{d}x ) \eta(\mathrm{d}y) .\]
The set of (normalised) potentials
\[  H = \{ E_K(\nu) h_\nu : E_K[\nu] \in [0,\infty) \}, \]
equipped with the inner product
\[ \big\langle E_K(\nu) h_\nu , E_K(\eta) h_\eta  \big\rangle_H =  E_K[\nu,\eta],\]
defines a Hilbert space, known as the \textit{reproducing kernel Hilbert (or Cameron-Martin) space}.

\smallskip
Let $D \subset \mathbf{T}$ be a compact subset. The \textit{(K-)capacity} of $D$ is defined as
\begin{equation}
\label{e:cap2}
 \mathrm{Cap}_K(D)  = \Big( \min_{ \mu \in \mathcal{P}(D) } E(\mu) \Big)^{-1} .
 \end{equation}
In the case $\mathbf{T} = \mathbb{Z}^d$ we sometimes abuse notation by writing $\mathrm{Cap}_K(D)$ for $D \subset \R^d$, by which we mean $\mathrm{Cap}_K( D \cap \Z^d)$. If $K \ge 0$, the capacity satisfies the sub-additivity $\mathrm{Cap}_K(D^1 \cup D^2) \le\mathrm{Cap}_K(D^1)  + \mathrm{Cap}_K(D^2)$.

 \smallskip
 Suppose $D$ is such that $\mathrm{Cap}_K(D) \in (0,\infty)$. Then the \textit{equilibrium measures} $\mathcal{E}_D \subset \mathcal{P}(D)$ are the set of probability measures $\mu$ supported on $D$ such that $E_K[\mu] = (\mathrm{Cap}_K(D))^{-1}$. The equilibrium measure $\mu_{D,K}$ is unique whenever $E[\, \cdot\, ]$ is \textit{strictly} convex. The \textit{equilibrium potential} is the function
\[ h_{D,K}(x) = ( \mathrm{Cap}_K(D) )^{-1} (K \star \mu)(x) = ( \mathrm{Cap}_K(D) )^{-1}  \int_{\mathbf{T}} K(x,y) \, \mu(\mathrm{d} y),  \]
where $\mu \in \mathcal{E}_D$ is any of the equilibrium measures.

\smallskip
The capacity has a dual formulation \cite[Proposition A.1]{ffm26}:

\begin{proposition}[Convex duality]
\label{p:duality}
For every compact $D \subset \mathbf{T}$,
\begin{equation}
\label{e:dual}
 \mathrm{Cap}_K(D) = \inf \{ E_K[\nu]  :  h_\nu|_D \ge 1  \}    .
\end{equation}
Moreover, if $\mathrm{Cap}_K(D) \in (0, \infty)$ then the equilibrium measures are minimisers in \eqref{e:dual}.
\end{proposition}

The capacity satisfies a monotonicity property with respect to kernels: if $K' \gg K$ in the positive definite ordering,
\begin{equation}
    \label{e:pdo}
 \mathrm{Cap}_{K'}(D) \le  \mathrm{Cap}_K(D) .
 \end{equation}

As useful application of the capacity is the following `entropic bound':

\begin{proposition}[Entropic bound, see {\cite[Proposition 2.17]{ms24}}]
\label{p:eb}
For every $u \ge 0$, compact set $D \subset \mathbf{T}$, and event $A$ that is decreasing and measurable with respect to $f|_D$,
\[  \P[ f  \in A ] \ge     \P[f- u  \in A] \exp \Big( -  \frac{u^2 \mathrm{Cap}_K(D) }{2  \P[f - u  \in A]}  - 1 \Big)   .\]
\end{proposition}

\subsection{Scaling of the capacity}
In our applications we need to control the scaling of the capacity of certain \textit{thickened domains} in terms of the Riesz capacity. We suppose that $f$ is stationary with covariance kernel satisfying $K(x) \sim |x|^{-\alpha}$, as $|x| \to \infty$, for $\alpha \in (0,d)$.

\smallskip
Although we do \textit{not} assume $K > 0$, the following decomposition $K = K_1 + K_2$, together with  \eqref{e:pdo}, allows to reduce to this case when bounding the capacity from above.

\begin{lemma}
\label{l:decomp}
There exist covariance kernels $\widetilde{K}_1$ and $\widetilde{K}_2$ such that $K = \widetilde{K}_1 + \widetilde{K}_2$, $\widetilde{K}_1 > 0$, and $\widetilde{K}_1(x) \sim |x|^{-\alpha}$ as $|x| \to \infty$. 
\end{lemma}
\begin{proof}
For smooth isotropic fields this is stated in \cite[Proposition C.6]{ms24}, but smoothness and isotropy are not needed in the proof.
\end{proof}

Our first bound concerns a small but fixed thickening:
\begin{lemma}
\label{l:thick1}
Let $\alpha \in (0,d)$, and let $D \subset \R^d$ be compact. Then for every $\eps > 0$ there exists $\delta > 0$ such that
\[ \limsup_{R \to \infty} R^{-\alpha} \mathrm{Cap}_K( D^{+\delta R}_R ) < \mathrm{Cap}_\alpha( D) + \eps.   \]
\end{lemma}
\begin{proof}
As discussed above, by Lemma \ref{l:decomp} we can assume that $K > 0$. Suppose for the sake of contradiction that there exists $\eps > 0$ such that for every $\delta > 0$ there exists a sequence $(R_n)_{n \geq 1}$ with $R_n \to \infty$ (as $n \to \infty$), satisfying
\[  R_n^{-\alpha} \mathrm{Cap}_K( D^{+\delta R_n}_{R_n} ) \ge \mathrm{Cap}_\alpha( D) + \eps   .\]
Define rescaled equilibrium measures
\[ \mu_n(\cdot) := \mu_{D^{+\delta R_n}_{R_n}, K}(R_n \cdot)  \in \mathcal{P}(D^{+\delta}) . \]
Passing to a subsequence, we may assume that $\mu_n \Rightarrow \mu$ for some $\mu \in \mathcal{P}(\mathcal{D^{+\delta}})$. Since $K(x) \sim |x|^{-\alpha}$ and $K  >  0$, we have, for each $x \in \R^d$
\[  \lim_{R \to \infty, x_R \to x} R^{\alpha} K(R x_R ) \to |x|^{-\alpha} . \]
Applying Fatou's lemma for weakly converging measures \cite{fkz14}
\begin{align*} 
\liminf_{n \to \infty} R_n^{\alpha} E_K[\mu_n] &= \liminf_{n \to \infty}   \iint R_n^{\alpha} K(R_n x, R_n y) \mu_n(\mathrm{d} x) \mu_n(\mathrm{d}y) \\
& \ge  \iint  |x-y|^{-\alpha} \mu(\mathrm{d}x) \mu(\mathrm{d}y) = E_\alpha[\mu],
\end{align*}
and so
\[  \limsup_{n \to \infty} R_n^{-\alpha}\mathrm{Cap}_K( D^{+\delta R_n}_{R_n} )  \le ( E_\alpha[\mu])^{-1} \le \mathrm{Cap}_\alpha( D^{+\delta})  , \]
where we used Proposition \ref{l:capbounds} in the final inequality. Taking $\delta > 0$ sufficiently small, by Lemma \ref{l:contright} we can ensure that $\mathrm{Cap}_\alpha( D^{+\delta}) < \mathrm{Cap}_\alpha( D) + \eps $, which obtains the desired contradiction.
\end{proof}

The second concerns the uniformisation of the capacity in the regime $\alpha = d-1$ in the case of negligible thickening of the boundary $\partial D$ of domains $D \subset \R^d$:

\begin{lemma}
\label{l:capthick}
Let $D \subset \R^d$ be either (i) a smooth compact domain, or (ii) a piecewise linear planar domain. Suppose $K > 0$, let $\alpha = d-1$, and let $\delta = \delta_R  \to 0$ be such that $\delta R \to \infty$. Then 
\[ \lim_{R \to \infty} R^{-(d-1)}  |\!\log \delta| \mathrm{Cap}_K( (\partial D)^{+\delta R}_R) = \gamma_{d-2}^{-1} \mathcal{H}_{d-1}(\partial D)  . \]
\end{lemma}

In the proof of Lemma \ref{l:capthick} we shall use an analogous statement for hypercubes:

\begin{lemma}
\label{l:capthick2}
Suppose $K > 0$, let $\alpha = d-1$ and let $\delta = \delta_R  \to 0$ be such that $\delta R \to \infty$. Then 
\[ \lim_{R \to \infty} R^{-(d-1) }  |\!\log \delta|    \mathrm{Cap}_K \big( [0,R]^{d-1} \times [0,\delta R]  \big) = \gamma_{d-2}^{-1}    . \]
Moreover the result holds if $[0,R]^{d-1} \times [0,\delta R]$ is replaced by its rotation about the origin, uniformly in the rotation angle.
\end{lemma}

The proofs of Lemmas \ref{l:capthick} and \ref{l:capthick2} are deferred to Appendix \ref{a:hom}. These proofs remain valid for $K$ replaced by the Riesz kernel $k_{d-1}$, but we shall not need this.

\subsection{Local-global decomposition}
\label{s:lgd}

Following \cite{ms24}, we introduce a \textit{local-global decomposition} of the field, and give some first applications. Again throughout this subsection we suppose that $f$ is stationary with covariance kernel satisfying $K(x) \sim |x|^{-\alpha}$, $\alpha \in (0,d)$.

\begin{definition}[Local-global decomposition]
\label{d:lgd}
We say that $f$ has a \textit{local-global decomposition} if there exists pairs of stationary Gaussian fields $(f_L,g_L)_{L \ge 1}$ such that, for every $L \ge 1$:
\begin{itemize}
    \item $f \stackrel{d}{=} f_L + g_L$.
    \item The field $f_L$ is $L$-range dependent, i.e.,
    \[ \E[f_L(0) f_L(x) ] = 0  \qquad \text{ for all } |x| \ge L .\]
    \item The field $g_L$ satisfies
    \[ \E[g_L(0)^2] = O( L^{-\alpha}  ) \qquad \text{and} \qquad \lim_{M \to \infty} \limsup_{L \to \infty} \sup_{|x| \ge ML} \Big| \frac{ \E[g_L(0) g_L(x) ] }{|x|^{-\alpha}} - 1 \Big| = 0.\]
\end{itemize}
 In the continuous case we additionally assume that $g_L$ is $C^1$-smooth 
 and 
\begin{equation}
\label{e:extrareg}
\max_{|k|=1} \textrm{Var}[\partial_k g_L(0)]  = o(1) . 
\end{equation}
\end{definition}

All the examples in Section \ref{s:ex} enjoy such a decomposition:

\begin{proposition}
\label{p:locglo}
Assume that either:
\begin{itemize}
    \item $f$ satisfies Assumption \ref{a:sr} and, in the continuous case, Assumption \ref{a:reg}.
    \item $f$ is a Cauchy field with $\alpha \in (0,d)$. \end{itemize}
Then $f$ has a local-global decomposition.
\end{proposition}
\begin{proof}
For Cauchy fields this statement is \cite[Proposition 3.7]{ms24}. For \textit{smooth isotropic} fields satisfying Assumptions \ref{a:sr} and \ref{a:reg} it is proven in \cite[Proposition 3.7]{ms24}, but the proof remains valid without these additional assumptions. 
\end{proof}

\begin{remark}
\label{r:locglo}
    In the proof of Theorems \ref{t:gen1} and \ref{t:gen2} we use Assumptions \ref{a:sr} and \ref{a:reg} only to guarantee the existence of a local-global decomposition. Hence the conclusions of Theorems \ref{t:gen1} and \ref{t:gen2} extend to Cauchy fields. The assumption \eqref{e:extrareg} is needed only to ensure that exceedences of $g_L$ are not influenced by microscopic fluctuations, see Lemma \ref{l:exceed}.
\end{remark}

We next record some first consequence of the local-global decomposition. These are essentially contained in \cite{szn15,ms24}; note that while \cite{ms24} dealt with smooth isotropic fields, the proof of the relevant statements did not use these additional properties.

\smallskip
First, standard Gaussian estimates allow to control the probability that the global field has exceedences of order $\approx 1$:

\begin{lemma}
\label{l:exceed}
Suppose that $f$ has a local-global decomposition. Then, for all $\psi \in \min\{\alpha/2,1\}$, there is a $c > 0$ such that, for any $L \ge 1$ and $u \ge L^{-\psi}$,
\begin{equation}
\label{e:exceed1}
- \log \P \Big[ \sup_{x \in B(L)} g_L(x) \ge u  \Big] \ge c u^2 L^\alpha .
\end{equation}
\end{lemma}
\begin{proof}
This is a simple consequence of the definition of $g_L$ and the Borell-TIS inequality (see \cite[Proposition 3.8]{ms24} for the case of smooth isotropic fields, and the proof remains true without these extra assumptions).
\end{proof}

Note that the right-hand side of \eqref{e:exceed1} can be expressed as $c u^2 \mathrm{Cap}_\alpha(B(L))$. The next results extends this estimate to exceedences in many well-separated balls simultaneously. For a ball $B = B_x(r)$, let $\Gamma_s(B)$ denote the ball that is concentric to $B$ with radius $s$.

\begin{proposition}
\label{p:exceed2}
There exists a constant $c = c_{\P} > 0$ and a function $\gamma_{L,M}$ satisfying
\[ \lim_{M \to \infty} \limsup_{L \to \infty} \gamma_{L,M} = 0,  \]
such that the following holds. For every $u > 0$, every $L,M \ge 1$, every finite collection $D = (D_i)_{1 \le i \le n}$ of disjoint translations of the ball $B(L)$ such that their pairwise distance is larger than $ML$, and every $s \le cL$,
\[ - \log \P[A] \ge \frac{u^2 \mathrm{Cap}_\alpha \Big(\bigcup_{i =1}^n \Gamma_s (D_i) \Big)(1 - \gamma_{L,M})}{2}  , \]
where $A$ is the event that $\{g_L(x) \ge u\}$ has non-empty intersection with each $D_i$, $1\leq i \leq n$.
\end{proposition}
\begin{proof}
The proof is a minor modification of the proof of \cite[Theorem 3.9]{ms24} (itself based on \cite[Theorem 3.2]{szn15}). Let $\lambda_i = \mu( \Gamma_s(D_i) )$, where $\mu = \mu_{\bigcup_{i=1}^n \Gamma_s(D_i),\alpha}$ is the $\alpha$-Riesz equilibrium measure of $\bigcup_{i=1}^n \Gamma_s(D_i)$. As in the proof of \cite[Theorem 3.9]{ms24}, since $\sum_{i=1}^n \lambda_i = 1$,
\[ A \subseteq \Big\{ \sup_{x_i \in D_i}  \sum_{i=1}^n \lambda_i g_L(x_i) \ge u \Big\} , \]
and by the Borell-TIS inequality it suffices to prove that
\[    \sup_{x_i \in D_i} \textrm{Var} \Big[ \sum_{i=1}^n \lambda_i g_L(x_i)  \Big]  \le \Big( \mathrm{Cap}_\alpha \Big(\bigcup_{i=1}^n \Gamma_s (D_i) \Big)  \Big)^{-1}(1 + \gamma_{L,M})  ,\]
or equivalently that 
\begin{align*}
& \sup_{x_i \in D_i}  \sum_{i,j = 1}^n  \lambda_i \lambda_j  \E[g_L(0) g_L(x_i-x_j) ] \\
& \qquad \le (1 + \gamma_{L,M}) \sum_{i,j = 1}^n \int_{\Gamma_s(D_i)} \int_{\Gamma_s(D_j)} |x-y|^{-\alpha} \mu(\mathrm{d} x) \mu(\mathrm{d}y) . 
\end{align*} 
For the diagonal terms $i=j$ we have
\[ \sup_{x_i \in D_i} \lambda_i^2 \E[g_L(0)^2] \le c_0 L^{-\alpha} \lambda_i^2, \]
for some $c_0 > 0$. On the other hand, by Lemma \ref{l:capbounds} applied to the probability measure $\mu(\cdot)|_{\Gamma_s(D_i)} / \lambda_i$
\begin{align*} 
\lambda_i^2  &  \le \mathrm{Cap}_\alpha( \Gamma_s(D_i))  \int_{\Gamma_s(D_i)}  \int_{\Gamma_s(D_i)} |x-y|^{-\alpha} \mu(\mathrm{d}x) \mu(\mathrm{d}y)  \\ & = s^\alpha  \mathrm{Cap}_\alpha( B(1) )  \int_{\Gamma_s(D_i)}  \int_{\Gamma_s(D_i)} |x-y|^{-\alpha} \mu(\mathrm{d}x) \mu(\mathrm{d}y)   .  
\end{align*}
Letting $c > 0$ be a constant small enough so that $c_0 c^\alpha  \mathrm{Cap}_\alpha( B(1) )< 1$, and recalling that $s \le  cL$, this gives
\[ \sup_{x_i \in D_i, x_j \in D_j} \lambda_i^2 \E[g_L(0)^2] \le \int_{\Gamma_s(D_i)} \int_{\Gamma_s(D_i)}  |x-y|^{-\alpha} \mu(\mathrm{d}x) \mu(\mathrm{d}y)  . \]
For the off-diagonal terms $i \neq j$ we have
\[ \sup_{x_i \in D_i}  \sum_{i,j} \lambda_i \lambda_j \E[g_L(0) g_L(x_i-x_j) ] \le \int_{\Gamma_s(D_i)} \int_{\Gamma_s(D_j)} |x-y|^{-\alpha} \mu(\mathrm{d}x) \mu(\mathrm{d}y) (1 + \gamma_{L,M}  ),  \]
where
\[ \gamma_{L,M} = \sup_{|x| \ge ML} \Big| \frac{ \E[g_L(0) g_L(x) ] }{|x|^{-\alpha}} - 1 \Big| . \]
Combining these gives the result.
\end{proof}

Finally we observe that, whenever $\ell > \ell^\ast_c$ is strongly supercritical, the local field also satisfies the local uniqueness property. Recall the event $\mathrm{LocUni}_{\ell,\ell'}(R)$, and let $f_R \in \mathrm{LocUni}_{\ell,\ell'}(R)$ denote this event applied to the local field $f_R$.  

\begin{lemma}
\label{l:locuni}
Let $\ell > \widehat{\ell}_c$. Then for every $\ell' > \ell$,
\[  \begin{cases} \lim_{R \to \infty}  -\log  \P[f_R \in \mathrm{LocUni}^c_{\ell, \ell'}(R) ] / \log R = \infty   & \alpha \in (0, d-1) ,\\    \liminf_{R \to \infty} \log ( - \log  \P[f_R \in \mathrm{LocUni}^c_{\ell,\ell'}(R) ] ) / \log R > 1/2   & d=2, \alpha = 1 .
\end{cases} 
\]

\end{lemma}
\begin{proof}
The proof is the same as in  \cite[Proposition 5.2]{szn15}, using Lemma \ref{l:exceed} in place of \cite[Corollary 4.5]{szn15} therein. 
\end{proof}

\medskip
\section{Proof of the main results}
\label{s:cg}
In this section we complete the proof of our main results, Theorems \ref{t:gen1}--\ref{t:order}, which imply Theorem \ref{t:simple} as a special case. We follow the outline in Section \ref{s:outlineproof}. In a first subsection we describe two coarse graining procedures for extracting a porous interface from the disconnection event, based on \cite{ns20} and \cite{szn15} respectively. These are deterministic, and do not use specific properties of the field.  We complete proofs of the upper bounds by combining with results in Sections \ref{s:solid} and \ref{s:gauss}. The proofs of the lower bounds are simpler, and use only results in Section~\ref{s:gauss}.  

Throughout we fix $D^1 \subset D^2$ smooth compact domains, with  $D^1 \subset \mathrm{int}(D^2)$ and $D^2$ simply connected. We introduce a large constant $C > 1$ that depends only on $D^1$ and $D^2$ (and implicitly the dimension $d$) and is fixed (often implicitly) sufficiently large.

\subsection{Extracting porous interfaces}
We present two schemes that will be used, respectively, in the regimes (i) $d \geq 2$, $\alpha \in (0,d-1)$ and (ii) $d=2$, $\alpha = 1$. 

We begin by introducing common notation. Fix $\ell,\ell' \in \R$ with $\ell' > \ell$ and $C \le L  \le R$ such that $L \in \N$. Let $C > 0$ be sufficiently large so that $D^2 \subset \mathrm{int}(\Lambda_{C})$. Denote by $\mathcal{B}_L$ the collection of $L$-boxes, $x + \Lambda_L$, $x \in L \Z^d$, that intersect $\Lambda_{CR}$. Recall the decomposition $f = f_L + g_L$, see Definition~\ref{d:lgd}, and the event $\mathrm{LocUni}_{\ell,\ell'}(L)$, see above~\eqref{eq:Strongly-supercritical-def}. A box $x + \Lambda_L \in \mathcal{B}_L$ is called \textit{locally good} and \textit{globally good} if, respectively,
\[ \big\{f_L \in x + \mathrm{LocUni}_{\ell,\ell'}(L)\}  \quad \text{and} \quad \big\{\sup_{y \in x + \Lambda_L} g_L(y) \le \ell' - \ell \big\} \]
(with $x + \mathrm{LocUni}_{\ell,\ell'}(L)$ denoting the event $\mathrm{LocUni}_{\ell,\ell'}(L)$ for the field $f(\cdot - x)$), and \textit{good} if it is both locally and globally good. A box $B \in \mathcal{B}_L$ that is not (locally or globally) good is called (\textit{locally} or \textit{globally}) \textit{bad}. For a subset $A= (B_i)_{i \in \mathcal{I}_A} \subset \mathcal{B}_L$, we define the events 
\[ F_A = \bigcap_{i \in \mathcal{I}_A} \{B_i \text{ is locally bad} \} \quad \text{and} \quad  G_A = \bigcap_{i \in \mathcal{I}_A} \{B_i \text{ is globally bad} \} .  \]
By the definition of good $L$-boxes, as well as of $\textrm{LocUni}_{\ell,\ell'}(L)$, a path $(B_i)_{1 \le i \le N} \subset \mathcal{B}_L$ of good $L$-boxes induces a connection in $\{f \le \ell\}$ between its endpoints $B_1$ and $B_N$.

For $B_i \in \mathcal{B}_L$ and $s \in (0,1]$, let $B^s_i$ denote the ball of radius $sL$ concentric with $B_i$.

\subsubsection{First scheme}
Let $\widehat{L}$ be an intermediate scale $C L  \le \widehat{L} \le R/C$. Denote by $\widehat{\mathcal{B}}_L$ the collection of $\widehat{L}$-boxes, $x + \Lambda_{\widehat{L}}$, $x \in (\widehat{L}/C) \Z^d$, that are contained in $\Lambda_{CR}$. Note that every $\widehat{B} \in \widehat{\mathcal{B}}_L$ is `tiled' by $L$-boxes in $\mathcal{B}_L$ up to overlapping boundaries. 

\smallskip
Fix $M \ge 1$. We define collections $\mathcal{A}^\text{card}$, $\mathcal{A}^{\text{col}}$ and $\mathcal{A}^{\text{por}}_M$ of subsets of $\mathcal{B}_L$:
\begin{enumerate}
\item Let $\mathcal{A}^{\text{card}}$ be the collection of subsets of $\mathcal{B}_L$ with cardinality between $C^{-1} (\widehat{L}/L)^{d-1}$ and $C (\widehat{L}/L)^{d-1}$.

\item Let $\mathcal{A}^{\text{col}}$ be the collection of boxes defined by, first, selecting a subset $\mathcal{B} \subseteq \widehat{\mathcal{B}}_L$, then, for every $\widehat{B} \in \mathcal{B}$, selecting an axis direction $\mathrm{e}_i$, $i \in \{1,\ldots,d\}$, and finally, among the $L$-boxes in $\mathcal{B}_L$ that tile $\widehat{B}$, choosing at most one from each column in direction $\mathrm{e}_i$ (here, a column in direction $\mathrm{e}_i$ refers to the collection of $L$-boxes intersecting $\widehat{B}$ with the same projection on the hyperplane $\{x \in \Z^d \, : \, x \cdot \mathrm{e}_i = 0 \}$). 

\item Recall the collection $\mathcal{S}_\delta^\eta$ of porous interfaces defined in Section \ref{s:solid} (with respect to $\alpha \in (0,d-1)$). Let $\mathcal{A}^{\text{por}}_M$ be the collection of $(B_i)_{i =1}^{\mathcal{N}} \subset \mathcal{B}_L$ such that (i) the boxes constituting $(B_i)_{i =1}^{\mathcal{N}}$ have mutual distance at least $ML$, and (ii) for every $s \in (0,1]$, $\bigcup_{i =1}^{\mathcal{N}} B^s_i = R V$ for some $V \in \mathcal{S}_{\delta}^\eta$, where $\delta = C \widehat{L}/R$ and $\eta = C^{-1} c_{d,\alpha}  s^\alpha M^{-\alpha}$.
\end{enumerate}

\begin{lemma}
\label{l:cg1}
For $C$ sufficiently large, and every $M \ge 1$,
\[ \mathrm{Dis}_R(D^1,D^2; \ell) \subset     \bigcup_{A  \in \mathcal{A}^{\mathrm{card}}} F_A  \cup \bigcup_{A  \in \mathcal{A}^{\mathrm{col}} \cap \mathcal{A}^{\mathrm{por}}_M  }  G_A   .\]
\end{lemma}

\begin{proof}
Define the subset $\mathcal{U} \subset \mathcal{B}_L$ consisting of $B \in \mathcal{B}_L$ such that there exists a path of good $L$-boxes $(B_i)_{1 \le i \le N} \subset  \mathcal{B}_L$ with $B_1 = B$ and $B_N \subset D^1_R$. An $\widehat{L}$-box $\widehat{B} \in \widehat{\mathcal{B}}_L$ is an \textit{interface-box} if 
\[ V(\widehat{B}) := \frac{ \textrm{Vol} \big( \bigcup_{B \in \mathcal{U} : B \subset \widehat{B} } B \big) }{ \textrm{Vol}(\widehat{B}) } \in (\tfrac{2}{5},\tfrac{3}{5}). \] 
The collection of such $\widehat{L}$-boxes is denoted $\mathcal{I}$, and we write $\mathcal{J} =\mathcal{J}_\mathcal{I} = \bigcup_{\widehat{B} \in \mathcal{I}} \widehat{B}$.

We first claim that
\begin{equation}
    \label{e:interface}
\textrm{Dis}_R(D^1,D^2; \ell) \subseteq \{ \mathcal{J}^{+CR} \in \mathcal{C}(D^1_R,D^2_R)\}. 
\end{equation}
Indeed suppose  $\mathcal{J}^{+CR} \notin \mathcal{C}(D^1_R,D^2_R)$. Then there exists a path of $\widehat{L}$-boxes $(\widehat{B}_i)_{1 \le i \le N} \subset \widehat{\mathcal{B}}_L$ (with path defined with respect to the lattice $(\widehat{L}/C) \Z^d$) such that $\widehat{B}_1 \in D^1_R$, $\widehat{B}_N \subset (D^2_R)^c$, and $\widehat{B}_i \notin \mathcal{I}$, for all $1 \leq i \leq N$. Since 
\[ V(\widehat{B})  - V(\widehat{B}')  \le 1/100    \] 
for neighbouring $\widehat{L}$-boxes $\widehat{B}$ and $\widehat{B}'$, and $V(\widehat{B}_1) = 1$, by continuity we deduce that $V(\widehat{B}_N) \ge \tfrac{3}{5} > 0$, and hence $\mathcal{U}$ intersects $\widehat{B}_N \subset (D^2_R)^c$. Therefore, by the definition of $\mathcal{U}$, there exists a path of good $L$-boxes $(B_i)_{1 \le i \le N'} \subset \mathcal{B}_L$ such that $B_1 \subset D^1_R$ and $B_{N'} \subset (D^2_R)^c$. Hence $\textrm{Dis}_R(D^1,D^2; \ell)$ does not occur, which proves \eqref{e:interface}.

Next we claim that every $\widehat{L}$-box $\widehat{B} \in \mathcal{I}$ has the property that either (i) there are at least $C^{-1} (\widehat{L}/L)^{d-1}$ locally bad $L$-boxes inside $\widehat{L}$, or (ii) there exists an axis direction $\mathrm{e}_i$ such that the number of columns of $\widehat{B}$ in direction $\mathrm{e}_i$ containing a globally bad $L$-box is at least $C^{-1} (\widehat{L}/L)^{d-1}$. Indeed this follows from isoperimetric considerations in~\cite[(A.3)–(A.6), pp.~480–481]{deuschel1996surface}, exactly as in \cite{ns20} (see below~(4.39) of the latter for a similar argument). 

We can now complete the proof. Suppose that $\textrm{Dis}_R(D^1,D^2; \ell)$ occurs, and that the number of locally bad $L$-boxes is smaller than $C^{-1} (\widehat{L}/L)^{d-1}$. Then for every $\widehat{B} \in \mathcal{I}$, there exists an axis direction $\mathrm{e}_i$ such that the number of columns of $\widehat{B}$ in direction $\mathrm{e}_i$ containing a globally bad $L$-box is at least $C^{-1} (\widehat{L}/L)^{d-1}$. For each such column, select one such globally bad box (using an arbitrary order). Define the collection $(B_i)_{i = 1}^{\mathcal{N}}$ of all such globally bad boxes. By a suitable thinning, we can ensure that $(B_i)_{i = 1}^{\mathcal{N}}$ have mutual distance at least $ML$. It remains to argue that, for every $s \in (0,1]$, $\bigcup_{i = 1}^{\mathcal{N}} B^s_i = RV$ for $V \in \mathcal{S}_\delta^\eta$ (recalling that $\delta = C \widehat{L}/R$ and $\eta = C^{-1} c_{d,\alpha}  s^\alpha M^{-\alpha}$). To justify this, consider an $\widehat{L}$-box $\widehat{B}_j \in \mathcal{I}$, let $(B_j)_{j = 1}^{\mathcal{N}(\widehat{B})}$ be the subset of $(B_i)_{i = 1}^{\mathcal{N}}$ inside $\widehat{B}_j$, and let $\mathrm{e}_{i_j}$ be the associated axis direction. Since $\mathcal{J}^{+CR} \in \mathcal{C}(D_R^1, D_R^2)$, it is enough to show that,
\[ \mathrm{Cap}_\alpha \big( \pi^\perp_{\mathrm{e}_{i_j}} ( \cup_{j = 1}^{\mathcal{N}(\widehat{B})} B^s_j ) \big) \ge C^{-1} c_{d,\alpha} s^\alpha M^{-\alpha} \mathrm{Cap}_\alpha( \Lambda_{\widehat{L}^{+C \widehat{L} }} ) , \]
where $\pi^{\perp}_{\mathrm{e}_{i_j}}$ denotes projection onto the hyperplane $\{x \in \R^d \, : \, x \cdot \mathrm{e}_{i_j} = 0 \}$ orthogonal to $\mathrm{e}_{i_j}$. This follows immediately from Lemma \ref{l:capbound3} (by viewing $\pi^\perp_{\mathrm{e}_{i_j}} (\cup_{j = 1}^{\mathcal{N}(\widehat{B})} B^s_j ) $ as a subset of $\R^{d-1}$) and the fact that 
\begin{equation*}
\mathcal{H}_{d-1} \big( \pi^\perp_{e_{i_j}} (\cup_{j = 1}^{\mathcal{N}(\widehat{B})} B^s_j ) \big) \ge C^{-1} s^{d-1} M^{-(d-1)} \widehat{L}^{d-1} . \qedhere 
\end{equation*} 
\end{proof}

\subsubsection{Second scheme}
For this scheme we assume $d=2$, $\alpha = 1$. We further assume that $D^1 \in \mathcal{R}$ in the sense of Definition \ref{d:regpla}. Recall the associated `projection' $\widehat{\pi}_{D^1}$ defined in Section \ref{s:ms}, and let $H_R = \textrm{conv}(D^1_R)$.

Choose a set of points $X = (x_i)$ on $\partial H_R$ such that (i) their mutual distance exceeds $C /L$, and every point in $\partial H_R$ is within distance $C/L$ of a point $x_i \in X$. Such a set has cardinality
\[ C^{-1} \frac{R}{L} \le |X| \le C \frac{R}{L} .\]
For $x_i \in X$, let $\mathcal{B}^i \subset \mathcal{B}_L$ be the set of $L$-boxes within distance $C L$ of $\widehat{\pi}_{D^1_R}^{-1}(R x_i)$. Note that each $\mathcal{B}_i$ contains a path $\mathcal{P}^i = (B_i)_{1 \le i \le N}$ of $L$-boxes such that $B_1 \subset D^1_R$ and $B_N \in (D^2_R)^c$, and the boxes constituting $\mathcal{P}^i$ can be chosen to be mutually disjoint.

Fix $M \ge 1$ and $\rho \in [0,1]$. We define collections $\mathcal{A}^{\text{ray}}_{\rho}$ and $\mathcal{A}^{\text{proj}}_{M,\rho}$ of subsets of $\mathcal{B}_L$:
\begin{enumerate}
 \item  Let $\mathcal{A}^{\text{ray}}_{\rho}$ be defined by choosing at most one $L$-box from each $\mathcal{P}^i$, with at least $\rho |X|$ chosen in total. Abbreviate  $\mathcal{A}^{\text{ray}} = \mathcal{A}^{\text{ray}}_0$.
\item 
Recall the collection $\widehat{\mathcal{S}}_{\delta,\rho}^\eta$ of projected porous interfaces defined in Section \ref{s:solid}. Let $\mathcal{A}^{\text{proj}}_{M,\rho}$ be the collection of $(B_i)_{i =1}^{\mathcal{N}} \subset \mathcal{B}_L$ such that (i) the boxes in $(B_i)_{i =1}^{\mathcal{N}}$ have mutual distance at least $ML$, and (ii) for every $s \in (0,1]$, $\bigcup_{i =1}^{\mathcal{N}} B^s_i = R V$ for some $V \in \widehat{\mathcal{S}}_{\delta,\rho}^\eta$, where $\delta = C L/R$ and $\eta = C^{-1}  (s/M)$.
\end{enumerate} 

\begin{lemma}
\label{l:cg2}
Suppose $D^1 \in \mathcal{R}$. Then for $C$ sufficiently large, and every $M \ge 1$ and $\rho \in [0,1]$,
    \[\mathrm{Dis}_R(D^1,D^2; \ell) \in  \bigcup_{A \in \mathcal{A}^\mathrm{ray}_\rho } F_A
 \cup  \bigcup_{A \in \mathcal{A}^{\mathrm{proj}}_{M,\rho} \cap \mathcal{A}^{\mathrm{ray}} } G_A .\]
\end{lemma}

\begin{proof}
Suppose $\textrm{Dis}_R(D^1,D^2; \ell)$ occurs. Then at least one $L$-box in each $\mathcal{P}^i$ must be bad. Select one such box from $\mathcal{P}^i$ (using an arbitrary order). Suppose less than $\rho |X|$ of the chosen boxes are locally bad, and let $(B_i)_{i =1}^{\mathcal{N}}$ be the subset of chosen boxes which are globally bad. By a suitable thinning, we can ensure that $(B_i)_{i =1}^{\mathcal{N}}$ have mutual distance at least $ML$. It remains to argue that, for every $s \in (0,1]$, $\bigcup_{i =1}^{\mathcal{N}} B_i^s = RV$ for $V \in \widehat{\mathcal{S}}_{\delta,\rho}^\eta$ (recalling that $\delta = C L/R$ and $\eta = C^{-1}  (s/M)$).  For this, observe that $\widehat{\pi}_{D^1}(\cup_i B_i^{+CMR})$ covers a $(1-\rho)$ fraction of $\partial H_R$, and moreover $\mathrm{Cap}_\alpha(B_j^s) \ge  C^{-1}  (s /M) \mathrm{Cap}_\alpha(\Lambda_L^{+CMR})$ by the scaling properties of the capacity. 
\end{proof}

\subsection{Proof of the upper bounds}
Let $\ell > \ell' > \widehat{\ell}_c$, recall the local-global decomposition $f = f_R + g_R$, and abbreviate $q_R = -\log \P[f_R \in  \mathrm{LocUni}^c_{\ell, \ell'}(R) ]$. 

\begin{proof}[Proof of Theorem \ref{t:gen1} (upper bound) and Theorem \ref{t:gen2} (upper bound, regime $\alpha \in (0, d-1)$)] 
We let $L = L_R$ and $\widehat{L} = \widehat{L}_R$ be such that $1 \ll L \ll \widehat{L} \ll R$, and chosen so that
 \begin{equation}
     \label{e:constraints1}
\Big(\frac{R}{\widehat{L}} \Big) \Big(\frac{R}{L} \Big)^{d-1}  \log R  \ll R^\alpha \ll \Big(\frac{\widehat{L}}{L} \Big)^{d-1} q_L . 
 \end{equation}
 Recalling that $q_L \gg \log L$ (by \eqref{eq:Strongly-supercritical-def} and Lemma \ref{l:locuni}), such a choice is possible by taking $\widehat{L} \approx R$ and $L \approx R^{1-\alpha/(d-1)}$.  By Lemma \ref{l:cg1}, for every $M \ge 1$,
\begin{equation}
    \label{e:complete1}
\P[ \textup{Dis}_R(D^1,D^2; \ell) ] \le  |\mathcal{A}^{\text{card}}|  \sup_{A \in \mathcal{A}^{\text{card}}}  \P[F_A] +|\mathcal{A}^{\text{col}}| \sup_{A \in  \mathcal{A}^{\text{por}}_M } \P[G_A] . 
\end{equation}
By their definition we have
\begin{equation}
    \label{e:complete2}
\log |\mathcal{A}^{\text{card}}| \le  C  \Big( \frac{\widehat{L}}{L} \Big)^{d-1} \log R  \ll  \Big(\frac{R}{\widehat{L}} \Big) \Big(\frac{R}{L} \Big)^{d-1}  \log R,
\end{equation}
and 
\begin{equation}
\label{e:complete3}
\log |\mathcal{A}^{\text{col}}| \le C \Big(\frac{R}{\widehat{L}} \Big)^d \Big(\frac{\widehat{L}}{L} \Big)^{d-1}  \log R  = C  \Big(\frac{R}{\widehat{L}} \Big) \Big(\frac{R}{L} \Big)^{d-1}  \log R .
\end{equation}
Moreover, since the field $f_L$ is $L$-range dependent, and after a suitable thinning of the boxes $(B_i) \in \mathcal{A}^{\text{card}}$ to have mutual distance at least $L$, we have
 \begin{equation}
 \label{e:complete4}
 \sup_{A \in \mathcal{A}^{\text{card}}}\log \P[F_A]  \le  -  C^{-1} \Big( \frac{\widehat{L}}{L} \Big)^{d-1} q_L  . \end{equation}
It remains to bound $ \sup_{A \in  \mathcal{A}^{\text{por}}_M } \P[G_A] $. Fix $A = (B_i)_{i =1}^{\mathcal{N}}  \in  \mathcal{A}^{\text{por}}_M$. Let $\gamma_{L,M}$ and $c_\mathbb{P} > 0$ be defined as in Proposition \ref{p:exceed2}. Let $s = C^{-1} c_{\mathbb{P}} \in (0,1]$. Applying  Proposition \ref{p:exceed2}, 
 \begin{equation} 
 \label{e:applygauss}
 \log \P[G_A] \le - \frac{ (\ell-\ell')^2 \mathrm{Cap}_\alpha\Big( \bigcup_{i =1}^{\mathcal{N}} B^s_i\Big) (1 - \gamma_{L,M} ) }{2} .  
 \end{equation}
Since moreover, $\bigcup_{i =1}^{\mathcal{N}} B^s_i = RV$ for $V \in \mathcal{S}_\delta^\eta$ with $\delta = C \widehat{L}/R$ and $\eta = C^{-1} c_{d,\alpha} s^\alpha M^{-\alpha}$, and by the scaling of the Riesz capacity,
\[\log \P[G_A]  \le -  \frac{ R^\alpha (\ell-\ell')^2 \inf_{V \in \mathcal{S}_\delta^\eta} \mathrm{Cap}_\alpha(V) (1 - \gamma_{L,M} ) }{2} . \]
Taking $R \to \infty$,  we have
\begin{align*}
& \limsup_{R \to \infty} R^{-\alpha}   \sup_{A \in  \mathcal{A}^{\text{por}}_M } \log \P[G_A]  \\
&  \qquad \le - \frac{ (\ell-\ell')^2  \liminf_{\delta \to 0} \inf_{V \in \mathcal{S}_\delta^\eta} \mathrm{Cap}_\alpha(V) (1 -  \limsup_{L \to \infty} \gamma_{L,M} ) }{2}\\
& \qquad \le - \frac{ (\ell-\ell')^2 \mathcal{I}_\alpha(D^1,D^2)  (1 -  \limsup_{L \to \infty} \gamma_{L,M} ) }{2} 
\end{align*} 
where the second inequality is by Proposition \ref{p:solid1} (valid since we assume that $\alpha \in (0,d-2]$ or $D^1$ is convex). The proof is complete by combining with \eqref{e:complete1}--\eqref{e:complete4}, recalling \eqref{e:constraints1}, sending $M \to \infty$ and $\ell' \downarrow \widehat{\ell}_c$, and since $\mathcal{I}_\alpha(D^1,D^2) = \mathrm{Cap}_\alpha(\partial D^1)$ if either $\alpha < d-2$ or $D^1$ is convex.
\end{proof}

\begin{proof}[Proof of Theorem \ref{t:gen2} (upper bound, regime $d=2$, $\alpha = 1$)]
 
By approximation from within (see Lemma \ref{l:plapprox}), we may assume that $D^1 \in \mathcal{R}$ in the sense of Definition \ref{d:regpla}.

Let $L = L_R$ and $\rho = \rho_R$ such that $1 \ll L \ll  R$ and $\rho \ll 1$, and chosen so that 
\begin{equation}
\label{e:constraints2}
L = R^{o(1)} \quad \text{and} \quad  \Big(\frac{R}{L} \Big)  \log \frac{R}{L}  \ll \frac{R}{\log R} \ll \frac{R}{L}  \rho q_L   . 
 \end{equation}
 Recalling that $q_L \gg L^\beta$, $\beta > 1/2$ (by \eqref{eq:Strongly-supercritical-def} and Lemma \ref{l:locuni}), such a choice is possible by taking $L = (\log R)^\gamma$ for $2 < \gamma < 1/(1-\beta)$.

By Lemma \ref{l:cg2}, and since $\mathcal{A}^{\text{ray}}_\rho \subseteq   \mathcal{A}^{\text{ray}}$, for every $M \ge 1$. 
\begin{equation}
    \label{e:complete5}
\P[ \textup{Dis}_R(D^1,D^2; \ell) ] \le |\mathcal{A}^{\text{ray}}|  \Big( \sup_{A \in \mathcal{A}^{\text{ray}}_\rho}  \P[F_A] + \sup_{A \in  \mathcal{A}^{\text{proj}}_{M,\rho} }  \P[G_A]  \Big) . 
\end{equation}
By its definition we have
\begin{equation}
    \label{e:complete6}
\log |\mathcal{A}^{\text{ray}}| \le  C  \Big( \frac{R}{L} \Big) \log \frac{R}{L} .
\end{equation}
Moreover, similarly to in \eqref{e:complete4}, after a suitable thinning of the boxes,
 \begin{equation}
 \label{e:complete7}
 \sup_{A \in \mathcal{A}^{\text{ray}}_\rho} \log \P[F_A]  \le  -  C^{-1} \rho  \frac{R}{L}  q_L  . \end{equation}
It remains to bound $ \sup_{A \in  \mathcal{A}^{\text{proj}}_{M,\rho} } \P[G_A] $. Fix $A = (B_i)_{i =1}^{\mathcal{N}}  \in  \mathcal{A}^{\text{proj}}_{M,\rho}$. As in \eqref{e:applygauss} (with the same $\gamma_{L,M}$ and $s)$
\[ \log \P[G_A] \le - \frac{ (\ell-\ell')^2 \mathrm{Cap}_\alpha\Big( \bigcup_{i =1}^{\mathcal{N}} B^s_i\Big) (1 - \gamma_{L,M} ) }{2} .  \] 
Since $\bigcup_{i =1}^{\mathcal{N}} B^s_i = RV$ for $V \in \widehat{\mathcal{S}}_{\delta,\rho}^\eta$ with $\delta = C L/R$ and $\eta = C^{-1} (s/M)$, and by scaling,
\[\log \P[G_A]  \le -  \frac{ R (\ell-\ell')^2 \inf_{V \in \widehat{\mathcal{S}}_{\delta,\rho}^\eta} \mathrm{Cap}_\alpha(V) (1 - \gamma_{L,M} ) }{2} . \]
Taking $R \to \infty$,  we have
\begin{align*} 
& \limsup_{R \to \infty} R^{-1} (\log R ) \sup_{A \in  \mathcal{A}^{\text{proj}}_{M,\rho} } \P[G_A]  \\
& \qquad \le - \frac{ (\ell-\ell')^2  \liminf_{\delta \to 0} |\!\log \delta| \inf_{V \in \widehat{\mathcal{S}}_{\delta,\rho}^\eta} \mathrm{Cap}_\alpha(V)  (1 -  \limsup_{L \to \infty} \gamma_{L,M} ) }{2}\\
& \qquad \le - \frac{ (\ell-\ell')^2 \mathcal{I}_\alpha(D^1,D^2)  (1 -  \limsup_{L \to \infty} \gamma_{L,M} ) }{2}, 
\end{align*} 
where the first inequality used that $|\!\log \delta| \sim \log R$ (since $L = R^{o(1)}$), and the second is by Proposition \ref{p:solid2}. The proof is complete by combining with \eqref{e:complete5}--\eqref{e:complete7}, recalling \eqref{e:constraints2}, and sending $M \to \infty$ and $\ell' \downarrow \widehat{\ell}_c$.
\end{proof}

\begin{proof}[Proof of Theorem \ref{t:order}]
Apply the upper bound in Theorem \ref{t:gen1} with $D^1$ replaced by a translated copy $B$ of $B(r^-)$ such that $B \subset D^1$.
\end{proof}

\subsection{Proof of the lower bounds}
Let $\ell' < \ell_c^\ast < \ell$, and fix $\eps > 0$ and a compact set $S \in  \mathcal{C}(D^1,D^2)$ such that
    \[ \mathcal{I}_\alpha(D^1,D^2) + \eps > 
    \begin{cases} 
    \mathrm{Cap}_\alpha(S) & \alpha \in (0,d-1), \\
     \gamma_{d-2}^{-1} \mathcal{H}_{d-1}(S) & \alpha = d-1 .
     \end{cases}  \] 

    Let $\rho_0 \in (0,1]$ and $\rho = \rho_R \in (0,\rho_0]$ be such that $\rho R \to \infty$ as $R \to \infty$. Let $X_\rho = (x_i) \subset \R^d$ be a collection of points such that $S \subset \bigcup_{x_i \in X_\rho} B_{x_i}(\rho)$ and $|X_\rho| \le C \rho^{-d}$. We claim that, for $\rho_0$ sufficiently small, and every $R \ge 1$,
   \[ \textup{Dis}_R(D^1,D^2; \ell)^c \subset   \bigcup_{x_i \in X_\rho} \big\{ f(\cdot - R x_i) \in  \text{Ann}_\ell(\rho R) \big\}  =:  A_\ell. \] 
Indeed suppose $\gamma$ is a path in $\{f \le \ell\}$ that connects $D^1_R$ and $(D^2_R)^c$. Viewing $\gamma$ as a path in $\R^d$ (i.e.\ by piecewise linear interpolation in the case $\mathbf{T} = \Z^d$), $\gamma $ must intersect $R S$, and hence also $B_{R x_i}(\rho R)$ for some $x_i \in X_\rho$. Since $\gamma$ has length at least $R d(D^1,D^2)$, if $\rho_0$ is sufficiently small then $\gamma$ must also intersect $(B_{R x_i}(C\rho R))^c$. Hence the event $ \{ f(\cdot - R x_i) \in \text{Ann}_\ell( \rho R) \}$ occurs.

 Observe that $A_\ell^c$ is decreasing and measurable with respect to $f$ restricted to $S_R^{+  C \rho R}$. Applying Proposition~\ref{p:eb},
\begin{equation}
    \label{e:lb1}
\P[ \textup{Dis}_R(D^1,D^2; \ell)  ] \ge  \P[A_\ell^c ] \ge     \P[A_{\ell'}^c] \exp \Big( -  \frac{(\ell-\ell')^2 \mathrm{Cap}_K(S^{+  C \rho R}_R ) }{2  \P[A_{\ell'}^c] }  - 1 \Big)   .
\end{equation}
To complete the proof we split into two cases:

\begin{proof}[Proof of Theorem \ref{t:gen1} (lower bound) and Theorem \ref{t:gen2} (lower bound, regime $\alpha \in (0, d-1)$)]
By Lemma \ref{l:thick1}, for $\widetilde{\rho} > 0$ fixed sufficiently small,
\[ \limsup_{R \to \infty} R^{-\alpha} \mathrm{Cap}_K( S^{+C \widetilde{\rho} R}_R  ) < \mathrm{Cap}_\alpha(S) + \eps < \mathcal{I}_\alpha(D^1,D^2) + 2\eps . \]
Moreover, by a union bound and the definition of $\ell' < \ell_c^\ast$ \eqref{eq:Strongly-subcritical-def},  as $R \to \infty$
\[  \P[A_{\ell'}^c]  \ge 1 - |X_{\widetilde{\rho}}| \P[ \text{Ann}_{\ell'}( \widetilde{\rho} R ) ] \ge 1 - C \widetilde{\rho}^{-d} \P[ \text{Ann}_{\ell'}(  \widetilde{\rho} R ) ] \to 1   . \]
Combining with \eqref{e:lb1} we have  
\[  \liminf_{R \to \infty} R^{-\alpha}  \log \P[ \textup{Dis}_R(D^1,D^2; \ell) ] 
\ge - \frac{ (\ell-\ell')^2 (\mathcal{I}_\alpha(D^1,D^2) + 2\eps ) }{2}, \] 
and sending $\ell' \uparrow \ell^\ast_c$ and $\eps \to 0$ completes the proof.
\end{proof}

\begin{proof}[Proof of Theorem \ref{t:gen2} (lower bound, regime $\alpha = d-1$)]
By Lemma \ref{l:capthick} (although the statement of this lemma assumes $K \ge 0$, for the upper bound on the capacity this can be lifted by the discussion above Lemma \ref{l:thick1}), if $\rho = \rho_R \to 0$ we have
\[ \limsup_{R \to \infty} R^{-(d-1)}  |\!\log \rho| \mathrm{Cap}_K(S^{+  \rho R}_R ) \le \gamma_{d-2}^{-1} \mathcal{H}_{d-1}(\partial D) < \mathcal{I}_\alpha(D^1,D^2) + \eps  . \]
Now choose $\rho = R^{-1 + o(1)}$ such that, for every $c > 0$,
\[ \P[ \text{Ann}_{\ell'}( \rho R ) ] R^c  \to 0  \] 
(this is possible since, by \eqref{eq:Strongly-subcritical-def}, $\P[ \text{Ann}_{\ell'}(R)]$ decays super-polynomially). Hence as $R \to \infty$
\[  \P[A_{\ell'}^c]  \ge 1 - C \rho^{-d} \P[ \text{Ann}_{\ell'}(  \rho R ) ] \to 1   , \]
and the proof is completed as in the previous case.
\end{proof}

\medskip
\appendix

\section{Uniformisation}
\label{a:hom}

In this section we consider the uniformisation of the Riesz potential theory associated with (i) the boundary of compact domains as $\alpha \uparrow d-1$, and (ii) small thickenings of this boundary for $\alpha = d-1$. In particular we prove Proposition \ref{p:hom} and Lemmas \ref{l:capthick} and \ref{l:capthick2}.

\smallskip
Throughout this section we fix a compact domain $D \subset \R^d$ that is either (i) smooth, or (ii) piecewise linear and planar. In the latter case we write $(\gamma_i)_{i=1}^I$ for the finite number of line-segments that comprise $\partial D$, and define the set of `corners' $F = \bigcup_{i=1}^I (\partial \gamma_i)$.

We let $\nu \in \mathcal{P}(\partial D)$ be the uniform distribution on $\partial D$, and abbreviate $m = \gamma_{d-2}^{-1} \mathcal{H}_{d-1}(\partial D)$, recalling that $\gamma_{d-2} = \mathcal{H}_{d-2}(\mathbb{S}^{d-2})$, $\gamma_0 = 2$, and $\mathcal{H}_{d-1}$ is the surface area measure. 

\subsection{Uniformisation for the boundary}
We first consider the asymptotics of $\mathrm{Cap}_\alpha(\partial D)$ as $\alpha \uparrow d-1$, as stated in Proposition \ref{p:hom}.

\begin{proof}[Proof of Proposition \ref{p:hom}]
We shall focus on the case that $D$ is piecewise linear and planar, mentioning differences in the case of smooth domains at the end.

\smallskip
Let $S$ be the unit ball in dimension $d-1$, and note that $h_\alpha  := \mathrm{Cap}_\alpha(S) \to 0$ as $\alpha \uparrow d-1$ (as can be seen, e.g., by direct computation, see Proposition \ref{p:ball}). Let $\zeta = \zeta_\alpha > 0$ be such that $h_\alpha \zeta^{\alpha}  / (d-1-\alpha) \to 0$ and $\zeta^{\alpha}  / (d-1-\alpha) \to \infty$ as $\alpha \uparrow d-1$, and define $\widehat{F}_\zeta := (F^{+\zeta})^c  \cap \partial D = \{x \in \partial D: d(x,F) > \zeta \}$. We claim that, as $\alpha \uparrow d-1$,
\begin{equation}
    \label{e:hom00}
 \sup_{x \in \widehat{F}_\zeta} \left\vert \int |x-y|^{-\alpha} \nu(\mathrm{d} y) - (m(d-1-\alpha))^{-1} \right\vert \to 0, 
 \end{equation}
and moreover
\begin{equation}
    \label{e:hom01}
 \sup_{x \in \R^d} \int |x-y|^{-\alpha} \nu(\mathrm{d}y)  \le c_D (m(d-1-\alpha))^{-1} (1 + o(1)).
 \end{equation}

Let us complete the proof given \eqref{e:hom00}--\eqref{e:hom01}. Observe that \eqref{e:hom00}--\eqref{e:hom01} imply that
\[ E_\alpha[\nu]  := \iint  |x-y|^{-\alpha} \nu(\mathrm{d} y) \nu(\mathrm{d}x)  \le  (m(d-1-\alpha))^{-1} \big( \nu(\widehat{F}_\zeta) + c_D \nu(\widehat{F}_\zeta^c) \big)(1+o(1)), \] 
and similarly
\[E_\alpha[\nu]  \ge (m(d-1-\alpha))^{-1} \nu(\widehat{F}_\zeta)  (1+o(1)) . \]
Since $\nu(\widehat{F}_\zeta) \to 1$, as $\alpha \uparrow d-1$, we deduce that 
\begin{align} 
\label{e:hom02}
E_\alpha[\nu]  \sim  (m(d-1-\alpha))^{-1}  . 
\end{align}
Combining \eqref{e:hom02} with Proposition \ref{p:capbounds} shows that
\[ \mathrm{Cap}_\alpha(\partial D) \ge  m   (d-1-\alpha) (1 + o(1)). \]
For the reverse bound, combining \eqref{e:hom00} and \eqref{e:hom02} with Proposition \ref{p:capbounds}  implies that
\begin{align} 
\nonumber \mathrm{Cap}_\alpha(\widehat{F}_\zeta)  & \le   E_{\alpha}\big[m  (d-1-\alpha) \nu \big](1+o(1))  \\
\label{e:hom4} & = m^2      (d-1-\alpha)^2 E_{\alpha}[ \nu] =  m  (d-1-\alpha) (1+o(1))  .
\end{align}
 On the other hand  $\partial D \setminus \widehat{F}_\zeta$ can be covered by a finite number of translated copies of the line-segment $S_\zeta$ of length $2\zeta$. Hence by sub-additivity (Lemma~\ref{l:subadd})
 \begin{equation}
 \begin{split}
     \label{e:smooth1}  \mathrm{Cap}_\alpha(\partial D) & \le \mathrm{Cap}_\alpha(\widehat{F}_\zeta) + c_D  \mathrm{Cap}_\alpha(S_\zeta   )  = \mathrm{Cap}_\alpha(\widehat{F}_\zeta ) + c_D h_\alpha  \zeta^\alpha \\
     & = \mathrm{Cap}_\alpha(\widehat{F}_\zeta ) + o(d-1-\alpha) ,
      \end{split}
 \end{equation} 
 where the final step is since $h_\alpha \zeta^{\alpha} / (d-1-\alpha) \to 0$. Combining with \eqref{e:hom4} completes the proof, subject to \eqref{e:hom00}--\eqref{e:hom01}.

\smallskip
\textit{Proof of \eqref{e:hom00}--\eqref{e:hom01}.} Fix $\tau = \tau_D > 0$ a small constant to be chosen later. For every $x \in \R^d$ we can decompose 
\[ \int |x-y|^{-\alpha} \nu(\mathrm{d} y)  = \int_{\{|y-x| > \tau \zeta\}} |x-y|^{-\alpha} \nu(\mathrm{d}y)  + \int_{\{|y-x| \le \tau \zeta\}}  |x-y|^{-\alpha} \nu(\mathrm{d}y) . \]
Since $\nu$ is a probability measure and $\zeta^{\alpha}  / (d-1-\alpha) \to \infty$,
\begin{equation}
    \label{e:mon1}
 \int_{\{|y-x| > \tau \zeta\}}  |x-y|^{-\alpha} \nu(\mathrm{d}y) \le (\tau \zeta)^{-\alpha}  = o(  (d-1-\alpha)^{-1}  ) .
 \end{equation}
 Now suppose $x \in \widehat{F}_\zeta \cap \gamma_i$, for some $1 \leq i \leq I$. Recalling that $D$ is piecewise linear, for a sufficiently small choice of $\tau = \tau_D > 0$ there is an $\alpha_0 \in (0,d-1)$ (not depending on $x$) such that $\{y  \in \partial D : |y-x| \le \tau \zeta \} \subset \gamma_i$ for every $\alpha \in (\alpha_0,d-1)$. Therefore, uniformly over $x \in \widehat{F}_\zeta$, as $\alpha \uparrow d-1$ eventually 
\begin{align*}
 \int_{\{|y-x| \le \tau \zeta\}}  |x-y|^{-\alpha} \nu(\mathrm{d} y) & = \mathcal{H}_{d-1}(\partial D)^{-1} \int_{\{|y| \le \tau \zeta \} \cap (\R^{d-1} \times \{0\}) } |y|^{-\alpha} \, \mathcal{H}_{d-1}(\mathrm{d}y) \\
 & = \frac{m^{-1} }{d-1-\alpha} (\tau \zeta)^{d-1-\alpha} . 
 \end{align*}
Since $|\!\log \zeta| (d-1-\alpha) = o( \zeta^{-\alpha} (d-1-\alpha)) \to  0$ by assumption, as $\alpha \uparrow d-1$ eventually
\[1 \ge \zeta^{d-1-\alpha}  \ge  e^{-|\!\log \zeta| (d-1-\alpha) }  \ge 1 + o(1) , \]
so that, uniformly over $\widehat{F}_\zeta$, as $\alpha \uparrow d-1$
\begin{equation}
    \label{e:mon1b}
  \int_{\{|y-x| \le \tau \zeta\}}  |x-y|^{-\alpha} \nu(\mathrm{d}y) \sim (m (d-1-\alpha))^{-1} . 
  \end{equation}
This completes the proof of \eqref{e:hom00}.

The proof of \eqref{e:hom01} is similar. Decompose $\nu = \sum_{i=1}^I \nu_i$, where $\nu_i = \nu|_{\gamma_i}$. The proof of \eqref{e:hom00} can be adapted to show that 
\[  \int |x-y|^{-\alpha} \nu_i(\mathrm{d}y) \le  (m (d-1-\alpha))^{-1}(1+o(1)), \] 
  for every $x \in \R^d$, and summing over $i \in \{1,...,I\}$ gives \eqref{e:hom01}.

\smallskip
\textit{Smooth domains.} The case of smooth domains needs only minor modifications. First, since $F$ is empty, $\widehat{F}_\zeta = \partial D$, so \eqref{e:hom01} and \eqref{e:smooth1} are vacuous, and we need only prove \eqref{e:mon1} and \eqref{e:mon1b} (and thereby conclude \eqref{e:hom00}). The proof of \eqref{e:mon1} is identical. To prove \eqref{e:mon1b} one needs to argue via linear approximation, projecting $\nu|_{\{|y-x| < \tau \zeta\}}$ onto the tangent hyperplane $T_D(x)$ and comparing the push-forward with the Lebesgue measure on $T_D(x)$ (normalised by $\mathcal{H}_{d-1}(\partial D)^{-1}$).  Since $D$ is smooth, this can be done with a uniformly controlled error.
\end{proof}

\subsection{Uniformisation for thickened boundaries}
We next consider uniformisation of the capacity of small thickenings of $(d-1)$-dimensional sets in the regime $\alpha = d-1$. In particular we complete the proof of Lemmas \ref{l:capthick} and \ref{l:capthick2}.

\begin{proof}[Proof of Lemma \ref{l:capthick}]
The proof is similar to that of Proposition \ref{p:hom} above. Again we focus on the case of piecewise linear planar domains, and will also assume that $K$ is a continuous kernel on $\R^d$. Modifications for smooth domains are the same as for Proposition \ref{p:hom}, and discrete kernels will be discussed at the end. 

\smallskip
Recall that $\delta = \delta_R \to 0$ and that $R \delta_R \to \infty$ as $R \to \infty$. Let $\zeta = \zeta_R \to 0$ be such that  $\zeta^{d-1} \to 0$ and $\zeta^{d-1}  |\!\log \delta| \to \infty$ as $R \to \infty$, and define $\widehat{F}_R := \{ x \in (\partial D)_R^{+\delta R} : d(x,F) < \zeta R \}$. Let $\nu'_R$ be the convolution of $\nu$  with the ball $B(\delta)$, and define the measure $\nu_R \in \mathcal{P}((\partial D)_R^{+\delta R}) $ via $\nu_R(A) = \nu'_R(A/R)$.  Let $c > 0$ be a constant, independent of $R$, that may change from line to line. 

Similarly to \eqref{e:hom00}--\eqref{e:hom01} we claim that, as $R \to \infty$,
\begin{equation}
    \label{e:hom002}
 \sup_{x  \in \widehat{F}_R} \left\vert \int K(x-y) \nu_R(\mathrm{d} y)  - m^{-1} R^{-(d-1)}  |\!\log \delta|  \right\vert \to 0,
 \end{equation}
and moreover
\begin{equation}
    \label{e:hom012}
\sup_{x \in \R^d} \int K(x-y) \nu_R(\mathrm{d}y)  \le c_D m^{-1} R^{-(d-1)}  |\!\log \delta|  (1+o(1)).
\end{equation} 

Given \eqref{e:hom002}--\eqref{e:hom012}, observing that $\nu_R( \widehat{F}_R) \to 1$, and with the additional claim (to replace \eqref{e:smooth1}) that
\begin{equation}
    \label{e:hom000}
 \mathrm{Cap}_{K}( (\partial D)_R^{+\delta R} )   \le  \mathrm{Cap}_{K}(\widehat{F}_R) +  o( R^{d-1}  |\!\log \delta |^{-1} ) ,   
 \end{equation}
the proof follows exactly as for Proposition \ref{p:hom}. 
 
\smallskip
\noindent 
\textit{Proof of \eqref{e:hom002}--\eqref{e:hom012}.} Fix $\tau = \tau_D > 0$ as in the proof of Proposition \ref{p:hom}. For $x \in \R^d$ we decompose 
\begin{align*}
\int K(x-y) \nu_R(\mathrm{d}y)  & =  \int_{\{|y-x| > \tau \zeta R\}} K(x-y) \nu_R(\mathrm{d}y)  +   \int_{\{ |y-x| < (\delta/\zeta) R\}} K(x-y) \nu_R(\mathrm{d}y) \\ & 
  \qquad  + \int_{\{ (\delta /\zeta) R \le |y-x| \le \tau \zeta R\}} K(x-y) \nu_R(\mathrm{d}y) . 
\end{align*}
For the first term, similarly to \eqref{e:mon1}, 
\[  \int_{\{|y-x| > \tau \zeta R\}} K(x-y) \nu_R(\mathrm{d}y)  \le c (\tau \zeta R)^{-(d-1)} = o( R^{-(d-1)} |\!\log \delta| ) . \]
For the second term, since we can cover $\{ |y-x| < (\delta/\zeta) R \}  \cap \mathrm{supp}(\mu_R)$ (with $\mathrm{supp}(\cdot)$ denoting the support of a measure) with $\le c \zeta^{-(d-1)}$ translated copies $B_i$ of the ball $B(\delta R)$, and using that $K(x) \le c |x|^{-(d-1)}$, and that $\nu_R$ is dominated by $c \delta^{-1} R^{-d}$ times the Lebesgue measure,
\begin{align*}
\int_{\{ |y-x| < (\delta/\zeta)R \}} K(x-y) \nu_R(\mathrm{d}y) & \le  c  \zeta^{-(d-1)}  \delta^{-1} R^{-d} \int_{B(\delta R)} |y|^{-(d-1)} \mathrm{d}y  \\
& \le c \zeta^{-(d-1)} R^{-(d-1)}  = o( R^{-(d-1)} |\!\log \delta|).
\end{align*}
For the final term, suppose $x \in \widehat{F}_R$. Recalling that $D$ is piecewise linear, and $K(x) \sim |x|^{-(d-1)}$, similarly to in the proof of \ref{e:mon1b} we have
\begin{align*} 
\int_{\{ \delta/\zeta \le |y-x| \le \tau \zeta\}} K(x-y) \nu_R(\mathrm{d}y)  & \sim  \mathcal{H}_{d-1}(\partial D)^{-1} R^{-d} \int_{\{ (\delta/\zeta ) R \le |y| \le \tau \zeta R\}} |y|^{-(d-1)} \, \mathrm{d}y \\
& \sim  m^{-1} R^{-(d-1)} |\!\log \delta| ,  
\end{align*}
 uniformly over $x \in \widehat{F}_R$. Combining these completes the proof of \eqref{e:hom002}. For \eqref{e:hom012} we decompose $\nu_R = \sum_{i=1}^I \nu_{R,i}$, where $\nu_{R,i}$, $i \in I$, is defined by convolving the uniform measure on $\gamma_i$ with $B(\delta)$ and then rescaling by $R$. The proof of \eqref{e:hom00} adapts to show that
\[ \int K(x-y) \nu_{R,i}(\mathrm{d}y) \le m^{-1} R^{-(d-1)} |\!\log \delta| (1+o(1)), \]
 for all $x \in \R^d$, and \eqref{e:hom012} follows by summing over $i \in \{1,...,I\}$.

\smallskip
\noindent
\textit{Proof of \eqref{e:hom000}.} Observe that  $ (\partial D)_R^{+\delta R}  \setminus \widehat{F}_R$ can be covered by a finite number of translated and rotated copies of the rectangle $[0, \zeta R] \times  [0,\delta R]$. Hence by sub-additivity (recall that we assume $K > 0$), and applying Lemma \ref{l:capthick2}, as $R \to \infty$ eventually
\[   \mathrm{Cap}_{K}( (\partial D)_R^{+\delta R} )  \le \mathrm{Cap}_{K}(\widehat{F}_R) +  c (\zeta R)^{d-1} | \!\log (\delta / \zeta)|^{-1}  \le  \mathrm{Cap}_{K}(\widehat{F}_R) +  o( R^{d-1}  | \! \log \delta |^{-1}    ) \]
 where the last step used that $|\!\log \delta| / |\! \log \zeta| \to \infty$ and $\zeta^{d-1} \to 0$. 

 \smallskip
 \noindent \textit{Discrete kernels.} For discrete kernels the only change is to restrict the measure $\nu_R$ (and $\nu_{R,i}$) to $\mathbb{Z}^d$, and otherwise the proof is the same.
\end{proof}

\begin{proof}[Proof of Lemma \ref{l:capthick2}]
Let $\zeta = \zeta_R \to 0$ and define
\[ R_1 = [0,R]^{d-1} \times [0,\delta R] , \quad R_2 = [-\zeta R,R+\zeta R]^{d-1} \times [0,\delta R] \quad \text{and} \quad R_3 = [-\zeta R,\zeta R]^{d-1} \times [0,\delta R] .\]
Since $K > 0$, $K$ is bounded, and $K(x) \sim |x|^{-(d-1)}$ as $|x| \to \infty$, it is elementary that
\[ \int_{R_i} \int_{R_i} K(x-y) \, \mathrm{d}x \mathrm{d}y  \sim  \textrm{Vol}(R_i) \gamma_{d-2} \delta R  |\!\log \delta|   \ , \quad \text{for } i = 1,2\]
and
\[ \inf_{x \in \{0\}^{d-1} \times [0,\delta]} \int_{R_3} K(x-y) \, \mathrm{d} y \sim  \gamma_{d-2} \delta R \big( |\! \log \delta| -|\!\log \zeta| \big)    \]
(If $K$ is a discrete kernel $\int_{R_i} \, \mathrm{d}x$ is interpreted as a sum over $\Z^d \cap R_i$).

Now let $\nu_1$ and $\nu_2$ be the uniform measure (or normalised counting measure on $\mathbb{Z}^d$ for $K$ discrete) on, respectively $R_1$ and $R_2$. Supposing that $|\!\log \delta| / |\!\log \zeta| \to 0$, we see that
\[ E[ \nu_i ] \sim \textrm{Vol}(R_i)^{-1}  \gamma_{d-2}  \delta R  |\! \log \delta| \sim\gamma_{d-2}  R^{-(d-1)} |\! \log \delta| \ , \quad \text{for } i = 1,2 \]
and
\[ \inf_{x \in R_1} \int K(x-y) \nu_2(\mathrm{d}y) \ge  \textrm{Vol}(R_2)^{-1} \inf_{x \in \{0\}^{d-1} \times [0,\delta]} \int_{R_3} K(x-y) \, \mathrm{d}y \sim\gamma_{d-2}  R^{-(d-1)} |\! \log \delta| .  \]
Applying Proposition \ref{p:duality} completes the proof. 
\end{proof}

\bigskip

\bibliographystyle{halpha-abbrv}
\bibliography{bulkdev.bib}
\end{document}